\documentclass[11pt,reqno]{amsart}
\usepackage[foot]{amsaddr}
\usepackage[margin=1.01in]{geometry}
\usepackage{amsmath,amssymb,mathtools}
\usepackage[T1]{fontenc}
\usepackage{lmodern}
\ifdefined\TexpadTeXMode
\else
  \newcommand{\ExternalTypography}{microtype}
  \RequirePackage{\ExternalTypography}
\fi
\usepackage{xcolor}
\definecolor{ink}{HTML}{123F66}
\usepackage[colorlinks=true,linkcolor=ink,citecolor=ink,urlcolor=ink]{hyperref}
\allowdisplaybreaks
\newtheorem{theorem}{Theorem}[section]
\newtheorem{proposition}[theorem]{Proposition}
\newtheorem{lemma}[theorem]{Lemma}
\newtheorem{corollary}[theorem]{Corollary}
\theoremstyle{remark}
\newtheorem{remark}[theorem]{Remark}
\newcommand{\R}{\mathbb R}
\newcommand{\C}{\mathbb C}
\newcommand{\supp}{\operatorname{supp}}

\makeatletter
\@ifundefined{subjclassname@2020}{%
  \@namedef{subjclassname@2020}{\textup{2020} Mathematics Subject Classification}%
}{}
\renewcommand{\@setemails}{%
  \rightskip=0pt plus 1fil\relax
  \ifnum\theg@author > 1
    \mbox{{\itshape E-mail addresses}:\space}{\ttfamily\emails}.
  \else
    \mbox{{\itshape E-mail address}:\space}{\ttfamily\emails}.
  \fi
}
\makeatother
\numberwithin{equation}{section}
\hypersetup{pdftitle={Corner nonscattering and sharp material regularity for transparent scatterers},
pdfauthor={Huaian Diao, Yang Dong, Xiaoxu Fei, Hongyu Liu},
pdfsubject={Plane wave scattering, the interior Sobolev threshold and optimal angular energy}}

\title[Corner nonscattering and material regularity]{Corner nonscattering and sharp material regularity\\ for transparent scatterers}
\author[H. Diao]{Huaian Diao$^{\dagger}$}
\author[Y. Dong]{Yang Dong$^{\dagger}$}
\author[X. Fei]{Xiaoxu Fei$^{\dagger}$}
\address{\normalfont $^{\dagger}\,$School of Mathematics, Jilin University, Changchun 130012, China}
\email{diao@jlu.edu.cn\textnormal{ (Diao)}, ydong0180@gmail.com\textnormal{ (Dong)}, xiaoxufei21@gmail.com\textnormal{ (Fei)}}
\author[H. Liu]{Hongyu Liu$^{\ddagger}$}
\address{\normalfont $^{\ddagger}\,$Department of Mathematics, City University of Hong Kong, Hong Kong, China}
\email{hongyliu@cityu.edu.hk\textnormal{ (Liu)}}
\begin{document}
\begin{abstract}
We investigate corner nonscattering, non-identifiability of the support and sharp
material regularity for bounded real refractive-index scatterers
supported in planar convex polygons. For any wavenumber $k>0$ and any
finite family of incident plane waves ($m\ge1$ directions modulo sign),
on any sufficiently small regular polygon $D\subset\R^2$ with
$\ell\ge4m+3$ sides, we construct one coefficient $q\in L^\infty(\R^2)$ with
contrast support $K_q:=\supp(q-1)=\overline D$ and uniformly positive
contrast in $D$ whose far field vanishes for every prescribed wave.
In particular, the support $K_q$ is non-identifiable from
the resulting identically zero far-field data, even under finitely many
adaptive illuminations. Conversely, if
$|q-1|\ge c>0$ almost everywhere near a vertex of a convex polygon,
transparency to one plane wave excludes $H^1$ regularity on the interior
vertex sector and forces positive essential oscillation; for $m$ waves,
the local Dirichlet energy grows at least logarithmically with optimal
normalized constant $\Gamma_{m+1}(\omega)$ under $m+1$ angular moments
when $\omega>(m+1)\pi/(m+2)$. Our constructed examples belong to
$W^{1,p}$ near every vertex for all $1\le p<2$, establishing $p=2$ as
the sharp Sobolev threshold, and for $m=1$ the constant $\Gamma_2(\omega)$
is attained at every vertex on small circumscribed convex polygons with
$\omega>2\pi/3$. Under a bounded local definite-sign contrast
$0<c\le\sigma(q-1)\le C$ ($\sigma\in\{1,-1\}$), transparency already
requires $\omega>(m+1)\pi/(m+2)$ ($\ell\ge2m+5$ globally). Even for
$q\in L^\infty(\R^2)$ without pointwise continuity, vanishing $L^1$-mean
oscillation along shrinking sectors under transparency forces $L^1$-mean
convergence to $1$, so any $L^1$-mean limit $q_O\ne1$ causes scattering.
On any bounded Lipschitz domain $D\subset\R^2$, global definite contrast
signs ($q>1$ with $b=\operatorname*{ess\,sup}_D q$, or $0<q<1$ with
$b=\operatorname*{ess\,inf}_D q$) confine at least $2m$ Dirichlet
eigenvalues of $-\Delta$ between $k^2$ and $bk^2$ for $m$ transparent
waves and give $k^2|D|\max(1,b)>4\pi m$, matching the minimal
essential-supremum scaling $(kR)^{-2}$ for small regular polygons of
inradius $R$.
\end{abstract}
\maketitle

\section{Introduction}\label{sec:intro}

\subsection{Problem setting and mathematical model}
How regular can a material coefficient be at the corners of a planar
polygon that is transparent to a plane wave? This paper works in two
dimensions and determines the sharp first-order Sobolev threshold
$p=2$ for convex polygons whose contrast remains bounded away from zero
up to the boundary. If the contrast magnitude has a uniform positive
lower bound on an interior neighborhood of one vertex, then $H^1$
regularity on that interior vertex sector forces every incident plane
wave to scatter. Conversely, on sufficiently small regular polygons with
enough sides, we construct a single bounded real coefficient with
uniformly positive interior contrast that produces zero far field for
any prescribed finite family of plane waves and belongs to $W^{1,p}$ on
the interior sector at every vertex for all $1\le p<2$. The angular
variation of the coefficient near a vertex accounts for this threshold
and governs the logarithmic growth of the local Dirichlet energy.

To make these statements precise, we fix the notation and the
two-dimensional time-harmonic scattering model. Throughout the paper we
work in the plane $\R^2$. Let $B_R(x_0)$ denote the open disk of
radius $R>0$ centered at $x_0\in\R^2$, and put $B_R=B_R(0)$. Write
$\mathbb S^1=\partial B_1$ for the unit circle and use $\mathbf1_E$ for
the indicator function of a set $E\subset\R^2$. For a bounded domain
$D\subset\R^2$, we assume
\begin{equation}\label{eq:medium}
 q\in L^\infty(\R^2;\R),\qquad
 K_q:=\supp(q-1)\subseteq\overline D,\qquad
 q=1\quad\text{a.e. in }\R^2\setminus K_q .
\end{equation}
Here $\supp$ denotes the closed essential support. If $q\ne1$ almost
everywhere in $D$, then $K_q=\overline D$, since every disk centered on
$\overline D$ intersects $D$ in a nonempty open set.

We consider time-harmonic acoustic scattering in the plane at
wavenumber $k>0$. When $q>0$, the coefficient $q$ represents the squared
refractive index of an inhomogeneous medium supported in
$K_q\subseteq\overline D$, embedded in a homogeneous background of
refractive index $1$ in $\R^2\setminus K_q$. For an incident direction
$d\in \mathbb S^1$, let $v$, $u$ and $u^{\rm sc}$ denote the incident,
total and scattered fields, respectively. They satisfy
\begin{equation}\label{eq:scattering}
 v(x;d)=e^{\mathrm{i}kd\cdot x},\qquad
 (\Delta+k^2)v=0,\qquad (\Delta+k^2q)u=0,\qquad u^{\rm sc}=u-v .
\end{equation}
We take the global weak solution $u\in H^1_{\rm loc}(\R^2)$ with
$u^{\rm sc}$ outgoing, meaning that $u^{\rm sc}$ satisfies the
Sommerfeld radiation condition
\[
 \lim_{r\to\infty}\sqrt r\,(\partial_r-\mathrm{i}k)u^{\rm sc}(r\hat x;d)=0
 \qquad\text{uniformly in }\hat x\in\mathbb S^1,
\]
where $r=|x|$ and $\hat x=x/r$. For real $q$ as in \eqref{eq:medium},
the direct scattering problem is well posed in $H^1_{\rm loc}(\R^2)$
(see \cite[Chapter~8]{CK19}, together with unique continuation for
bounded potentials). Since $\Delta u=-k^2qu\in L^2_{\rm loc}(\R^2)$,
interior elliptic regularity \cite[\S6.3.1, Theorem~1]{Evans10} gives
$u\in H^2_{\rm loc}(\R^2)$. The complex far field $u^\infty$ is
defined by the uniform expansion
\[
 u^{\rm sc}(r\hat x;d)=\frac{e^{\mathrm{i}kr}}{\sqrt r}
       \big(u^\infty(\hat x;d)+O(r^{-1})\big),\qquad \hat x\in \mathbb S^1 .
\]
Write $G_q$ for the unbounded component of $\R^2\setminus K_q$.
We call $q$ \emph{transparent} to $v(\cdot;d)$ if
$u^{\rm sc}(\cdot;d)=0$ in $G_q$. Since $(\Delta+k^2)u^{\rm sc}=0$ in
$G_q$, Rellich's lemma outside a disk containing $K_q$
\cite[Lemmas~2.5--2.7]{CW12}, followed by analytic continuation in $G_q$,
gives
\begin{equation}\label{eq:far}
 u^\infty(\cdot;d)\equiv0\ \text{on }\mathbb S^1
 \quad\Longleftrightarrow\quad u(\cdot;d)=v(\cdot;d)\ \text{in }G_q .
\end{equation}
When $D$ is convex, $\R^2\setminus\overline D$ is connected and
unbounded, so $\R^2\setminus\overline D\subseteq G_q$, with equality
whenever $K_q=\overline D$.

Using  \eqref{eq:scattering}, one has
\[
 (\Delta+k^2q)u^{\rm sc}=-k^2(q-1)v \quad\text{in }\R^2,\qquad
  \supp\big((q-1)v\big)=K_q.
\]
At a corner $O\in\partial D$, existing
corner-scattering results (reviewed in Subsection~\ref{sec:prior})
typically assume that $q$ admits a H\"older, Dini or power-asymptotic
interior extension to $O$ with value $q(O)\ne1$. The contrast $q-1$
then stabilizes near $O$ around the single nonzero constant $q(O)-1$,
and no local angular variation is available to cancel the leading corner
singularity of $-k^2(q-1)v$. By contrast, a uniform lower bound
$|q-1|\ge c>0$ almost everywhere on a vertex sector keeps the contrast
magnitude bounded away from zero without forcing $q$ to converge at
$O$. As shown below, such a bounded measurable contrast can oscillate
angularly near $O$ to attain transparency at the cost of losing $H^1$
regularity there, whereas even mean-absolute-deviation convergence to
a limit $q_O\ne1$ at $O$ already forces scattering.

\subsection{Prior work on corner scattering and transparency}\label{sec:prior}
Scattering by rectangular and strictly convex corners was studied
in \cite[Theorem~3.1]{BPS14} and \cite[Theorem~1.1]{PSV17}, and
for corners, edges and circular cones in \cite[Theorem~1]{EH18}.
For a planar convex polygon, a H\"older extension of the interior
coefficient near one vertex $O$ with $q(O)\ne1$ suffices for
scattering \cite[Theorem~1.3]{HSV16}. The corresponding assumption
at all vertices gives shape identification from one far-field
pattern \cite[Theorem~1.1]{HSV16}. At an admissible point of high
curvature, \cite[Theorem~4.5]{BL21} gives a quantitative scattering
criterion relating curvature to the product of the contrast and
the incident amplitude under a priori bounds that include a
H\"older bound on the interior contrast.

Free boundary methods relate the regularity of the material to
that of the boundary under the assumption of transparency.
Let $D$ be a bounded simply connected Lipschitz domain in the
plane with $q\ge q_0>0$ in $D$. Suppose $q$ extends analytically
from the inside near $O\in\partial D$ and $q(O)\ne1$.
If $q$ is transparent to a plane wave, $\partial D$ must then be analytic
near $O$. Under transparency and the same nonzero contrast at
$O$, local interior regularity $q\in C^{j,\mu}\cap C^{1,1}$,
$j\ge1$, $0<\mu<1$, implies local $C^{j+1,\mu}$ regularity of
the boundary \cite[Theorems~2.1--2.2 and Remark~2.1]{CV23}.
For a simple polygon, suppose the interior potential $k^2(q-1)$
has a Dini continuous extension to $\R^2$ with nonzero value at
a vertex $O$. After removing the incident phase at $O$ and taking
real parts, \cite[Theorem~1.4]{SS21} gives a $C^1$ boundary near
$O$ under transparency, since the exterior contains a sector there.
This rules out transparency at a corner under these assumptions.

For a bounded planar convex domain with a non-$C^1$ boundary
point, a locally H\"older continuous interior contrast with
nonzero value there forces scattering of every nontrivial
incident wave, even one vanishing at that point
\cite[Theorem~1.2]{SS25}. For the Laplacian, the potential jump
hypothesis in \cite[Definition~5.2 and Theorem~5.3(1)]{CX21}
combines a Sobolev extension with the interior asymptotic
$q(x)-1=a+O(|x-O|^\alpha)$ for some $a\ne0$ and $\alpha>0$.
The same power asymptotic suffices as a local condition on the
potential in \cite{X22} when the principal part is $\Delta$.
Admissible corners with two sectors and limits attained at a power
rate are treated in \cite[Definition~2 and Theorem~3]{RX26}.

For a bounded domain with real-analytic boundary, one can prescribe
a variable material near the boundary. If the incident Helmholtz
solution is positive on the boundary, \cite[Theorem~2.1]{SS21}
allows any real-analytic potential $k^2(q-1)$ near the boundary
to be extended smoothly into the domain so that the total field
agrees with the incident field outside.

The homogeneous constructions in \cite{CL26,CCLS26} vary the
shape of the domain while keeping the interior coefficient
constant. In the plane the incident field is the radial
Herglotz wave
\[
 v_{\rm rad}(x)=\frac1{2\pi}\int_{\mathbb S^1}e^{\mathrm{i}k\vartheta\cdot x}\,dS(\vartheta)=J_0(k|x|),
\]
where $dS$ is arc length and $J_0$ is the Bessel function of
the first kind of order zero. For each $k>0$ and each
constant interior value of $q$ in a certain open interval above one,
\cite[Corollary~1.5]{CL26} gives a strictly convex noncircular
domain with real-analytic boundary transparent to $v_{\rm rad}$.
For each sufficiently large constant $q$ and each $k>0$,
\cite[Theorem~1.2]{CCLS26} gives infinitely many pairwise
noncongruent strictly convex domains with real-analytic boundaries
transparent to the same $v_{\rm rad}$.
Transparency to this superposition is compatible with scattering
of every constituent plane wave. Indeed, for the Laplacian in
two dimensions and constant interior $q>0$, $q\ne1$, every
plane wave scatters from every bounded convex domain
\cite[Theorem~3.2 and the paragraph following it]{HV26}.

\subsection{Simultaneous transparency and the Sobolev regularity threshold}
On a bounded open convex polygon $D\subset\R^2$, varying the
coefficient $q$ inside $D$ alone can turn generic corner scattering
into simultaneous transparency. Fix a wavenumber $k>0$ and prescribe
finitely many plane waves. On any sufficiently small regular polygon
$D$ with enough sides, every constant positive contrast $q-1\equiv c_0>0$
in $D$ (extended by $q=1$ in $\R^2\setminus\overline D$) scatters each
of these waves. We construct one spatially varying real coefficient $q$
with $K_q=\overline D$ whose contrast stays uniformly positive in $D$
and makes the complete far field vanish for every prescribed wave
separately. The coefficient $q$ may depend on the prescribed directions.
Since $q$ is real, conjugating a solution
that agrees with $v(\cdot;d)$ outside the polygon gives a solution
that agrees with $v(\cdot;-d)$ there. We therefore count incident
directions modulo sign. Here and in what follows, a regular $\ell$-gon is a regular polygon with $\ell$ sides.

\begin{theorem}\label{thm:main}
Prescribe $k>0$, an integer $m\ge1$ and unit vectors
$d_1,\ldots,d_m\in \mathbb S^1$ with $d_j\ne\pm d_i$ for $i\ne j$.
Fix an integer $\ell\ge4m+3$, a center and an orientation for a regular
$\ell$-gon. There is $R_0>0$ such that for each inradius
$0<R<R_0$ the resulting open polygon $D$ admits one
real $q\in L^\infty(\R^2)$, constants $0<c\le C<\infty$ and
fields $u_j\in H^2_{\rm loc}(\R^2)$, $1\le j\le m$, with
\begin{equation}\label{eq:target}
 \begin{aligned}
 K_q&=\overline D,&
 c&\le q-1\le C\quad\text{a.e. in }D,\\
 (\Delta+k^2q)u_j&=0\quad\text{in }\R^2,&
 u_j&=e^{\mathrm{i}kd_j\cdot x}\quad\text{in }\R^2\setminus\overline D .
 \end{aligned}
\end{equation}
The threshold $R_0$ may depend on the directions, $\ell$,
orientation and wavenumber $k$. The coefficient $q$ and the bounds
$c,C$ may also depend on $R$.
\end{theorem}

\begin{remark}\label{rem:counts}
For the polygon $D$ and coefficient $q$ in Theorem~\ref{thm:main}, and
every $1\le j\le m$, \eqref{eq:far} and \eqref{eq:target} yield
\[
u^\infty(\cdot;d_j)\equiv0,\qquad
 |k^2(q(x)-1)v(x;d_j)|=k^2(q(x)-1)\ge k^2c
 \quad\text{a.e. in }D .
\]
Thus the source amplitude stays bounded away from zero in modulus
arbitrarily close to each vertex of $D$. Concerning the number of sides,
for fixed $k,d_1,\ldots,d_m$ let $\ell_{\min}$ denote the minimum
number of sides among all bounded open convex polygons $D\subset\R^2$
for which \eqref{eq:target} holds. Theorem~\ref{thm:necessary} (stated
in Subsection~\ref{sec:obstructions} below) and Theorem~\ref{thm:main}
give
\[
 2m+5\le\ell_{\min}\le4m+3 ,
\]
so $\ell_{\min}=7$ for $m=1$. For a common first variation with a fixed
sign and a positive lower bound near each vertex, the sharp value is
$4m+3$ by Proposition~\ref{prop:linnecessary} and
Remark~\ref{rem:linearsharp}.
\end{remark}

Distinct smooth media or obstacles producing the same
nonzero far-field pattern for a single plane wave are constructed in
\cite[Theorem~1.1]{DFL26} and \cite[Theorems~1.4--1.5]{DLT26}.
In contrast, the polygonal media $q$ with $K_q=\overline D$ in
\eqref{eq:target} are completely transparent (producing identically zero
far-field patterns) for every wave in a prescribed finite family. Because
these scatterers are invisible to the prescribed illuminations, the
resulting far-field data cannot identify the support $K_q$, nor
distinguish distinct polygonal supports from one another or from the
homogeneous background.

\begin{corollary}\label{cor:nonident}
Fix $k>0$, a finite set $F\subset \mathbb S^1$ and arbitrary centers
$z_1,z_2\in\R^2$. There exist open regular polygons $D_1,D_2$ centered at
$z_1,z_2$, respectively, with the same inradius and different
numbers of sides. They admit real $q_1,q_2\in L^\infty(\R^2)$
and common bounds $0<c\le C<\infty$ such that, for $i=1,2$,
\[
 K_{q_i}=\overline{D_i},\qquad
 c\le q_i-1\le C\quad\text{a.e. in }D_i,\qquad
 u_i^\infty(\hat x;d)=0\quad((\hat x,d)\in \mathbb S^1\times F),
\]
where $u_i^\infty$ is the far field for $q_i$.
\end{corollary}
\begin{proof}
Choose one representative from each class modulo sign in $F$,
adding one direction if $F$ is empty. For the resulting $m\ge1$
directions apply Theorem~\ref{thm:main} at the two centers with
distinct side counts $\ell_1,\ell_2\ge4m+3$. Given the two
thresholds $R_{0,i}$, choose a common radius $R$ and use the
resulting bounds $c_i,C_i$ as follows:
\[
 0<R<\min_i R_{0,i},\qquad c=\min_i c_i,\qquad C=\max_i C_i .
\]
Since $q_i$ is real, conjugation gives the field for the opposite
direction. Its scattered part still vanishes outside $\overline{D_i}$
and is therefore outgoing. Equation~\eqref{eq:far} gives the claim.
\end{proof}

The same non-identifiability persists when each illumination is chosen adaptively
from the preceding far-field measurements.

\begin{corollary}\label{cor:adaptive}
Fix $k>0$. Consider any deterministic sequential illumination scheme
that performs at most finitely many measurements, choosing each
incident wave as a finite linear combination of plane waves from the
preceding complete far-field patterns. Then two media as in
Corollary~\ref{cor:nonident} produce the same sequence of incident
waves and identically zero far-field patterns at every step, so their
supports remain non-identifiable under any such adaptive scheme.
\end{corollary}
\begin{proof}
Follow the scheme on identically zero far-field observations, starting
from no prior measurements. Since the scheme terminates after at most
finitely many steps, this zero-data trajectory yields a finite sequence
of illuminations $v^{(a)}=\sum_{d\in F_a}c_{a,d}v(\cdot;d)$
($1\le a\le b$) for some integer $b\ge0$, where each
$F_a\subset\mathbb S^1$ is finite and $c_{a,d}\in\C$. Applying
Corollary~\ref{cor:nonident} with $F=\bigcup_{a=1}^b F_a$ produces two
media $q_1,q_2$ for which linearity gives
\[
 (u_i^{(a)})^\infty=\sum_{d\in F_a}c_{a,d}\,u_i^\infty(\cdot;d)=0
 \qquad (1\le a\le b,\ i=1,2).
\]
By induction on $a=1,\ldots,b$, both media produce the same preceding
zero data and hence the same illumination $v^{(a)}$, terminating at the
same step $b$ with identically zero far-field patterns.
\end{proof}

We next quantify the loss of material regularity forced at a vertex by
simultaneous transparency. Let $D\subset\R^2$ be any bounded open
convex polygon and let $O$ be a vertex with opening $\omega\in(0,\pi)$.
Let $\mathbf b_O$ be the unit vector along the inward bisector
at $O$ and let $\mathbf b_O^\perp$ be its counterclockwise rotation
by $\pi/2$. Write
\[
 I=\left(-\frac{\omega}{2},\frac{\omega}{2}\right),
 \qquad e_O(\theta)=\cos\theta\,\mathbf b_O+\sin\theta\,\mathbf b_O^\perp .
\]
For $\rho>0$ and
$0\le t<\rho$ put
\begin{equation}\label{eq:cornerenergy}
 D_\rho=D\cap B_\rho(O),\qquad
 A_{t,\rho}=\{x\in D_\rho: |x-O|>t\},\qquad
 \mathcal E_q(t,\rho)=\int_{A_{t,\rho}}|\nabla q|^2\,dx .
\end{equation}
We take $\mathcal E_q(t,\rho)=+\infty$ if
$q\notin H^1(A_{t,\rho})$. All derivatives in \eqref{eq:cornerenergy}
are taken inside $D$. For any measurable set $E\subset\R^2$ of positive
area and $f\in L^\infty(E;\R)$, write
\[
 \operatorname*{ess\,osc}_E f
 :=\operatorname*{ess\,sup}_E f-\operatorname*{ess\,inf}_E f
\]
for the essential oscillation of $f$ on $E$.

To measure the minimal angular Dirichlet energy sustaining $m$
transparent directions under a uniform local contrast gap, set
$\omega_s=s\pi/(s+1)$ for each integer $s\ge1$ (note that
$\omega>\omega_{m+1}$ is the necessary vertex-opening threshold for
definite-sign contrasts in Theorem~\ref{thm:necessary} below) and define
\begin{equation}\label{eq:angularmin}
\mathcal C_s(\omega)=\left\{f\in H^1(I;\R): f\ge1,\;
 \int_I f\,e^{2\mathrm{i}b\theta}\,d\theta=0\;(1\le b\le s)\right\},\;\;
 \Gamma_s(\omega)=\inf_{f\in\mathcal C_s(\omega)}\int_I|f'|^2\,d\theta .
\end{equation}
The normalization $f\ge1$ divides out the local contrast gap.
For $\omega>\omega_s$, Lemma~\ref{lem:angularmin} in
Subsection~\ref{sec:angularmin} gives a unique minimizer $f_s$.

\begin{theorem}\label{thm:threshold}
Let $D,O,\omega$ be as above and let $q$ satisfy
\eqref{eq:medium}. At some $k>0$ suppose that $q$
is transparent to the plane waves with $m\ge1$ pairwise nonparallel
directions $d_1,\ldots,d_m$. If $|q-1|\ge c>0$ almost everywhere in
$D_{r_{\rm loc}}$ for some $r_{\rm loc}>0$, there exists
$\rho_O>0$ such that for every $0<\rho<\rho_O$,
\begin{equation}\label{eq:oscillation}
 \operatorname*{ess\,osc}_{D_\rho}q
 \ge \sin\omega\,\operatorname*{ess\,sup}_{D_\rho}|q-1|
 \ge c\sin\omega,\qquad q\notin H^1(D_\rho).
\end{equation}
For $\omega>\omega_{m+1}$ there is a constant $C_O$ such that
\begin{equation}\label{eq:energylower}
 \mathcal E_q(t,\rho)\ge c^2\Gamma_{m+1}(\omega)\log(\rho/t)-C_O
 \qquad(0<t<\rho<\rho_O).
\end{equation}
For $\omega\le\omega_{m+1}$ the energy is infinite whenever
$\log(\rho/t)$ is sufficiently large, uniformly in $\rho<\rho_O$.

For the polygons $D$ and coefficients $q$ constructed in
Theorem~\ref{thm:main}, at every vertex $O$ of $D$ there is a
$\beta_O>0$ such that
for all sufficiently small $\rho>0$,
\begin{equation}\label{eq:energyprofile}
 \begin{aligned}
 q\in W^{1,p}(D_\rho)&\quad\Longleftrightarrow\quad p<2
                 &&(1\le p\le\infty),\\
 \mathcal E_q(t,\rho)&=\beta_O\log(\rho/t)+O(\rho^2)
                 &&(0<t<\rho).
 \end{aligned}
\end{equation}
\end{theorem}

In particular, under the local gap condition, if $q\in H^1(D_\rho)$
for some $\rho>0$ at one vertex, then every plane wave scatters.
This condition concerns the full interior sector $D_\rho$. The examples
in \eqref{eq:energyprofile} belong to all the spaces $W^{1,p}(D_\rho)$
with $1\le p<2$ simultaneously, making $p=2$ the sharp threshold in
this scale. Concretely, for a regular $\ell$-gon $D$ in
Theorem~\ref{thm:main} (with interior angles $\omega=\pi-2\pi/\ell$),
the constructed coefficient $q$ admits at each vertex $O$ a
representative with smooth leading angular coefficient $a_O$ satisfying
\begin{equation}\label{eq:firstmoment}
 q(O+r e_O(\theta))-1=a_O(\theta)+O(r^2),\qquad
 a_O>0,\quad M_1(a_O):=\frac1\pi\int_I a_O(\theta)e^{2\mathrm{i}\theta}\,d\theta=0 .
\end{equation}
Because any constant $a>0$ yields $M_1(a)=a\sin\omega/\pi>0$, the zero
moment in \eqref{eq:firstmoment} forces $a_O$ to vary in $\theta$, so
its angular derivative contributes
$\beta_O=\int_I|a_O'|^2\,d\theta>0$ per unit logarithmic radius.

Linear combinations of the incident waves and their conjugates
yield the first $m+1$ moments in \eqref{eq:angularmin} after
averaging in logarithmic radius. Even one plane wave gives two
moments. Each further feasible moment strictly increases the
minimum by Lemma~\ref{lem:angularmin},
\[
 0<\Gamma_j(\omega)<\Gamma_{j+1}(\omega)
 \qquad(1\le j\le m,\quad\omega>\omega_{m+1}).
\]
The smooth angular leading terms in Theorem~\ref{thm:main} give the
logarithmic order with a strictly larger coefficient, as shown
in \eqref{eq:smoothgap}. For one plane wave we can retain the minimizer $f_2$ from
\eqref{eq:angularmin} through the nonlinear construction, realizing the
exact Sobolev threshold together with the optimal energy constant.

\begin{theorem}\label{thm:attain}
Fix $k>0$, an incident direction $d_1\in \mathbb S^1$ and a bounded open
convex polygon circumscribed about a circle. Suppose every opening
$\omega$ exceeds $2\pi/3$. Every sufficiently small homothetic copy $D$ admits a real coefficient
$q$ satisfying \eqref{eq:target} on $D$ with $m=1$. At each vertex $O$ there are
$c_O,\rho_O>0$ such that $q-1\ge c_O$ almost everywhere in
$D_{\rho_O}$ and
\begin{equation}\label{eq:attain}
 \mathcal E_q(t,\rho)
 =c_O^2\Gamma_2(\omega)\log(\rho/t)+O(\rho^2)
 \qquad(0<t<\rho<\rho_O).
\end{equation}
The Sobolev equivalence in \eqref{eq:energyprofile} holds at every
vertex. Each $\omega\in(2\pi/3,\pi)$ occurs in such a polygon.
\end{theorem}

In \eqref{eq:attain} the number $c_O$ equals
$\operatorname*{ess\,inf}_{D_\rho}(q-1)$ for every sufficiently
small $\rho$ and can depend on the vertex and the scale of the
polygon. Hence $\Gamma_2(\omega)$ is the best universal multiplier
of the squared local gap for one incident plane wave.
For $m\ge2$, equality in the limiting energy bound requires a
further relation between the incident directions and the vertex
frame, derived in Proposition~\ref{prop:phase} of
Subsection~\ref{sec:phase}.

A related weighted estimate occurs in the analysis of transmission
eigenfunctions. In \cite[Theorem~1.2]{BP25} the $H^1$ hypothesis
concerns the two fields, with a $C^1$ coefficient and nonzero
contrast at the vertex. In Subsection~\ref{sec:endpoint} we show how
a localization of the weighted estimate in \cite{BP25} yields a
logarithmic lower bound with an implicit constant. The angular
moment argument gives the factor $c^2\Gamma_{m+1}(\omega)$ in
\eqref{eq:energylower}. Proposition~\ref{prop:constants} computes the
first two minima and compares them with the elementary bound
\eqref{eq:gammaone}.

\subsection{Converse scattering, geometric and spectral obstructions}
\label{sec:obstructions}
Whereas Theorems~\ref{thm:threshold} and~\ref{thm:attain} characterize
the $W^{1,p}$ Sobolev threshold and optimal Dirichlet energy under
nonscattering, three complementary obstructions govern low-regularity
coefficients, local polygon geometry and global spectral counts.

First, abandoning $H^1(D_\rho)$ in Theorem~\ref{thm:threshold} still
does not permit a bounded transparent contrast with $|q-1|\ge c>0$ to
converge to a constant in $L^1$-mean by jumping only on sets of
asymptotically zero density. For any measurable set $E\subset\R^2$ of
finite positive area, write $\langle f\rangle_E=|E|^{-1}\int_E f\,dx$
for the mean value of $f$ on $E$. At a single vertex $O$, vanishing
$L^1$-mean oscillation along shrinking sectors or annular sectors
already forces the local $L^1$-distance to $1$ to tend to zero under
transparency to a single plane wave.

\begin{theorem}\label{thm:oscillation}
Let $D,O$ be as in \eqref{eq:cornerenergy} and let $q$ satisfy
\eqref{eq:medium}. Fix $k>0$, $0\le\tau<1$ and a sequence
$r_n\downarrow0$, and put $E_n=A_{\tau r_n,r_n}$ and
$m_n=\langle q\rangle_{E_n}$ for all sufficiently large $n$.
\begin{enumerate}
\item[\textup{(i)}] If $q$ is transparent to some incident plane wave
  $v(\cdot;d)$ ($d\in\mathbb S^1$), then
  \begin{equation}\label{eq:meanosc}
   \langle |q-m_n|\rangle_{E_n}\longrightarrow0
   \quad\Longrightarrow\quad
   \langle |q-1|\rangle_{E_n}\longrightarrow0 .
  \end{equation}
\item[\textup{(ii)}] Consequently, if $q$ converges in $L^1$-mean at
  $O$ to a constant $q_O\ne1$ along a sequence $E_n$, or over the full
  sectors $D_\rho$ ($\tau=0$) in the sense that
  \begin{equation}\label{eq:L1corner}
   \lim_{\rho\downarrow0}\frac1{|D_\rho|}\int_{D_\rho}|q-q_O|\,dx=0
   \qquad(q_O\ne1),
  \end{equation}
  then $u^\infty(\cdot;d)\not\equiv0$ for every $d\in\mathbb S^1$.
  Conversely, if $|q-1|\ge c>0$ almost everywhere in $D_{r_{\rm loc}}$
  for some $r_{\rm loc}>0$, then transparency to any plane wave forces
  $\liminf_{n\to\infty}\langle |q-m_n|\rangle_{E_n}>0$.
\end{enumerate}
\end{theorem}

\begin{remark}\label{rem:lowreg}
Prior corner-scattering theorems in Subsection~\ref{sec:prior} rely on
H\"older continuity (\cite{HSV16,SS25}), Dini continuity (\cite{SS21}),
analytic or $C^{j,\mu}\cap C^{1,1}$ interior extensions (\cite{CV23}),
or pointwise power-rate asymptotics (\cite{CX21,X22,RX26}) of $q$ up to
the corner $O$ with nonzero contrast limit(s). By contrast,
Theorem~\ref{thm:oscillation} requires only $q\in L^\infty(\R^2;\R)$ and
vanishing $L^1$-mean oscillation on a sequence of shrinking sectors or
annular sectors $E_n$ (for example, it holds for any bounded coefficient
in $\mathrm{VMO}(D)$ or any bounded coefficient satisfying
\eqref{eq:L1corner}, even if $q$ fails to have a pointwise limit or
exhibits $O(1)$ jumps on sets of asymptotically zero density). Notice
that part~\textup{(ii)} follows immediately from part~\textup{(i)}
because
$\langle |q-m_n|\rangle_{E_n}\le 2\langle |q-q_O|\rangle_{E_n}$ and
$\langle |q-1|\rangle_{E_n}\ge |q_O-1|-\langle |q-q_O|\rangle_{E_n}$.
\end{remark}

Second, unlike Theorem~\ref{thm:oscillation}, imposing a definite
contrast sign $\sigma(q-1)\in[c,C]$ near a vertex imposes strict local
angle and global side-count restrictions, explaining the critical
threshold $\omega_{m+1}=(m+1)\pi/(m+2)$ in \eqref{eq:angularmin} and
Theorem~\ref{thm:threshold}.

\begin{theorem}\label{thm:necessary}
Let $D\subset\R^2$ be a bounded open convex polygon and let
$q\in L^\infty(\R^2;\R)$ satisfy $K_q\subseteq\overline D$.
Fix $k>0$ and $m\ge1$ pairwise nonparallel directions
$d_1,\ldots,d_m\in \mathbb S^1$. Suppose there exist weak solutions
$u_i\in H^1_{\rm loc}(\R^2)$ satisfying
\[
 (\Delta+k^2q)u_i=0\quad\text{in }\R^2,\qquad
 \supp(u_i-e^{\mathrm{i}kd_i\cdot x})\subseteq\overline D\quad(1\le i\le m).
\]
Let $O$ be a vertex with interior angle $\omega<\pi$. Assume that for some
$r_{\rm loc}>0$, $0<c\le C<\infty$ and $\sigma\in\{1,-1\}$,
\[
 0<c\le H:=\sigma(q-1)\le C
 \quad\text{a.e. in }D\cap B_{r_{\rm loc}}(O).
\]
Then
\[
                  \omega>\frac{m+1}{m+2}\pi .
\]
If the hypothesis holds at each vertex, with possibly different
signs, radii and bounds, the number of sides satisfies
$\ell\ge2m+5$.
\end{theorem}

For $m\ge2$, Proposition~\ref{prop:linnecessary} in
Subsection~\ref{sec:linnecessary} strengthens this obstruction whenever
a common first variation of fixed sign near each vertex admits local
linearized corrections for all $m$ waves, raising the side lower bound
from $\ell\ge2m+5$ to the sharp threshold $\ell\ge4m+3$ of
Theorem~\ref{thm:main}.

Third, a strict global contrast sign throughout any bounded Lipschitz
domain $D\subset\R^2$ restricts the number of simultaneously transparent
directions through the Dirichlet spectrum of $-\Delta$ on $D$, for both
$q>1$ and $0<q<1$. Denote the Dirichlet eigenvalues of $-\Delta$ on $D$
in nondecreasing order, with multiplicities, by $\lambda_j(D)$, and for
the clamped buckling problem set
\begin{equation}\label{eq:buckling}
 \Lambda_j(D)=\inf_{\substack{E\subset H^2_0(D)\\ \dim E=j}}
    \ \max_{0\ne w\in E}
    \frac{\|\Delta w\|_{L^2(D)}^2}{\|\nabla w\|_{L^2(D)}^2}.
\end{equation}

\begin{theorem}\label{thm:band}
Fix $k>0$ and $m\ge1$ pairwise nonparallel directions
$d_1,\ldots,d_m\in \mathbb S^1$. Let $D\subset\R^2$ be a bounded
Lipschitz domain, let $q\in L^\infty(\R^2;\R)$ satisfy
\eqref{eq:medium}, and suppose there exist weak solutions
$u_i\in H^1_{\rm loc}(\R^2)$ satisfying
\[
 (\Delta+k^2q)u_i=0\quad\text{in }\R^2,\qquad
 \supp(u_i-e^{\mathrm{i}kd_i\cdot x})\subseteq\overline D\quad(1\le i\le m).
\]
Suppose one of the following two contrast conditions holds almost
everywhere in $D$:
\begin{enumerate}
\item[\textup{(i)}] $q>1$, with $b:=\operatorname*{ess\,sup}_D q$ and
  $I_b:=(k^2,bk^2]$;
\item[\textup{(ii)}] $0<q<1$, with $b:=\operatorname*{ess\,inf}_D q$ and
  $I_b:=[bk^2,k^2)$.
\end{enumerate}
Each sign condition implies $K_q=\overline D$. In either case, $I_b$
contains at least $2m$ Dirichlet eigenvalues of $-\Delta$ on $D$, counted
with multiplicity, and
\begin{equation}\label{eq:area}
            k^2 |D|\max(1,b)>4\pi m .
\end{equation}
Both the eigenvalue count and \eqref{eq:area} remain valid even when
$\operatorname*{ess\,inf}_D|q-1|=0$. Moreover, in case~\textup{(ii)} one
has $\Lambda_{2m}(D)<k^2$.
\end{theorem}

On a regular $\ell$-gon $P_R$ of inradius $R$, \eqref{eq:area} yields a
lower bound on $\operatorname*{ess\,sup}_{P_R} q$ of order $(kR)^{-2}$
for every transparent positive-contrast medium; Corollary~\ref{cor:scale}
in Section~\ref{sec:spectral} pairs this bound with Theorem~\ref{thm:main}
to establish the sharp scaling $b_*(R)\asymp(kR)^{-2}$ as
$R\downarrow0$.

\subsection{Proof strategy and organization of the paper}
The proofs of our main results combine four distinct analytical
mechanisms tailored to constructive matching, vertex asymptotics,
variational regularity and spectral projection.

\begin{enumerate}
\item[\textup{(1)}] Nonlinear boundary-layer construction for
  Theorem~\ref{thm:main}
  \textup{(Sections~\ref{sec:wedgejets}--\ref{sec:close})}.
  Classical multi-direction invisibility constructions either match only
  finitely many observation directions or weak-scattering regimes
  \cite{BCN15,AG26} (noting that for real media in
  \cite[Proposition~4.3]{BCN15}, forward vanishing forces full-angle
  vanishing for one wave), or rely on linearized Devaney commuting
  products \cite{Dev78,Abney25,HG16} whose source has integral zero and
  must change sign. Enforcing $q-1\ge c>0$ throughout $D$ meets two
  barriers: a radial positive core cannot suppress scattering
  (Theorem~\ref{thm:band}), and our weighted right inverse along
  $\partial\Omega$ loses $2m-1$ powers of the boundary distance whereas vertex
  differences of corrections begin at degree three ($3<2m-1$ for
  $m\ge3$). We resolve the vertex equations nonlinearly via angular
  moment design and kernel perturbations in
  Sections~\ref{sec:wedgejets}--\ref{sec:angular}
  (Lemmas~\ref{lem:wedgejets}, \ref{lem:explicitopening}
  and~\ref{lem:lowinverse}, Theorem~\ref{thm:wedge}), extend them to a
  positive boundary layer with
  high-order side residuals in Section~\ref{sec:geometry}
  (Lemmas~\ref{lem:positive}--\ref{lem:outside}), invert the exterior-layer
  problem modulo finite brackets in Section~\ref{sec:inverse}
  (Lemmas~\ref{lem:dimension}--\ref{lem:products}), surjectively match
  finitely many circular harmonics of a positive radial core while
  eliminating the orthogonal skew parameters in
  Sections~\ref{sec:finitecore}--\ref{sec:match}
  (Lemmas~\ref{lem:finitecore}--\ref{lem:skewresidual}), and close the
  contraction in Section~\ref{sec:close}, refining to $\ell\ge4m+3$ via
  power-by-power reduction in the linearized angular-moment kernel (Subsection~\ref{sec:sides}).

\item[\textup{(2)}] Singular harmonic duality and quadric
  divisibility for Theorem~\ref{thm:necessary} and
  Proposition~\ref{prop:linnecessary}
  \textup{(Section~\ref{sec:necessary}, Subsections~\ref{sec:angles}
  and~\ref{sec:linnecessary})}.
  In Subsection~\ref{sec:angles}, conjugating the $m$ plane waves forms a
  $2m$-wave family whose linear combinations vanish to prescribed order
  $j\le m$ at a vertex via Vandermonde systems. Corner elliptic decay
  \cite[Lemma~2.2]{SS25} yields $O(r^{j+2})$ bounds for the scattered
  differences, allowing cutoff integration against singular harmonic
  test functions and weak-star convergence of logarithmic
  radial averages to $m+1$ vanishing angular moments; testing against
  extremal nonnegative cosine polynomials \cite{GS00} forces
  $\omega>\omega_{m+1}$. In Subsection~\ref{sec:linnecessary}, taking a
  local Laplace transform on the dual tube domain converts a signed
  common first variation into holomorphic divisibility of order $2m$ on
  the characteristic quadric, raising the
  angular-moment vanishing order from $m+1$ to $2m$ ($m\ge2$) and yielding
  $\ell\ge4m+3$ (Remark~\ref{rem:linearsharp}).

\item[\textup{(3)}] Obstacle variational stability, curvature
  lifting and blow-up analysis for Theorems~\ref{thm:threshold},
  \ref{thm:attain} and~\ref{thm:oscillation}
  \textup{(Section~\ref{sec:necessary},
  Subsections~\ref{sec:angularmin}--\ref{sec:phase})}.
  Subtracting the moment estimates at two radii removes contrast-sign
  assumptions and gives the essential oscillation bound in
  Theorem~\ref{thm:threshold}. On any finite-energy annular sector,
  connectedness fixes a constant sign $\sigma\in\{1,-1\}$ for $q-1$, and logarithmic
  radial coordinates convert $\mathcal E_q(t,\rho)$ into slices to
  which the Lewy--Stampacchia stationarity identity \eqref{eq:defect} of
  Lemma~\ref{lem:angularmin} applies directly, yielding
  $c^2\Gamma_{m+1}(\omega)\log(\rho/t)$ (with $s=1,2$ evaluated in
  Proposition~\ref{prop:constants} and limiting behavior in
  Proposition~\ref{prop:limits} of Appendix~\ref{sec:asym}; multi-wave
  equality restrictions are derived in Proposition~\ref{prop:phase}). The
  even-power Taylor expansion of Theorem~\ref{thm:main} settles the
  $W^{1,p}$ ($p<2$) equivalence. For $m=1$ in Subsection~\ref{sec:attain},
  we feed the $C^{1,1}$ normalized minimizer
  $\tilde f_2=f_2/f_2(\omega/2)$ directly into the biharmonic-principal
  one-wave operator, inject a compactly supported $r^6$ angular mode to
  raise the $r^2$-coefficient along its contact set
  $\{\tilde f_2=h_{\min}\}$, lock $\tilde f_2$ using the leading angular
  Gram moments, and relax the
  layer-inverse regularity to $W^{4,\infty}$ and $W^{2,\infty}$ to prove
  Theorem~\ref{thm:attain}. Finally, quadratic rescaling
  $W_n=r_n^{-2}(u-v)(O+r_n x)$ reduces Theorem~\ref{thm:oscillation} to
  a constant-forcing Poisson equation on the vertex sector,
  where the two-ray argument \cite[Lemma~3.9]{SS25} forces the limit to
  equal $1$.

\item[\textup{(4)}] Spectral projection and Li--Yau area bounds for
  Theorem~\ref{thm:band} and Corollary~\ref{cor:scale}
  \textup{(Section~\ref{sec:spectral})}.
  Linear independence of the $2m$ signed plane waves generates a
  $2m$-dimensional subspace $\mathcal W\subset H^2_0(D)$ of scattered
  corrections on which the Helmholtz form
  $A(w)=\|\nabla w\|_2^2-k^2\|w\|_2^2=k^2\int_D(q-1)|u|^2$ has a fixed
  sign. Expanding in Dirichlet eigenfunctions traps at least $2m$
  eigenvalues in $I_b$ (and gives $\Lambda_{2m}(D)<k^2$ for $0<q<1$),
  while the strict Li--Yau inequality \cite{LY83} gives \eqref{eq:area}.
  Combining \eqref{eq:area} with the small-domain upper bound of
  Section~\ref{sec:close} establishes $b_*(R)\asymp(kR)^{-2}$ in
  Corollary~\ref{cor:scale}.
\end{enumerate}

Section~\ref{sec:conclusions} synthesizes the material regularity picture
and discusses remaining open problems on minimal side counts for $m>1$,
multi-wave optimal energy constants and negative-contrast constructions,
while Appendix~\ref{sec:asym} derives the endpoint asymptotics of
$\Gamma_s(\omega)$.

\section{Linear and quadratic angular moments}
\label{sec:wedgejets}
The vertex construction will impose finitely many conditions on the
leading ($r^0$) angular coefficient $H_0$ in Lemma~\ref{lem:wedgejets}
(and $h_0=H$ in Section~\ref{sec:angular}). Linear moments remove the
first-order resonances, while quadratic moments will supply the missing
directions in the linearization of the reduced nonlinear matching
equations \eqref{eq:reduced}.

Use polar coordinates $(r,\theta)$ at a vertex, with the inward
bisector at angle zero and opening $2T\in(0,\pi)$. Set
$I=(-T,T)$, $z=e^{\mathrm{i}\theta}$, $t=z^2$. For $H\in L^2(I;\R)$
and $c\in\mathbb Z$ extend the moment in \eqref{eq:firstmoment} to
\begin{equation}\label{eq:sectormom}
 M_c(H)=\frac1\pi\int_I H(\theta) z^{2c}\,d\theta .
\end{equation}
For integers $a,b\ge0$ with $ab=0$ put $d_0=a+b$. The regular
free wave of frequency one starting with $r^{d_0}z^{b-a}$
has terms $r^{d_0+2s}\nu_s$, where
\[
 \nu_0=z^{b-a},\qquad \nu_s=-\frac{\nu_{s-1}}{4s(d_0+s)}
 \quad(s\ge1).
\]
Its first variation for the potential $1+\chi H$ at $\chi=0$
with unchanged Cauchy data at $-T$ has terms $r^{d_0+2s}w_s$,
defined by
$w_0=0$ and
\begin{equation}\label{eq:retangular}
 w_s''+(d_0+2s)^2 w_s=-w_{s-1}-H \nu_{s-1},
 \qquad w_s(-T)=w_s'(-T)=0
 \quad(s\ge1).
\end{equation}
For integers $\kappa>0$ and $0\le i<\kappa$, write
\begin{equation}\label{eq:oscweights}
 \beta_{\kappa,0}=1,\qquad
 \beta_{\kappa,i}=\prod_{u=1}^i\frac1{4u(\kappa-u)}\quad(i\ge1).
\end{equation}
For $j\ge2$ put $\kappa=d_0+2j$ and define
\begin{equation}\label{eq:angularQ}
 Q_{abj}(H)=\sum_{s=1}^{j-1}
    \beta_{\kappa,j-1-s}\frac1\pi\int_I z^\kappa H w_s\,d\theta .
\end{equation}
Only the term $s=1$ occurs for $j=2$. Lemma~\ref{lem:wedgejets} first
produces an angular coefficient $H_0$ close to one on a sufficiently
wide sector. Full rank of the joint differential of \eqref{eq:angularrows} will
allow perturbations of the quadratic forms $Q_{abj}$ in
\eqref{eq:angularQ} while preserving the linear moments $M_1,\ldots,M_K$
in \eqref{eq:sectormom}.

\begin{lemma}\label{lem:wedgejets}
Fix an integer $K\ge2$ and $0<\vartheta<1$. For every $2T<\pi$
sufficiently close to $\pi$ there exists a real even
$H_0\in C^\infty(\bar I)$ such that $|H_0-1|<\vartheta$ throughout
$I$, $H_0=1$ near both endpoints, and
\begin{equation}\label{eq:angularrows}
 M_c(H_0)=0\quad(1\le c\le K),\qquad
 Q_{abj}(H_0)=0\quad(j\ge2,\ ab=0,\ a+b+2j\le K+1).
\end{equation}
At $H_0$ the differential of the complex rows in
\eqref{eq:angularrows}, viewed as a real map, is onto using
real smooth tests supported in a fixed compact subinterval of $I$.
\end{lemma}

\begin{proof}
Extend $H$ by zero over the gap in the circle $\R/\pi\mathbb Z$.
In this section $[f]_N=\pi^{-1}\int_{-\pi/2}^{\pi/2}f t^{-N}\,d\theta$
denotes the Fourier coefficient of $t^N$. We extend $M_c$ to
arbitrary circle inputs by $M_c(H)=[H]_{-c}$, consistently with
\eqref{eq:sectormom} on zero extensions. On $\ker(M_1,\ldots,M_K)$ we first replace $Q_{abj}$ in
\eqref{eq:angularQ} by quadratic forms $\widehat Q_{abj}$ on the entire
circle. For arbitrary real $H\in L^2(\R/\pi\mathbb Z)$
put $U=1+\chi H$ and $f_0=1$. The recursion
\begin{equation}\label{eq:jetrec}
 [f_s]_N=
 \begin{cases}
 -[U f_{s-1}]_N/\big(4(a+s-N)(b+s+N)\big),
           &N\notin\{a+s,-b-s\},\\
 0,        &N\in\{a+s,-b-s\}
 \end{cases}
\end{equation}
gives the angular factors $z^{b-a}f_s$ at degree $d_0+2s$
upon omitting both resonant modes. Indeed the angular exponent is
$b-a+2N$, giving the denominator $4(a+s-N)(b+s+N)$ in \eqref{eq:jetrec} upon
applying $\Delta$. Each multiplier maps $L^2$ to $H^2$ on the circle.
Since $H^2$ embeds in $C^1$, the recursion defines continuous
polynomial functions of $U$ with values in $H^2$.

Let $f_s^{(i)}$ denote the coefficient of $\chi^i$ and put
$c=b+j$. Define $\widehat Q_{abj}$ as the coefficient of
$\chi^2$ in $[U f_{j-1}]_{-c}$. For $1\le s<j$,
\[
 -\frac1{4(a+s+c)(b+s-c)}
   =\frac1{4(j-s)(\kappa-j+s)} .
\]
Hence unrolling the second-order recursion at $N=-c$ gives
\[
 \widehat Q_{abj}(H)=
 \sum_{s=1}^{j-1}\beta_{\kappa,j-1-s}[H f_s^{(1)}]_{-c}.
\]
We claim $\widehat Q_{abj}=Q_{abj}$ when $H$ is supported in
$\bar I$ on the circle and $M_1(H)=\cdots=M_K(H)=0$.
Indeed $z^{b-a}f_s^{(0)}=\nu_s$ and $[f_s^{(1)}]_N$ is a
multiple of $[H]_N$. At each $1\le s\le j-1$ both omitted
resonance equations hold to first order, by the vanishing
moments and reality. Set $\widetilde w_s=z^{b-a}f_s^{(1)}$, with $\widetilde w_0=0$.
On $I$ we have
\[
 \widetilde w_s''+(d_0+2s)^2\widetilde w_s
   =-\widetilde w_{s-1}-H\nu_{s-1}.
\]
In \eqref{eq:retangular} the Cauchy data at $-T$ vanish, whereas
\eqref{eq:jetrec} prescribes Fourier coefficients. Subtracting the
equation for $\widetilde w_s$ above from \eqref{eq:retangular} gives,
by induction,
\[
   w_s-\widetilde w_s\in
   \operatorname{span}\{z^{\pm(d_0+2r)}:1\le r\le s\}
   \quad\text{on }I .
\]
The lower frequencies are nonresonant at the next step. For
$1\le r\le s<j$ we have
\[
 \frac1\pi\int_I z^\kappa H z^{\pm(d_0+2r)}\,d\theta
 =
 \begin{cases}
 M_{d_0+j+r}(H),& +,\\
 M_{j-r}(H),& - .
 \end{cases}
\]
Both entries vanish since $1\le j-r\le d_0+j+r\le \kappa-1\le K$.
Thus $\widehat Q=Q$ on $\ker M$, where $M=(M_1,\ldots,M_K)$.
In particular, for $H\in\ker M$,
\[
   d\widehat Q(H)[G]=dQ(H)[G]\qquad (G\in\ker M).
\]
The joint differentials $(dM,d\widehat Q)(H)$ and $(dM,dQ)(H)$ on
sector inputs therefore have the same kernel, and hence the same rank.

Choose an integer $L>2(K+1)$. For a finite set $S$ of positive
multiples of $L$ take
\[
 H_{\rm per}=1+\eta\sum_{N\in S}(t^N+t^{-N})
\]
with $\eta>0$ small. All Fourier indices in \eqref{eq:jetrec} are multiples of $L$, so
all $M_c$ ($1\le c\le K$) and $\widehat Q_{abj}$ vanish at $H_{\rm per}$. We
show that $S$ can be chosen so that $(dM,d\widehat Q)(H_{\rm per})$ is onto.
For $M_c$ ($1\le c\le K$) use the variations $t^c+t^{-c}$ and
$\mathrm{i}(t^{-c}-t^c)$. For the quadratic forms $\widehat Q_{abj}$ with fixed
$c=b+j$ use
\[
         t^{N+c}+t^{-N-c},\quad \mathrm{i}(t^{-N-c}-t^{N+c}),
         \qquad N\in S .
\]
Both variations annihilate $M_1,\ldots,M_K$. In $\widehat Q_{a'b'j'}$ with $b'+j'=c'$, these two variations interact
only with the coefficient of $t^N$ in $H_{\rm per}$ and only when $c'=c$, by
reduction of the indices modulo $L$ and $1\le c,c'\le K$.
The resulting entries are $\eta(-1/4)^{j-1}R_{abj}(N)$ and
$\mathrm{i}$ times that number, where $R_{abj}$ is a rational function.
To define it, arrange one $N$, one $-c-N$ and $j-2$ zeros in
all possible distinct orders. With $N_r$ the partial sums of
such an arrangement, sum the products
\begin{equation}\label{eq:jetproducts}
           \prod_{r=1}^{j-1}
           \frac{1}{(a+r-N_r)(b+r+N_r)} .
\end{equation}
Formula \eqref{eq:jetproducts} follows by selecting the two nonconstant factors in
\eqref{eq:jetrec}, including the final multiplication by $U$.
For the chosen large $N$ each intermediate index in
\eqref{eq:jetproducts} is nonresonant. After both shifts the
second denominator factor is $r-j$.

For a given $c$ the functions $R_{abj}$ are independent.
We distinguish the rows by their largest positive pole
$N_*=a+j-1$.
Indeed when only the change $-c-N$ has occurred the two
factors are $a+r+c+N$ and $r-j-N$. When only $N$ has occurred
the positive poles are at $a+r$. A pole at $N_*$ can therefore
come only from arrangements with $-c-N$ last. It is simple,
and its residue is nonzero. To see this put $h=j-2$.
Apart from the common nonzero residue factor $-1/(d_0+2j-2)$,
the sum, indexed by the number $s$ of initial zeros, is
\begin{align*}
 &\sum_{s=0}^{h}
   \prod_{r=1}^s\frac{1}{r(d_0+r)}
   \prod_{r=s+1}^{h}\frac{1}{(r-h-1)(d_0+h+1+r)}\\
 &=\frac{d_0!}{h!(d_0+2h+1)!}
    \sum_{s=0}^{h}(-1)^{h-s}\binom hs
           \frac{(d_0+h+1+s)!}{(d_0+s)!}
   =\frac{d_0!(h+1)(d_0+h+1)}{(d_0+2h+1)!}.
\end{align*}
For the first product we used $ab=0$. For the last equality
write $(x)_u=x(x+1)\cdots(x+u-1)$ and
$\nabla_+ f(x)=f(x+1)-f(x)$. Then
\[
 \nabla_+ (x)_u=u(x+1)_{u-1},\qquad
 \nabla_+^h (x)_{h+1}=(h+1)!(x+h).
\]
Apply this formula for $\nabla_+^h$ at $x=d_0+1$ to obtain the second
equality in the display above.
The largest poles are distinct for fixed $c$. If $b=0$
they are $a+c-1$ with $j=c$, and if $b>0$ they are $j-1<c-1$
with $a=0$ and $b=c-j$. Taking the largest pole of any proposed
nonzero relation proves independence.

Evaluation at positive multiples of $L$ thus spans the row space
for each $c$, since a rational function with infinitely many
zeros is identically zero. Take for $S$ the union of finite
spanning lists. Select $N_g$ variations $g_1,\ldots,g_{N_g}$
in even and odd pairs so that the corresponding square
differential is invertible for every $\eta>0$.
Fix $\eta$ small enough that $\|H_{\rm per}-1\|_\infty<\vartheta/3$.

Finally take smooth even cutoffs $0\le\rho_T\le1$ compactly
supported in $I$, tending pointwise to one in $(-\pi/2,\pi/2)$
as $T\uparrow\pi/2$. Use
\[
 H=\mathbf 1_I+\rho_T(H_{\rm per}-1)+\sum_{i=1}^{N_g} y_i\rho_T g_i .
\]
The constant and coefficient functions in this affine expression
converge in $L^2$ to $H_{\rm per},g_1,\ldots,g_{N_g}$, respectively.
Treat the coefficient functions in this affine expression for $H$ as
$L^2$ parameters in the implicit function theorem
\cite[Theorem~15.1]{Deimling85}. At the limiting functions and $y=0$,
both $M_c$ ($1\le c\le K$) and $\widehat Q_{abj}$ vanish and their
derivative in $y$ is invertible. Hence there is a unique small $y$
for every $T$ sufficiently close to $\pi/2$. Reflection conjugates
the rows and negates the odd parameters, so uniqueness forces
those parameters to vanish. The derivative remains invertible
on the chosen variations, now supported strictly inside $I$.
As $y\to0$ and the variations are uniformly bounded, restriction to $I$ gives $H_0$ with $|H_0-1|<\vartheta$ on $I$ and $H_0=1$
near $\pm T$. The identity $\widehat Q=Q$ on $\ker M$ transfers both
vanishing of \eqref{eq:angularrows} and surjectivity of its joint
differential to \eqref{eq:angularrows}.
\end{proof}

To reach the explicit bound $\ell\ge4m+3$ in Theorem~\ref{thm:main}, we
prescribe the opening $2T$ and allow $\|H\|_\infty$ to depend on $K$ and
$T$.
\begin{lemma}\label{lem:explicitopening}
Let $K\ge2$ be an integer and assume
\[
                 0<\pi-2T<\frac{\pi}{K+1}.
\]
There is a real even $H\in C^\infty(\bar I)$ satisfying
\eqref{eq:angularrows}, with $H\ge1$ on $I$ and $H=1$ near both
endpoints. The joint differential of \eqref{eq:angularrows} (as in
Lemma~\ref{lem:wedgejets}) is onto using real variations compactly
supported in $I$.
\end{lemma}
\begin{proof}
Work on the circle $\R/\pi\mathbb Z$ with the linear rows $M_c$
and the periodic quadratic rows $\widehat Q_{abj}$ of
Lemma~\ref{lem:wedgejets}. Set $L=K+1$. Choose
$\pi-2T<g<\pi/L$ and mark $L$ closed intervals of length $g$
centered at $\pi/2+\nu\pi/L$ for $0\le\nu<L$. Their complement
$U$ consists of $L$ open arcs with $\bar U\subset I$. Take a
smooth even $\pi/L$-periodic function $H_*$ which is positive on
$U$ and zero elsewhere. For instance, translate the same symmetric
smooth cutoff function, positive throughout the interior of its support,
to each of the arcs. All derivatives of $H_*$ vanish at their endpoints. Its Fourier
indices are multiples of $L$, so \eqref{eq:jetrec} shows that all $M_c$
($1\le c\le K$) and $\widehat Q_{abj}$ vanish at $H_*$.

We prove that their joint differential is onto on
$C^\infty_c(U;\R)$. For a quadratic row put $c=b+j$.
With the Fourier convention of Lemma~\ref{lem:wedgejets}, its
differential has the form
\begin{equation}\label{eq:explicitmult}
 d\widehat Q_{abj}(H_*)[G]
    =\sum_{N\in\mathbb Z}[H_*]_N\,r_{abj}(N)\,[G]_{-c-N}.
\end{equation}
Except at finitely many integers, $r_{abj}(N)$ is the value of
the real rational function $(-1/4)^{j-1}R_{abj}(N)$ in
\eqref{eq:jetproducts}. Indeed, in the recursion with its final
multiplication, place one coefficient of $H_*$ and one of $G$
in two distinct positions. The other positions contribute the
constant one. The partial sums of indices then give exactly the
products in \eqref{eq:jetproducts}. Partial sums $0,-c$ cannot
be resonant at intermediate steps $1,\ldots,j-1$. Partial sums
$N,-c-N$ can be resonant only for finitely many $N$.
At a resonant $N$ define $r_{abj}(N)$ by the recursion
with the resonant modes omitted. All series here converge with every fixed
number of derivatives by smoothness of $H_*$ and polynomial
growth of the multipliers.

Suppose a real linear combination of the real and imaginary parts of
$dM_c(H_*)$ ($1\le c\le K$) and $d\widehat Q_{abj}(H_*)$ vanishes for
all $G\in C^\infty_c(U;\R)$. Write
$D_\theta=(2\mathrm{i})^{-1}\partial_\theta$, so $D_\theta t^N=Nt^N$. By
\eqref{eq:explicitmult} the density of the resulting functional
vanishes on $U$ and has the form
\[
     F(\theta)+
     \sum_{1\le |c|\le K} t^c \sum_{N\in\mathbb Z}
                         [H_*]_N r_c(N)t^N .
\]
Here $F$ is a trigonometric polynomial containing the linear rows
and any exceptional Fourier terms. For $c>0$, $r_c$ is a complex
linear combination of the rational functions for that $c$.
For the conjugate terms we have $r_{-c}(N)=\overline{r_c(-N)}$
at real regular arguments, since $H_*$ is real. At poles set the
Fourier multiplier equal to zero, including any discrepancy in $F$.
If any $d\widehat Q_{abj}(H_*)$ occurs with a nonzero coefficient,
at least one $r_c$ is nonzero by the distinct largest poles proved in
Lemma~\ref{lem:wedgejets}.

Choose a nonzero polynomial $A$ clearing the denominators of
all $r_c(X-c)$. The identity
$A(D_\theta)(t^c f)=t^c A(D_\theta+c)f$ gives on $U$
\begin{equation}\label{eq:explicitode}
       F_1(\theta)+\sum_{1\le |c|\le K}t^c P_c(D_\theta)H_*=0,
       \qquad P_c(X)=A(X+c)r_c(X).
\end{equation}
Each $P_c$ is a polynomial and $F_1$ is a trigonometric
polynomial, again absorbing finitely many exceptional terms.
At any endpoint of $U$, all derivatives of the sum in
\eqref{eq:explicitode} vanish. Taking one-sided limits of the
identity and all its derivatives shows that $F_1$ is identically
zero by analyticity.

If any $P_c$ is nonzero, let $a$ be their largest degree.
The coefficient of $D_\theta^a H_*$ is a nonzero Laurent polynomial
in $t$ with exponents between $-K$ and $K$, since the powers
$t^c$ are distinct. It has at most $2K$ zeros on this circle.
At least one of the $2L$ endpoints is therefore a regular point
of the homogeneous differential equation. Uniqueness with zero
initial data forces $H_*$ to vanish on an adjacent open subarc
of $U$, contradicting positivity. For $a=0$ this follows directly
by division by the coefficient. Thus the coefficients of all quadratic forms $d\widehat Q_{abj}(H_*)$
in the linear relation vanish. Since the real and imaginary parts of
$dM_c(H_*)$ ($1\le c\le K$) are independent on any open arc, the joint
differential $(dM,d\widehat Q)(H_*)$ is surjective on $C^\infty_c(U;\R)$.

Reflection preserves $U$ and conjugates all periodic rows.
At the even function $H_*$ we may thus select real even and odd
tests $G_i\in C^\infty_c(U;\R)$ forming an invertible square
differential, by taking even parts for real target coordinates
and odd parts for imaginary ones. Apply the implicit function theorem \cite[Theorem~15.1]{Deimling85}
to $(M,\widehat Q)$ at
\[
             H_*+\eta\mathbf 1_I+\sum_i y_i G_i .
\]
For small $\eta>0$ it gives $y=O(\eta)$ and the $y$-differential of
$(M,\widehat Q)$ on $\{G_i\}$ remains invertible. Uniqueness forces the odd
coefficients to vanish. On the union of the supports of the
tests, $H_*$ has a strictly positive minimum, so for sufficiently
small $\eta$ we have $H_*+\sum_i y_i G_i\ge0$ everywhere.
Divide the resulting function by $\eta$ and restrict to $I$.
It is at least one and equals one near the endpoints.
Homogeneity of $M_c$ and $\widehat Q_{abj}$ preserves their zeros and
the rank of their joint differential. The equality $\widehat Q=Q$ on
$\ker M$, proved in Lemma~\ref{lem:wedgejets}, transfers both vanishing
of \eqref{eq:angularrows} and surjectivity of its joint differential to
Lemma~\ref{lem:explicitopening}.
\end{proof}

\section{Cauchy matching at a vertex}\label{sec:angular}
We now solve the nonlinear matching conditions for the whole
family at frequency one. The linearized system has infinitely
many independent coordinates and a finite set of dependent ones.
The quadratic conditions of Section~\ref{sec:wedgejets} will
resolve the dependent coordinates in \eqref{eq:deficit}.

Keep $I=(-T,T)$ and $z=e^{\mathrm{i}\theta}$. Write $n=2m$ for the number
of directions including the negatives, and identify each original
direction $p\in\{d_1,\ldots,d_m\}$ in the local frame with the unit
complex number $\xi_p=p_1+\mathrm{i}p_2$. Their squares are distinct.
Throughout this section take $K=3n$ and choose $2T$ as in
Lemma~\ref{lem:wedgejets} with $\vartheta=1/2$, writing $H$ for the
resulting angular function $H_0$.
Constants may depend on the opening, $H$ and the direction list.

\subsection{Angular moment equations}
We encode both Cauchy conditions at the second ray by one
sequence of complex moments for each incident wave.
For a real parameter $\epsilon$ consider the sector contrast
\[
 \epsilon h(r,\theta),\qquad
 h(r,\theta)=
 \begin{cases}
   \displaystyle\sum_{b\ge0}r^{2b}h_b(\theta),&\theta\in I,\\
   0,&\theta\notin\bar I,
 \end{cases}
\]
where the $h_b$ are real. For a free wave $v$ seek $u=v+\epsilon W$ with $W$ starting
in degree two and having zero Cauchy data on both rays. Thus
\[
 (\Delta+1)W=-g,\qquad g=h(v+\epsilon W).
\]
In the rest of the section $[f]_j$ denotes the coefficient of
$r^j$ in a radial series, with $[f]_j=0$ for $j<0$. Starting
at $-T$, determine the coefficients of $W$ from
\begin{equation}\label{eq:retarded}
 [W]_{J+2}(\theta)=-\int_{-T}^\theta
  \frac{\sin((J+2)(\theta-t))}{J+2}
  \big([g]_J+[W]_J\big)(t)\,dt,\qquad J\ge0 .
\end{equation}
For $J\ge0$ put $\kappa=J+2$. With the weights
\eqref{eq:oscweights}, define
\begin{equation}\label{eq:row}
 E_J(v)=\frac1\pi\sum_{i=0}^{\lfloor J/2\rfloor}
    \beta_{\kappa,i}\int_I z^\kappa [g]_{J-2i}\,d\theta .
\end{equation}
Put $\mu_\kappa(f)=\pi^{-1}\int_I z^\kappa f\,d\theta$.
By \eqref{eq:retarded}, vanishing of $[W]_\kappa$ and its angular
derivative at $T$ is equivalent to
$\mu_{\pm \kappa}([g]_J+[W]_J)=0$ for both signs.
Assume the endpoint conditions through degree $\kappa-1$.
For $1\le i\le\lfloor J/2\rfloor$, integration by parts twice
in the oscillator equation yields
\[
 \begin{aligned}
  \mu_\kappa([g]_{J-2i}+[W]_{J-2i})
    &=\big(\kappa^2-(\kappa-2i)^2\big)\mu_\kappa([W]_{\kappa-2i}) =4i(\kappa-i)\mu_\kappa([W]_{\kappa-2i}).
 \end{aligned}
\]
Successive substitution, using $[W]_0=[W]_1=0$, gives
$\mu_\kappa([g]_J+[W]_J)=E_J(v)$.
Since $\mu_{-\kappa}(f)=\overline{\mu_\kappa(\bar f)}$ and the recursion
commutes with conjugation, induction gives, for a family
$\mathcal V$ closed under conjugation,
\[
 \begin{aligned}
  &[W]_\kappa(T)=[W]_\kappa'(T)=0
      &&(\kappa\ge2,\ v\in\mathcal V)\\
  &\qquad\Longleftrightarrow\quad E_J(v)=0
      &&(J\ge0,\ v\in\mathcal V).
 \end{aligned}
\]
Here $W$ is the correction for $v$. For plane waves, the even
radial powers of $h$ give
\[
 [e^{-\mathrm{i}p\cdot x}]_J=(-1)^J[e^{\mathrm{i}p\cdot x}]_J,\qquad
 E_J(e^{-\mathrm{i}p\cdot x})=(-1)^J E_J(e^{\mathrm{i}p\cdot x}).
\]
It therefore suffices to impose $E_J(v)=0$ for all $J$
and the $m$ original directions.

For each integer $a$ define the free circular mode
\[
  v_a=r^{|a|}z^a\sum_{t\ge0} f_{|a|,t}r^{2t},
  \qquad f_{l,t}=\frac{(-1)^t l!}{4^t t!(l+t)!}.
\]
Expansion of the exponential in powers of $rz,r/z$ yields
\[
 v^{(p)}=e^{\mathrm{i}p\cdot x}=\sum_{a\in\mathbb Z}
  \gamma_a \xi_p^{-a}v_a,\qquad
 \gamma_a=\frac{(\mathrm{i}/2)^{|a|}}{|a|!}.
\]
For fixed $h,\epsilon$ the recursion is linear in the incidence.
Index vectors in $\C^m$ by the original directions $p$. Then
\begin{equation}\label{eq:directions}
 E_J=\big(E_J(v^{(p)})\big)_p
 =\sum_{\substack{|a|\le J\\a\equiv J\ (2)}}
     e_a E_J(v_a),\qquad e_a=(\gamma_a\xi_p^{-a})_p .
\end{equation}
Take as basis the $e_a$ with
\[
 a\in A_J=\{0\le a\le\min(J,n-1):a\equiv J\ (2)\},
\]
completed to $n_J=\min(m,J+1)$ elements by adding the negative
indices $-l$ of the same parity in order of increasing $l$,
$1\le l\le J$. Denote the additional indices by $B_J$.
The ordered list $A_J\cup B_J$ has the form
$a_0,a_0+2,\ldots,a_0+2(n_J-1)$, and
\[
   (e_{a_0+2j})_p
   =\xi_p^{-a_0}(\xi_p^{-2})^j\gamma_{a_0+2j},
   \qquad 0\le j<n_J.
\]
The Vandermonde matrix has rank $n_J$ since the $\xi_p^2$ are
distinct. The list $\{e_a:a\in A_J\cup B_J\}$ spans the vectors
$\{e_a:|a|\le J,\ a\equiv J\pmod 2\}$ in \eqref{eq:directions}, and only
finitely many such bases occur. Denote the coordinates in this basis with
indices $a\in A_J$ by $E^+_{J,a}$, and those with indices $-l\in B_J$ by
$E^-_{J,-l}$. For $J\ge n-2$ we have $B_J=\varnothing$.

\subsection{Rank of the linearized equations}
We separate the rows $E^+_{J,a}$ ($a\in A_J$) that introduce a new
angular moment from the rows $E^-_{J,-l}$ ($-l\in B_J$) determined,
to first order, by lower radial degrees $J'<J$. Write $L$ for $E$ at
$\epsilon=0$, linear in $h$. In the notation of \eqref{eq:sectormom},
introduce the moments and filtration weights
\[
 x_{b,a}:=M_{b+a+1}(h_b)=\frac1\pi\int_I z^{2(b+a+1)}h_b\,d\theta ,
 \qquad b,a\ge0,\qquad \mathrm{wt}(b,a):=2b+a .
\]
Notice that $\mathrm{wt}(b,a)=2b+a$ matches the exponent of $R$ in the
weighted realization norm of Lemma~\ref{lem:lowinverse} below.
In \eqref{eq:row}, the contribution of $v_{\pm l}$ ($l\ge0$) coming from
$h_b$, $f_{l,t}$ and $\beta_{\kappa,i}$ occurs at radial degree
$J=2b+l+2(t+i)$. Since $\kappa=J+2$, the exponent of $z$ in
$z^\kappa h_b z^{\pm l}$ is $2(b+l+t+i+1)$ for $+l$ and $2(b+t+i+1)$
for $-l$. Counting $l=0$ once, the resulting moment and weight are
respectively
\[
 \begin{aligned}
  +l&:\quad x_{b,\,l+t+i} &&\text{of weight } 2b+l+t+i=J-(t+i),\\
  -l&:\quad x_{b,\,t+i}   &&\text{of weight } 2b+t+i=J-l-(t+i).
 \end{aligned}
\]
Thus only the $+l$ ($l\ge0$) leading term with $t=i=0$ attains weight
$J$.

Call $x_{b,a}$ with $0\le a<n$ the selected moments. For $J<n$ all
moments appearing in $L_J$ are selected (and $B_J\ne\varnothing$ holds
precisely for $1\le J<n-2$). In the basis $A_J\cup B_J$, the row
$L^+_{J,a}$ equals the new selected moment $x_{(J-a)/2,a}$ plus
selected moments of weight strictly below $J$ and (when $J\ge n$)
non-selected moments $x_{b,a'}$ with $a'\ge n$ and $b<(J-a)/2$ (whose
weight is at most $J$). The negative rows $L^-_{J,-l}$ ($-l\in B_J$)
involve only selected moments of weight strictly below $J$. Eliminating
the lower-weight moments in $L^-_{J,-l}$ with $L^+_{J',a}$ for $J'<J$
gives fixed
linear combinations
\begin{equation}\label{eq:deficit}
 \widehat E_{J,-l}=E^-_{J,-l}-
     \sum_{J'<J,\ a\in A_{J'}} c^{J,l}_{J',a} E^+_{J',a},
 \qquad \widehat L_{J,-l}=0 .
\end{equation}
When $-J\in B_J$ all $J+1$ harmonics are independent.
Only the leading term of $v_{-J}$ can contribute at radial degree $J$,
so for every $h,\epsilon$ the definition \eqref{eq:sectormom} gives
\[
 E^-_{J,-J}=E_J(v_{-J})=M_1(h_0)=E_0(v_0).
\]
Discard the redundant rows $E^-_{J,-J}$. For $-l\in B_J$ with $l<J$ use the equations
\begin{equation}\label{eq:reduced}
 E^+=0,\qquad \mathcal R_{J,-l}:=\widehat E_{J,-l}/\epsilon=0 ,
\end{equation}
where the ratios extend analytically to $\epsilon=0$.
For $\epsilon\ne0$, \eqref{eq:reduced} is equivalent to $E=0$.

Write $J=l+2b$. Selection of $-l$ means that the indices
$-l,-l+2,\ldots,J$ number at most $m$, and retention means $b>0$.
Consequently
\[
 -l\in B_J,\ l<J
 \quad\Longleftrightarrow\quad l,b\ge1,\quad l+b\le m-1.
\]
This gives $(m-1)(m-2)/2$ complex rows in $\mathcal R$, none for
$m=1,2$ and only $(J,l)=(3,1)$ for $m=3$. We first invert the remaining infinite linear system $L^+$
(consisting of the rows $L^+_{J,a}$ for $J\ge0$ and $a\in A_J$).

\begin{lemma}\label{lem:lowinverse}
For every sufficiently small fixed $R>0$, the map $L^+$ on real
angular sequences has a bounded real linear right inverse in the
norms
\begin{equation}\label{eq:vertexnorms}
 \|h\|_{R}=\sum_b R^{2b}\|h_b\|_\infty,\qquad
 \|y\|_{R,+}=\sum_J R^J\sum_{a\in A_J}|y_{J,a}|.
\end{equation}
For each datum $y$, the coefficients $h_b$ of the chosen preimage have
support in a fixed compact subinterval of $I$ and satisfy
\[
 \|\partial_\theta^{\nu} h_b\|_\infty
 \le C_{\nu}(1+b)^{\nu}\sum_{a<n}|x_{b,a}|\qquad(\nu\ge0),
\]
where $\nu$ is an integer and $x_{b,a}$ are the selected moments of $h_b$.
\end{lemma}
\begin{proof}
Fix a nonnegative $\rho\in C^\infty_c(I)$ positive on some
subinterval. Use the sines and cosines of frequencies
$2(b+1+a)$, $0\le a<n$, times $\rho$ to realize the selected
moments by real functions. The weighted Gram matrices are positive
definite by independence. For $C(z)=\sum_{a<n}c_a z^{2a}$,
\[
 \begin{aligned}
 &\int_I \rho\big(\operatorname{Re}(z^{2(b+1)}C(z))\big)^2\,d\theta =\frac12\int_I \rho |C(z)|^2\,d\theta
   +\frac12\operatorname{Re}\int_I\rho z^{4(b+1)} C(z)^2\,d\theta .
 \end{aligned}
\]
On $\sum |c_a|^2=1$, $\int_I\rho |C(z)|^2\,d\theta$ has a positive minimum.
The integral containing $z^{4(b+1)}$ tends uniformly to zero as $b\to\infty$ since it is
a finite sum of Fourier coefficients of $\rho$ with bounded
multipliers and frequencies tending to infinity. The Gram inverses are uniformly bounded, proving the bounds on
$\|\partial_\theta^{\nu} h_b\|_\infty$ in Lemma~\ref{lem:lowinverse}.
At the same $b$ every other moment has modulus bounded by
$C\sum_{a<n}|x_{b,a}|$.

Let $\mathcal A$ be this realization of the selected array $x$,
with $\|x\|_{R,*}=\sum_{b\ge0}\sum_{a<n}R^{2b+a}|x_{b,a}|$.
Identify $(b,a)$ with $(J,a)=(2b+a,a)$. Then
$L^+\mathcal A=\mathrm{Id}+\mathcal K_R$.
Every off-diagonal selected contribution has weight strictly below
$J$. If a non-selected moment $x_{b,a'}$ with $a'\ge n$ occurs, its
realization via $\mathcal A$ uses only selected moments at the same $b$
of weights at most $2b+n-1<J$. Hence each such weight ratio is at most $R$.
The coordinate projections in \eqref{eq:directions} are uniformly
bounded, and for each $b,l,t,i$ there is just one $J$. Thus
for $0<R\le1/2$,
\[
 \|\mathcal K_R x\|_{R,+}
 \le CR\|x\|_{R,*}
      \sum_{l,t,i\ge0}\frac{|\gamma_l f_{l,t}|}{4^i i!}
 \le C'R\|x\|_{R,*},
\]
since $\beta_{\kappa,i}\le1/(4^i i!)$. For $C'R<1$ the right inverse
$\mathcal A\sum_{j\ge0}(-\mathcal K_R)^j$ is bounded in the norms of
\eqref{eq:vertexnorms} because $R^{-a}\le R^{1-n}$ for $a<n$.
\end{proof}

\subsection{Contrast series in the linear kernel}
To solve the $(m-1)(m-2)/2$ reduced deficit equations
$\mathcal R_{J,-l}=0$ in \eqref{eq:reduced} (whose leading
$\epsilon^0$-parts are governed by the quadratic angular forms $Q_{abj}$
in \eqref{eq:angularQ}--\eqref{eq:angularrows}; see
\eqref{eq:quadraticconnect}), we construct contrast series
$h(r,\theta)=\sum_{b\ge0}r^{2b}h_b(\theta)$ inside $\ker L$. We obtain
them by applying a product of commuting operators to a homogeneous
expansion.
Write $\mathcal P=\{\pm d_1,\ldots,\pm d_m\}$ in the local frame;
henceforth $p\in\mathcal P$ indexes these signed unit directions
(distinct from the Sobolev exponent in Section~\ref{sec:intro},
Subsection~\ref{sec:endpoint} and Section~\ref{sec:conclusions}, and from
the scalar jump parameters in Lemma~\ref{lem:finitecore}). For a
frequency parameter $\delta>0$ set
\begin{equation}\label{eq:operators}
 \begin{aligned}
 D_p&=2\mathrm{i} p\cdot\nabla, &
 L_p(\delta)&=\Delta+\delta D_p,\\
 P(\delta)&=\prod_{p\in\mathcal P}L_p(\delta),&
 P_p(\delta)&=\prod_{l\in\mathcal P\setminus\{p\}}L_l(\delta).
 \end{aligned}
\end{equation}

For any real smooth $G$ on $\bar I$ with $M_1(G)=\cdots=M_K(G)=0$
define $W_0[G]=G$ in the sector and for $1\le j\le K$
\begin{equation}\label{eq:primitive}
 W_j[G](x)=\frac{1}{(2j-1)!}
   \int_\theta^T G(\beta)
   \big(r\sin(\beta-\theta)\big)^{2j-1}r\cos(\beta-\theta)\,d\beta .
\end{equation}
Extend by zero. The integral over the entire interval is zero,
since $\sin^{2j-1} t\cos t$ is a combination of $\sin(2lt)$
for $1\le l\le j$. Thus the integral can also be taken with a
minus sign from $-T$ to $\theta$. The functions are homogeneous of
degree $2j$, vanish to order $2j$ on both rays, and have locally
bounded weak derivatives through order $2j$. The two endpoint
formulas give the bounds in a unit annulus. By homogeneity the
derivatives of order $\nu\le2j$ are $O(r^{2j-\nu})$. In the weak
derivative of order $\nu\ge1$ the boundary term on $r=\rho$ is
$O(\rho^{2j-\nu+2})$, which tends to zero.

For fixed $\beta$ let $X_\beta=r\sin(\beta-\theta)$ and
$Y_\beta=r\cos(\beta-\theta)$. Their gradients are orthonormal.
For $j>1$ the integrand vanishes together with its gradient at
$\beta=\theta$, and
\[
 \Delta\left(\frac{X_\beta^{2j-1}Y_\beta}{(2j-1)!}\right)
   =\frac{X_\beta^{2j-3}Y_\beta}{(2j-3)!}.
\]
For $j=1$ the product is harmonic and its gradient at the lower
limit is $-r^2\nabla\theta$. The moving limit contributes
$G(\theta)r^2|\nabla\theta|^2=G(\theta)$. We have proved
\begin{equation}\label{eq:lapprimitive}
 \Delta W_j[G]=W_{j-1}[G]\qquad(1\le j\le K).
\end{equation}
For $G=1$ near the endpoints, $W_j[G]$ equals the $2j$th
power of the distance to the corresponding ray divided by $(2j)!$
there. For $G$ supported away from the ends, so are all these
primitives in the angular variable.

Define the operator coefficients $P^{[i]}$ and $D^{(h)}$ by
\[
 \prod_{p\in\mathcal P}(1+tD_p)=\sum_{i=0}^n t^i P^{[i]},
 \qquad
 \prod_{p\in\mathcal P}(1+tD_p)^{-1}
   =\sum_{h\ge0}t^h D^{(h)}
\]
as formal series. The pairing $D_{-p}=-D_p$ makes the odd
coefficients zero and the even coefficients real.
Form the finite sum
\begin{equation}\label{eq:lift}
 \Psi_\delta[G]=\sum_{h=0}^{2n}\delta^h D^{(h)}W_{n+h}[G],
 \qquad S_\delta[G]=P(\delta)\Psi_\delta[G].
\end{equation}
Each summand in $\Psi_\delta$ has spatial degree $2n+h$.
By the vanishing orders in \eqref{eq:primitive}, its zero
extension belongs to $W^{2n,\infty}_{\rm loc}(\R^2)$.
Writing $\sigma_j[G]$ for the angular coefficients of the positive
powers of $\delta r$ in $S_\delta[G]$, we obtain
\begin{equation}\label{eq:taylorS}
 S_\delta[G]=G+\sum_{\substack{2n<j\le3n\\j\ {\rm even}}}
                       (\delta r)^j \sigma_j[G](\theta)
 \quad\text{in the sector}.
\end{equation}
Indeed $n+h\le3n=K$. Using \eqref{eq:lapprimitive} to remove
the $n-i$ Laplacians in each term gives
\[
 S_\delta[G]=
 \sum_{\nu=0}^{3n}\delta^{\nu}
 \left(\sum_{\substack{i+h=\nu\\0\le i\le n,\ 0\le h\le2n}}
             P^{[i]}D^{(h)}\right)W_{\nu}[G].
\]
The coefficient in parentheses is $\mathrm{Id}$ at $\nu=0$ and
zero for $1\le \nu\le2n$ by formal inversion. Each term of index
$\nu$ has degree $\nu$ in space.
In particular $S_\delta[G](x)=S_1[G](\delta x)$, writing
$S_1[G]$ for the full function at frequency one.

Let $\mathcal S[G]$ denote the even radial series of this last
function. It is in the kernel of $L$.
In fact the exact first variation for this source at frequency one is
\begin{equation}\label{eq:firstw}
 W^{(p)}_*=-v^{(p)}P_p(1)\Psi_1[G].
\end{equation}
It has zero Cauchy data on both rays and starts at order two,
since $P_p(1)$ has order $2n-2$. Conjugation gives
\[
 (\Delta+1)W_*^{(p)}
 =-v^{(p)}L_p(1)P_p(1)\Psi_1[G]=-v^{(p)}S_1[G].
\]
By uniqueness in \eqref{eq:retarded} and the endpoint equivalence
$[W]_\kappa(T)=[W]_\kappa'(T)=0\Leftrightarrow E_J(v)=0$ following
\eqref{eq:row}, we have $L(\mathcal S[G])=0$. We can now vary the angular data inside
this kernel to obtain exact matching.
\begin{theorem}\label{thm:wedge}
Fix the $m$ directions of Theorem~\ref{thm:main} and $H$ as in Lemma~\ref{lem:wedgejets}
with $K=3n$ and $\vartheta=1/2$. There exist $\epsilon_0,R_*>0$ such
that for all real $|\epsilon|<\epsilon_0$ the $m$ waves admit
exact matching on both rays in $r<R_*$. The common contrast in
the sector is $\epsilon h(\epsilon)$, where
$h(0)=\mathcal S[H]$ and $h(\epsilon)$ has a uniform positive
lower bound. Write $W^{(p)}(\epsilon)$ for the correction
to $v^{(p)}$ in \eqref{eq:retarded}, and take $G=H$ in
\eqref{eq:firstw}. For each integer $j\ge0$ and $0<R'<R_*$,
\begin{equation}\label{eq:wedgenorm}
 \|h(\epsilon)-h(0)\|_{C^j}
 +\max_p\left\|\frac{W^{(p)}(\epsilon)-W_*^{(p)}}{r^2}\right\|_{C^j}
 \le C_{j,R'}|\epsilon|.
\end{equation}
The norms in \eqref{eq:wedgenorm} use $(r,\theta)\in[0,R']\times\bar I$ with one-sided
derivatives at the endpoints. The angular support of
$h(\epsilon)-h(0)$ stays in a fixed compact subinterval of $I$.
\end{theorem}
\begin{proof}
For $R$ as in Lemma~\ref{lem:lowinverse} use
\eqref{eq:vertexnorms} and the norm
$\|f\|_R=\sum_j R^j\|[f]_j\|_\infty$ for general radial series.
Write $\mathcal B$ for the shifted integral operator on the right
of \eqref{eq:retarded}, including the minus sign, and $\mathsf{M}_h$
for multiplication by $h$. Then
\[
 \begin{aligned}
 \|\mathcal B\|&\le\pi R^2/2,\qquad \|\mathsf{M}_h\|\le\|h\|_R,\\
 W&=\big(\mathrm{Id}-\mathcal B(\mathrm{Id}+\epsilon \mathsf{M}_h)\big)^{-1}
                \mathcal B(hv).
 \end{aligned}
\]
For small $R,|\epsilon|$ the Neumann series converges locally
uniformly near $h_*=\mathcal S[H]$, giving real analytic
dependence on $(\epsilon,h)$. The map $([g]_j)_{j\ge0}\mapsto (E_J(v))_{J\ge0}$ in
\eqref{eq:row}--\eqref{eq:directions} is bounded by the summability of
$R^{2i}/(4^i i!)$ and the uniform coordinate bounds in
\eqref{eq:directions}. Since
$\widehat E(0,h)=0$ by \eqref{eq:deficit}, each finite quotient
in \eqref{eq:reduced} extends analytically by
\[
 \mathcal R_{J,-l}(\epsilon,h)=
 \int_0^1(\partial_\epsilon\widehat E_{J,-l})(t\epsilon,h)\,dt .
\]
We regard all target spaces as real Banach spaces.
At $(\epsilon,h)=(0,h_*)$ all positive rows $E^+_{J,a}$ vanish.
We verify vanishing and surjectivity for $\mathcal R_{J,-l}$ in
\eqref{eq:reduced} while remaining in $\ker L$. For $h=\mathcal S[G]$
with $M_1(G)=\cdots=M_K(G)=0$, all rows $E_J$ with $J<n-2$ (and in
particular all $\mathcal R_{J,-l}$) depend only on $h_0=G$ by
\eqref{eq:taylorS}. For a pure incident harmonic of index
$\alpha=b-a$ with $a,b\ge0$, $ab=0$, put $J=|\alpha|+2j-2$.
Then
\begin{equation}\label{eq:quadraticconnect}
 \left.\partial_\epsilon E_J(v_\alpha)\right|_{\epsilon=0}
  =\begin{cases}
     0& j=1,\\
     Q_{abj}(G)& j\ge2
    \end{cases}
    \qquad (J<n-2).
\end{equation}
Indeed $\partial_\epsilon g|_{\epsilon=0}=hW(0)$ and
$[W(0)]_{|\alpha|+2s}=w_s$ from \eqref{eq:retangular} with $H=G$
at every contributing degree. In \eqref{eq:row}, $i=j-1-s$
then gives precisely the weights in \eqref{eq:angularQ}. All relevant
$J+2$ are at most $K+1$. Thus \eqref{eq:angularrows} gives
$\mathcal R(0,h_*)=0$.

By the joint surjectivity in Lemma~\ref{lem:wedgejets}, variations
of $G$ with all $K$ moments zero can prescribe the variations of
all the $Q_{abj}$ independently. After lifting by $\mathcal S$
they are variations in $\ker L$. For each retained negative index $-l\in B_J$, $l<J$, use the pure
input $\alpha=-l$ at radial degree $J$. Here $j\ge2$. By
\eqref{eq:directions} its vector is the basis element $e_{-l}$. Varying
$Q_{l,0,j}$ therefore changes only the coordinate indexed by $-l$ and
fixes every positive coordinate in $A_J$.
Since the pairs $(\alpha,J)$ are distinct, the subtractions in
\eqref{eq:deficit} preserve surjectivity of
$d_h\mathcal R(0,h_*)$ on $\ker L$.

Write $C=d_h\mathcal R(0,h_*)$. Let $T_+$ be the bounded
right inverse of $L^+$ from Lemma~\ref{lem:lowinverse}. Choose
a right inverse $T_-$ of $C$ on $\ker L$ by lifting the finitely
many angular tests for \eqref{eq:quadraticconnect}. For the coordinates $y_+$ in the range of $L^+$ and $y_-$ in the
codomain of $C$, set
\[
 \begin{aligned}
 \mathcal T(y_+,y_-)&=T_+ y_++T_-(y_- - C T_+y_+),\\
 (L^+,C)\mathcal T(y_+,y_-)&=(y_+,y_-).
 \end{aligned}
\]
If $m\le2$ the codomain of $\mathcal R$ is zero and $\mathcal T=T_+$.
Set $y=(y_+,y_-)$. The map $y\mapsto(E^+,\mathcal R)(\epsilon,h_*+\mathcal T y)$
has derivative $\mathrm{Id}$ at $(\epsilon,y)=(0,0)$. The implicit
function theorem \cite[Theorem~15.1]{Deimling85} yields a local
solution of \eqref{eq:reduced} with $\|y\|=O(|\epsilon|)$, since
the value at $y=0$ is $O(|\epsilon|)$ and the derivative remains
close to $\mathrm{Id}$. All coefficients of $\mathcal T y$ have
support in a common compact subinterval of $I$.

For $0<R'<R$ and any integer $j\ge0$,
$\sup_{a\ge0}(1+a)^j(R'/R)^a<\infty$. This bound absorbs
the polynomial factors from Lemma~\ref{lem:lowinverse} and
radial differentiation on the smaller disk. For the fields one
angular derivative follows from \eqref{eq:retarded}. For $a\ge2$ and
$\eta\ge0$ the subsequent derivatives satisfy
\[
 \partial_\theta^{\eta+2}[W]_a
 =-a^2\partial_\theta^\eta[W]_a
  -\partial_\theta^\eta\big([g]_{a-2}+[W]_{a-2}\big).
\]
Taking differences at $\epsilon$ and zero, induction gives
uniform $O_j(|\epsilon|)$ bounds for the stated derivatives on
each smaller sector. Dividing by $r^2$ shifts the series by two.
In particular $W=O(r^2)$, $\nabla W=O(r)$ and
$\nabla^2 W=O(1)$ in the sector. Zero Cauchy data permit extension
by zero across the rays, and the bounds exclude a distributional
source at the vertex. Finally \eqref{eq:taylorS} gives
$h(\epsilon)=H+O(r^{2n+2})+O(|\epsilon|)$, so $H>1/2$ supplies the claimed positive lower bound for
$h(\epsilon)$ after shrinking $R_*,\epsilon_0$.
\end{proof}

\section{The polygonal boundary layer}\label{sec:geometry}
The local sector series $h(\epsilon)$ of Theorem~\ref{thm:wedge} fixes
the behavior at each vertex. We next extend its first variation over a
normalized reference polygon $D_{\rm norm}$ with a uniform sign outside
the core, and then make the nonlinear residual vanish to high order
along the straight side segments outside the vertex matching disks.
In \eqref{eq:physical} of Section~\ref{sec:close}, $D_{\rm norm}$ will
be rescaled to the physical polygon $D=z+(\delta/k)D_{\rm norm}$ of
Theorem~\ref{thm:main}.

Let $D_{\rm norm}\subset\R^2$ be an open regular $\ell$-gon of arbitrary
orientation with center zero and inradius five. Choose $\ell$ large
enough that $2T=\pi-2\pi/\ell$ satisfies Lemma~\ref{lem:wedgejets}
with $K=3n$. For the small frequency
$\delta>0$ put $v_p=e^{\mathrm{i}\delta p\cdot x}$ and abbreviate
$L_p=L_p(\delta)$, $P=P(\delta)$ and $P_p=P_p(\delta)$
from \eqref{eq:operators}.
A real tuple satisfies $F_{-p}=\overline{F_p}$. Constants may depend
on the fixed normalized polygon $D_{\rm norm}$ and the directions. We
prepare a first variation whose contrast series at each vertex matches
the rescaled leading series $c_v h(0)$ of Theorem~\ref{thm:wedge}.

\begin{lemma}\label{lem:positive}
For all sufficiently small $\delta>0$ there exists a real function
$\Phi_\delta$ satisfying
\[
 \supp\Phi_\delta\subseteq\overline{D_{\rm norm}},\qquad
 \|\Phi_\delta\|_{W^{2n,\infty}(\R^2)}\le C .
\]
The function $\Phi_\delta$ is smooth in $D_{\rm norm}$ and up to its
open sides. On $B_3$ it is radial and independent of $\delta$.
In a fixed disk about each vertex $x_v$ of $D_{\rm norm}$ it has the form
$\Phi_\delta(x)=c_v\Psi_\delta[H](x-x_v)$ in the local frame,
where $c_v>0$ and $\Psi_\delta$ is given by \eqref{eq:lift}.
Moreover $S=P\Phi_\delta$, $A_p=-P_p\Phi_\delta$ satisfy
\[
 S\ge c_{\rm norm}>0\quad\text{in }D_{\rm norm}\setminus B_1,\qquad
 L_p A_p=-S\quad\text{on the plane}.
\]
On closed subsets of $\overline{D_{\rm norm}}$ away from the vertices,
$S$ and $A_p$ have uniform interior bounds in every fixed smooth norm up
to the sides. The $A_p$ form a real tuple.
\end{lemma}
\begin{proof}
Use $W=W_n[H]$ in small vertex sectors. Evenness of $H$ and
the two representations in \eqref{eq:primitive} give evenness
of $W$ in the local angle. The integral for $\theta\ge0$ is
strictly positive inside, and near each ray $W$ agrees with
the $2n$th power of the side distance divided by $(2n)!$.
Write $g=-2x$ in global coordinates and freeze it when taking
directional derivatives, writing $\partial_g=g\cdot\nabla$.
For $0\le\theta\le\beta\le T$ and $R_v$ the distance from the
center to the vertex, the coordinates $u_\beta,w_\beta$ used
in \eqref{eq:lapprimitive} satisfy
\[
 \partial_g u_\beta=2(R_v\sin\beta-u_\beta)\ge0,\qquad
 \partial_g w_\beta=2(R_v\cos\beta-w_\beta)>0
\]
if $r<R_v\cos T$. Thus $\partial_g^h\Delta^j W\ge0$ for $h+j\le n$.
Indeed for $j<n$ the integral has exponent $2(n-j)-1\ge h$,
so the moving endpoint contributes nothing. Use reflection for
negative angles. Also $\Delta^nW=H>1/2$.
Use the same side-distance formula in thin strips along the edges,
agreeing on all overlaps. It has the same signs and $\Delta^nW=1$.
Interpolate by smooth cutoffs to one in the interior, keeping
$W>0$ and $W=1$ on $B_3$. The signs are retained on a smaller collar.

For large fixed $M$ set initially $\Phi_0=e^{-M|x|^2}W$ inside.
At $x$, with $g$ still frozen, put $F(y)=e^{Mg\cdot y}W(x+y)$.
For $0\le j\le n$ rotation invariance and homogeneity imply
\[
   \left.\Delta_y^n\big(|y|^{2j}F(y)\big)\right|_{y=0}
   =4^j\left(\frac{n!}{(n-j)!}\right)^2\Delta_y^{n-j}F(0).
\]
Indeed the symbol of the operator on $F$ is radial homogeneous
of degree $2(n-j)$, and testing on $|y|^{2(n-j)}$ fixes the
constant since $\Delta |y|^{2u}=4u^2|y|^{2u-2}$ in the plane.
Expand $e^{-M|y|^2}$ in $e^{M|x|^2}\Phi_0(x+y)=e^{-M|y|^2}F(y)$
to obtain
\[
 \begin{aligned}
 &e^{M|x|^2}\Delta^n\Phi_0(x) =\sum_{j=0}^n
 \frac{(-4M)^j}{j!}\left(\frac{n!}{(n-j)!}\right)^2
    (\Delta+2M\partial_g+M^2|g|^2)^{n-j}W(x).
 \end{aligned}
\]
For $\partial_g^h\Delta^i W$, $h+i\le n$, the coefficient
from $j=0$ is
\[
 \frac{n!\,2^h}{i!\,h!\,(n-i-h)!}
       M^{2n-2i-h}|g|^{2(n-i-h)} .
\]
The contribution from $j>0$ has degree lower by $j$ whenever
present. Since $2\le |g|\le2\sup_{D_{\rm norm}}|x|$ on $D_{\rm norm}\setminus B_1$,
all coefficients are positive there for large $M$. In the collar
use $\Delta^n W>1/2$. In its compact complement in
$D_{\rm norm}\setminus B_1$, $W$ has positive minimum and the leading
term is $M^{2n}|g|^{2n}W$. This gives a uniform positive lower
bound for $\Delta^n\Phi_0$ on $D_{\rm norm}\setminus B_1$.

Near each vertex freeze the exponential factor at its vertex
value $c_v$ with a scaled cutoff on a disk of radius $\rho$.
Freezing $e^{-M|x|^2}$ changes derivatives of $\Phi_0$ of order $j\le2n$ by at most
$C_M\rho^{2n+1-j}$, by homogeneity of $W$ and the first-order
vanishing of the difference of the multipliers. Fix $\rho$
small enough to retain positivity. In smaller disks add
$c_v(\Psi_\delta[H]-W_n[H])$ with another fixed cutoff equal
to one near the vertex. The resulting $\Phi_\delta$ has the required zero extension by the
bounds for the primitives. The cutoff correction to $c_v W_n[H]$
is $O(\delta^2)$ through order $2n$, and $P$ tends in coefficients
to $\Delta^n$, proving the uniform sign. The final assertions follow
from the product formulas, real pairing of opposite directions and
smoothness away from the vertices.
\end{proof}

\subsection{Vertex solutions and side residuals}
To preserve the exact vertex solutions near the vertices, we restrict
the support of the final correction. Put $s=n-1$. Truncate each
vertex of $D_{\rm norm}$ by a line perpendicular to the inward bisector.
Choose the cuts inside the disks of exact matching so that
the resulting open convex polygon $D_{\rm norm}'$ satisfies
$\bar B_4\subset D_{\rm norm}'\subset D_{\rm norm}$. Define
\[
 \Omega=D_{\rm norm}'\setminus\bar B_{5/4},\qquad
 d(x)=\operatorname{dist}(x,\partial\Omega).
\]
We now extend the local vertex solutions to a global boundary-layer
pair on $D_{\rm norm}'$ whose residual decays to order $d^{r_0+s}$ near
the sides.

\begin{lemma}\label{lem:outside}
Fix an integer $r_0\ge s$. For positive $\lambda,\delta$ with
$\delta$ and $\lambda/\delta^2$ sufficiently small, there exist
$B\in L^\infty(\R^2;\R)$ and a real tuple of fields
$o_p\in H^2_{\rm loc}(\R^2)$ such that
\[
 \supp B\cup\supp(o_p-v_p)\subseteq\overline{D_{\rm norm}},\qquad
 \supp\big((\Delta+\delta^2+B)o_p\big)\subseteq\overline{D_{\rm norm}'}
 \qquad(p\in\mathcal P).
\]
The normalized potential perturbation $B$ and fields $o_p$ satisfy
\begin{align}
 B&=\lambda S+O(\lambda^2/\delta^2),&
 o_p&=v_p(1+\lambda A_p)+O(\lambda^2/\delta^2),
 \label{eq:layer}\\
 B&\ge c_{\rm norm}\lambda/2\quad\text{in } D_{\rm norm}\setminus B_1,&
 |(\Delta+\delta^2+B)o_p|&\le C\lambda^2\delta^{-2} d^{r_0+s}
       \quad\text{in }\Omega\setminus B_{3/2} . \label{eq:outerres}
\end{align}
In \eqref{eq:layer}, the $O(\lambda^2/\delta^2)$ errors in $B-\lambda S$
and $o_p-v_p(1+\lambda A_p)$ vanish on $B_3$ and obey the same bounds
with any fixed number of derivatives on $\overline{D_{\rm norm}'}$ from
its interior. The choices of $D_{\rm norm}'$ and all cutoff regions are
independent of $\delta,\lambda$. Constants may depend on $r_0$, the
normalized polygon $D_{\rm norm}$, the directions and, for smooth
bounds, the order of differentiation.
\end{lemma}
\begin{proof}
First take $B=\lambda S$ and $o_p=v_p(1+\lambda A_p)$.
The initial residual is $\lambda^2v_p S A_p$ on the plane.
In each vertex disk of Lemma~\ref{lem:positive} change coordinates
to $y=\delta(x-x_v)$ in the local frame, where $x_v$ is the vertex,
and remove the constant phase $v_p(x_v)$. Apply
Theorem~\ref{thm:wedge} with $\epsilon=c_v\lambda/\delta^2$.
The potential perturbation in the original coordinates is
$c_v\lambda h(\epsilon)(y)$, with leading term $\lambda S(x)$
by \eqref{eq:taylorS}. On the vertex disk,
\[
 \begin{aligned}
  \Psi_\delta[H](x-x_v)&=\delta^{-2n}\Psi_1[H](y),\\
  P_p(\delta)\Psi_\delta[H](x-x_v)
    &=\delta^{-2} (P_p(1)\Psi_1[H])(y),\\
  \lambda v_p(x) A_p(x)&=
        v_p(x_v)\epsilon W_*^{(p)}(y).
 \end{aligned}
\]
Here each factor in $P_p(\delta)$ supplies $\delta^2$ under the
change of variables, and the last equality uses \eqref{eq:firstw}.
By \eqref{eq:wedgenorm} the difference between the exact and
initial fields is
$v_p(x_v)\epsilon(W^{(p)}(\epsilon)-W_*^{(p)})(y)$. Thus
for $0\le j\le2$ its derivatives of order $j$ are
$O(\epsilon^2\delta^j|y|^{2-j})
 =O(\lambda^2\delta^{-2}|x-x_v|^{2-j})$. The potential
changes by $O(\lambda^2/\delta^2)$. On fixed closed annuli away
from the vertex all these changes satisfy the same parameter
bounds in every fixed smooth norm, up to the rays on the inside.
The radius $R_*$ in Theorem~\ref{thm:wedge} is independent of
$\epsilon$, so the scaled disk lies in $|y|<R_*$ for small $\delta$.
Interpolate these changes with a smooth radial cutoff equal to
one on a smaller disk, retaining exact matching there.
Both field corrections have zero Cauchy data on the sides.
Their interpolation therefore extends by zero as an
$H^2_{\rm loc}$ function across the sides.
Choose the cuts strictly inside these smaller disks. The residual
is zero in fixed neighborhoods of the removed corner regions and cut sides.
On $\overline{D_{\rm norm}'}$ it has smooth interior bounds
$O(\lambda^2/\delta^2)$.

To obtain the required decay along the original sides of $D_{\rm norm}$,
choose disjoint thin rectangular strips covering the compact
side segments outside the disks of exact matching.
The ends of the strips are chosen in exact regions away from
the cut sides. In tangential and inward normal coordinates $(t,\eta)$
let $R_p$ be the current residual, $B$ the current potential
perturbation, and $b=r_0+s$. Add a correction with $\eta$-derivatives
$f_j(t)$ at zero prescribed by $f_0=f_1=0$ and
\[
 f_{j+2}=-\partial_{\eta}^j R_p(t,0)-f_j''(t)
       -\sum_{i=0}^j\binom ji
           \partial_{\eta}^i(\delta^2+B)(t,0) f_{j-i}(t),
 \qquad 0\le j<b .
\]
Write $F_p(t,\eta)=\chi(\eta)\sum_{j=0}^{b+1}f_j(t)\eta^j/j!$ with a
smooth normal cutoff $\chi$ equal to one near zero. By induction
all coefficients vanish near the ends and have smooth bounds
$O(\lambda^2/\delta^2)$. The zero extension is locally $H^2$.
For the new residual $\widetilde R_p=R_p+(\Delta+\delta^2+B)F_p$
the recursion gives $\partial_{\eta}^j\widetilde R_p(t,0)=0$ for $j<b$.
Therefore, where $d=\eta$ in a sufficiently thin strip,
\[
 |\widetilde R_p(t,\eta)|\le
 \frac{\eta^b}{b!}\sup_{0\le u\le \eta}|\partial_{\eta}^b\widetilde R_p(t,u)|
 \le C\lambda^2\delta^{-2}d^{r_0+s}.
\]
The other outer boundary segments lie in regions of exact
matching. Away from the boundary collars $d$ is bounded below.
This proves \eqref{eq:outerres} for $|x|\ge3/2$. Near the
inner circle the residual equals $\lambda^2v_p S A_p$.
The exact inner solution of Section~\ref{sec:match} covers
that collar. The construction is equivariant under
conjugation and index reversal. The lower bound follows from
$\lambda/\delta^2$ small.
\end{proof}

\section{A weighted right inverse with prescribed support}
\label{sec:inverse}
The correction after matching to the inner solution must be
supported in $\overline\Omega$. We construct a right inverse
under finitely many moment conditions and derive product
estimates that preserve the boundary decay.
Recall $\mathcal P$, $n=2m$ and the operators in \eqref{eq:operators}.
Use $s=n-1$ and fix $r_0=s$ from now on. For functions we use the
bilinear pairing $\langle f,H\rangle=\int_\Omega fH\,dx$.
We seek a single real scalar $V$ and a real tuple $Z$ satisfying
\begin{equation}\label{eq:lin}
                  V+L_p Z_p=F_p
\end{equation}
on the plane, with $V,Z_p$ extended by zero from $\Omega$.
The weight $d(x)=\operatorname{dist}(x,\partial\Omega)$ measures
distance to either boundary component. Function bounds in this
section hold almost everywhere.

\subsection{Compatibility conditions}\label{sec:finite}
The moment conditions come from eliminating all but one field in
\eqref{eq:lin}. With $L_p=L_p(\delta)$ and $P_p=P_p(\delta)$ put
\begin{equation}\label{eq:gluefactor}
 T_p=(2\mathrm{i})^s\!\!\prod_{\substack{l\in\mathcal P\\l\ne p}}
                  \big((l-p)\cdot\nabla\big),\qquad
 P_p=\prod_{l\ne p}\big(L_p+(L_l-L_p)\big)
     =\delta^s T_p+L_p Q_p .
\end{equation}
Indeed $\prod_{l\ne p}(L_l-L_p)=\delta^s T_p$, and $Q_p$ is the
sum of the remaining products after removing one factor $L_p$.
Thus $Q_p$ has bounded coefficients for $0<\delta\le1$ and leading
term $\Delta^{s-1}$. Stars denote formal transposes for the
bilinear pairing. Define
\begin{align*}
 \mathcal H_p
 &=\{H\in C^\infty(\Omega;\C):L_p^*H=T_p^*H=0\},\\
 \mathcal K_\delta
 &=\{(H_p):H_p\in\mathcal H_p,\ H_{-p}=\overline{H_p},\ \textstyle\sum_p H_p=0\},\qquad
 [H,F]=\sum_p\langle F_p,H_p\rangle .
\end{align*}
For real tuples the bracket is real. In fact
$L_p^*H_p=0$ for every $p$ and $\sum_p H_p=0$ imply
\[
 0=P_p^*\sum_l H_l=P_p^*H_p=\delta^s T_p^*H_p .
\]
We will show that the $H_p$ extend to the plane. With such
extensions the bracket for compactly supported distributions is
defined using a smooth cutoff equal to one near
$\overline\Omega$. Necessarily, for a solution supported there,
\[
 [H,F]=\big\langle V,\textstyle\sum_p H_p\big\rangle+
         \sum_p\langle Z_p,L_p^*H_p\rangle=0
         \qquad(H\in\mathcal K_\delta).
\]
The next count determines how many independent conditions must
be matched by the core and the auxiliary controls.

\begin{lemma}\label{lem:dimension}
Let $\delta>0$. Every element of $\mathcal H_p$ extends uniquely to an entire
solution on the plane. The complex dimension of $\mathcal H_p$
is $2s$, and the real dimension of $\mathcal K_\delta$ is $ns$.
One may take a basis of $\mathcal K_\delta$ of the form
$H^i(x)=H^{i,1}(\delta x)$ with $H^{i,1}\in\mathcal K_1$.
Each component of such a basis element is a sum of a polynomial
of degree at most $s$ and finitely many exponentials with
frequencies $O(\delta)$ and coefficients analytic at zero.
\end{lemma}

\begin{proof}
Use the polynomial ring $\mathcal A=\C[\partial_1,\partial_2]$
of constant-coefficient operators and set
$\mathfrak a_p=L_p^*$, $D_\pm=\partial_1\pm \mathrm{i}\partial_2$.
For any product $T$ of $b\ge1$ nonzero real directional
derivatives, up to a nonzero scalar, a basis of
$\mathcal A/(\mathfrak a_p,T)$ consists of
\begin{equation}\label{eq:basis}
 1,\qquad D_+^j,D_-^j\quad(1\le j<b),\qquad D_+^b .
\end{equation}
Indeed $D_+D_-$ reduces to first order. Both pure powers
of degree $b$ occur with nonzero coefficients in $T$, so one can
eliminate $D_-^b$ and, multiplying the relation by $D_\pm$,
reduce both pure powers of degree $b+1$. To see independence,
the ideal of leading forms is generated by $\Delta$ and $T$.
If highest terms cancel in $U \mathfrak a_p+V T$, the highest homogeneous
pair of multipliers is a multiple of $(T,-\Delta)$ by coprimality.
Subtract the same multiple of $(T,-\mathfrak a_p)$ and descend in degree.
Modulo $\Delta=D_+D_-$ every mixed monomial vanishes. In
degrees below $b$ the pure powers remain independent, and in
degree $b$ the sole relation between them has a nonzero
coefficient of $D_-^b$. This proves independence in
\eqref{eq:basis}. The reductions use multipliers of degree
at most the input degree minus the order of the divisor,
with coefficients analytic in $\delta$ at zero.
The argument also covers $b=1$, when the list is $1,D_+$.

Take $b=s$ and $T=T_p^*$. Write $J\phi$ for the column of
derivatives in \eqref{eq:basis}. Multiplication in the quotient
gives commuting matrices $A_i$ with
\begin{equation}\label{eq:jet}
 \partial_iJ\phi=A_iJ\phi+
 R_i(\partial)L_p^*\phi+S_i(\partial)T_p^*\phi .
\end{equation}
In a row of degree $h$, the respective orders of $R_i,S_i$ are
at most $h-1,h+1-s$, with a negative order giving zero.
The row of $A_i$ uses only columns of degree at most $h+1$.
Write $w\cdot \mathbf A=w_1A_1+w_2A_2$. In the first row of $e^{w\cdot \mathbf A}$ the entry of degree $h$
vanishes to order at least $h$ at $w=0$. On the connected set
$\Omega$ the jet of a joint solution is $e^{(x-y)\cdot \mathbf A}J\phi(y)$,
so the dimension is at most $2s$.

For $\delta>0$, let $R_\theta$ be rotation by $\theta$.
We exhibit $2s$ independent global solutions, namely
\begin{equation}\label{eq:dual}
 \left.\partial_\theta^j e^{\mathrm{i}\delta(p-R_\theta p)\cdot x}
 \right|_{\theta=0}\quad(0\le j\le s),\qquad
 v_p v_l\quad(l\ne p,-p).
\end{equation}
All exponentials in \eqref{eq:dual} solve $\mathfrak a_p H=0$. On the rotating exponential
the multiplier of $T_p^*$ vanishes to order at least $s+1$
at $\theta=0$, since every factor vanishes there and the one for
$l=-p$ contains $(-2p)\cdot(p-R_\theta p)=-2(1-\cos\theta)$.
On $v_pv_l$ the factor for $l$ vanishes by
$(l-p)\cdot(l+p)=0$. The angular derivatives give polynomials of
successive degrees with nonzero top terms. The other exponentials
have distinct nonzero frequencies, so restriction to a generic
line proves independence. This proves extension and dimension.
In particular the entries of the first row of $e^{x\cdot \mathbf A}$
belong to $\mathcal H_p$, since the extended solutions realize
arbitrary jets at zero.

We compute the dimension of the space of relations among these
solutions. Let $b_p=\prod_{l\ne p}\mathfrak a_l$. Modulo $\mathfrak a_p$ this equals
$\delta^s T_p^*$. The pairing
$(U,H)\mapsto (UH)(0)$ identifies $\mathcal H_p$ with the
dual of $\mathcal A/(\mathfrak a_p,b_p)$ by jet independence.
Hence the complex dimension of the kernel of the sum map equals
the dimension of the cokernel of
\[
 \mathcal A\longrightarrow\bigoplus_p\mathcal A/(\mathfrak a_p,b_p).
\]
Indeed a sum is zero precisely when all its derivatives vanish at
zero. The cokernel is unchanged if one uses $\mathcal A/(\mathfrak a_p)$
in each summand, since every multiple of $b_p$ in the $p$-th
summand lifts diagonally with zero in every other summand.

Order the labels arbitrarily. On adding the $j$-th summand,
projection of the new cokernel to the previous one is onto with
kernel
\[
 \mathcal A\big/\big(\mathfrak a_j,\textstyle\prod_{i<j}\mathfrak a_i\big).
\]
In fact one may subtract a diagonal lift to make the first $j-1$
components zero. The remaining ambiguity consists of multiples
of the product of the earlier $\mathfrak a_i$, since the $\mathfrak a_i$ are pairwise
coprime. A common nonconstant divisor of two would divide their
difference, a scalar times a real directional derivative, whose
symbol does not divide $\Delta$. Modulo $\mathfrak a_j$ the product reduces
to a nonzero constant times $j-1$ real directional derivatives.
Thus the increment is $2(j-1)$ by \eqref{eq:basis} for $j\ge2$,
and the first cokernel is zero. The total dimension is
\[
 \sum_{j=2}^n 2(j-1)=n(n-1)=ns .
\]
The involution $H_p\mapsto\overline{H_{-p}}$ is a real structure
on this complex kernel, so its fixed space has real dimension
$n(n-1)$. Finally dilation $x\mapsto\delta x$ bijects the
extended solution spaces at frequency one and $\delta$, preserving
all relations and the real structure. Formula \eqref{eq:dual}
gives the claimed analytic dependence.
\end{proof}

We now realize the individual moments with one scalar test
function. If a bounded real tuple $F$ annihilates $\mathcal K_\delta$, we
can choose a real smooth $V_0$ supported in a fixed ball compactly
contained in $\Omega$ so that
\[
 \int_\Omega (F_p-V_0)H\,dx=0\qquad(H\in\mathcal H_p,\ p\in\mathcal P).
\]
Indeed, first use complex test functions on the ball. The range
of their moment vectors has annihilator exactly the complex
relations just computed, since vanishing on the ball implies
vanishing on the plane. The given conditions suffice by
complexification. In the list \eqref{eq:dual}, all moments of
fixed tests are analytic in $\delta$. By Lemma~\ref{lem:dimension}
the rank equals $2ns-ns=ns$ for every $\delta>0$.
Choose fixed tests making a square minor $M_\delta$ of size $ns$
invertible at one positive frequency. For some integer $A_0\ge0$,
\[
 \det M_\delta=\delta^{A_0}\gamma(\delta),\qquad \gamma(0)\ne0.
\]
The selected columns span the range for small positive $\delta$.
Solving on this minor and taking real parts gives a real linear choice
with $\|V_0\|_{C^j}\le C_j\delta^{-A_0}\|F\|_\infty$ for every
fixed $j$. Conjugation and index reversal preserve all the equations.

Subtracting $V_0$ gives sources $F_p-V_0$ orthogonal in the
bilinear pairing to $\mathcal H_p$. We solve the resulting
equations with weights determined by $d(x)$.

\begin{lemma}\label{lem:right}
Let $0<\delta\le\delta_0$ with $\delta_0$ sufficiently small.
Suppose $F$ is a real tuple of measurable functions supported in
$\bar\Omega$ with $|F_p|\le M d^{r_0+s}$ in $\Omega$ and
$[H,F]=0$ for every $H\in\mathcal K_\delta$.
Then \eqref{eq:lin} admits a preimage depending real-linearly
on $F$, with $V$ real, $Z$ a real tuple and
$\supp V,\supp Z_p\subseteq\bar\Omega$. For constants $C,A$
independent of $M,\delta$, set $M_*=C\delta^{-A}M$. We have
\[
 |V|\le M_* d^{r_0},\qquad |Z_p|\le M_*d^{r_0+2}.
\]
Write $D^i$ for all weak derivatives of order $i$.
The pair $(V,Z)$ has the representation \eqref{eq:rightformula}
below with
$|D^i B_p|\le M_* d^{r_0+2s-i}$ for $0\le i\le 2s$,
$|Y_p|\le M_*d^{r_0+s+2}$ and the interior control $V_0$
just constructed.
\end{lemma}

\subsection{Weighted division on the truncated domain \texorpdfstring{$\Omega$}{Omega}}
We prove Lemma~\ref{lem:right} in two stages. Smoothing modulo
$L_p$ permits differentiation of a density. An integral formula
for the jets in \eqref{eq:jet} gives a division supported in
$\overline\Omega$. Fix $p$ and extend $f=F_p-V_0$ by zero.
We seek a decomposition
\begin{equation}\label{eq:divide}
 f=L_p Y_p+T_p C_p,\qquad
 |Y_p|\le C M' d^{r_0+s+2},\qquad
 |D^jC_p|\le C_j M' d^{r_0+2s-j}\quad(0\le j\le 2s),
\end{equation}
where $Y_p,C_p$ are supported in $\overline\Omega$ and
$M'=C\delta^{-A_0}M$. Indeed $|f|\le M'd^{r_0+s}$ since $V_0$
has fixed compact interior support. The equality in
\eqref{eq:divide} is distributional on the plane.

To smooth $f$ modulo $L_p$, use a smooth Whitney
partition with patches of diameter comparable to their distance
$r$ from the boundary, with slightly enlarged patches still inside
and of bounded overlap. For example take maximal dyadic squares
whose twentyfold dilates lie in $\Omega$, use smooth cutoff functions
on the doubled squares and divide by their sum. Derivatives of order $j$
are
$O(r^{-j})$, and intersecting enlarged squares have comparable sizes.
Write $f_i$ for a partition piece and solve $L_p u_i=f_i$ on
the fourfold square with zero Dirichlet data. Conjugation gives
$(\Delta+\delta^2)(v_pu_i)=v_pf_i$. On a square of side $O(r)$
the inverse Dirichlet Laplacian has $L^\infty$ norm $O(r^2)$ by
comparison with a quadratic barrier. Hence for small $\delta$ the
Neumann series converges and
\[
  \|u_i\|_\infty\le Cr^2\|f_i\|_\infty.
\]
Choose a scaled smooth cutoff $\eta_i$ equal to one near the
doubled square and supported strictly inside the fourfold square.
Set
\[
 Y_p^0=\sum_i\eta_i u_i,\qquad
 g=-\sum_i\big(2\nabla\eta_i\cdot\nabla u_i+(L_p\eta_i)u_i\big),
 \qquad f=L_pY_p^0+g .
\]
On the support of $\nabla\eta_i$ the equation is homogeneous.
Interior estimates on rescaled squares
\cite[\S6.3.1]{Evans10} and bounded overlap give
\[
 |Y_p^0|\le CM'd^{r_0+s+2},\qquad
 |D^j g|\le C_j M'd^{r_0+s-j}\quad(0\le j\le 3s+2).
\]
Each cutoff field has compact support inside $\Omega$ and the
series of fields and of their images converge absolutely in $L^1$.
The formula therefore holds for the zero extensions and
$\langle g,H\rangle=\langle f,H\rangle=0$ for $H\in\mathcal H_p$.

To transport $g$ into the interior, cover $\overline\Omega$ by finitely many
patches with smooth partition of unity, each having a ball $U$
compactly inside $\Omega$ such that for all $x$ in the patch inside
$\Omega$, $y\in U$ and $0\le\tau\le1$,
\begin{equation}\label{eq:lines}
 z=(1-\tau)x+\tau y\in\Omega,\qquad
 d(z)\ge c(d(x)+\tau).
\end{equation}
Near the outer boundary take an inward ball on the local radial
line. Convexity gives the distance bound \eqref{eq:lines} near
$\partial D_{\rm norm}'$,
and a separating half-plane keeps the segments away from the
inner disk. Near the inner circle take a ball displaced radially
outwards. Its projection on $x/|x|$ exceeds $5/4$ by a fixed
amount throughout a sufficiently small patch. Interior patches
can be balls. Compactness gives the finite cover.

For a test function $\phi$ on the plane, integrate
\eqref{eq:jet} from $y$ to $x$ and take the first component. With
$e_0$ the first coordinate vector this gives
\begin{align}
 \phi(x)&=e_0^{\top} e^{(x-y)\cdot \mathbf A}J\phi(y) +\int_0^1 e_0^{\top} e^{\tau(x-y)\cdot \mathbf A}
 \sum_i(x_i-y_i)\big(R_i L_p^*\phi+S_i T_p^*\phi\big)(z)\,d\tau .
 \label{eq:linesformula}
\end{align}
Let $g_\nu$ be the portion of $g$ given by one partition function
and $\psi_U$ a smooth probability density compactly supported in $U$.
Multiply \eqref{eq:linesformula} by $g_\nu(x)\psi_U(y)$ and integrate
in $x,y$. The integral term produces distributions $L_pY+T_pC$.
To verify their bounds, consider one row at a time.

For the divisor of order $b=2$ or $s$, each row of degree $h$
in the second line has a coefficient bounded with all fixed
$x,y$ derivatives by $C\tau^h$, multiplying a derivative of
order $j\le h+1-b$ of the transposed divisor applied to $\phi$.
After transfer of derivatives to the density, the output derivative
of order $i$ requires $j+i$ derivatives in $z$. Use $i=0$ for
$b=2$, and $0\le i\le 2s$ for $b=s$. If $\tau<c_1 d(z)$ for small
$c_1$, then $d(x)\asymp d(z)$ and $1-\tau\ge1/2$.
Change $x$ to $z$ holding $y$ fixed. The bound for the differentiated
density is
\[
 C M'\tau^h d(z)^{r_0+s-j-i}.
\]
For $\tau\ge c_1 d(z)$ change $y$ to $z$ holding $x$ fixed.
The factor $\tau^{-2}$ in the Jacobian is compensated by the area
of $|x-z|\le C\tau$. By \eqref{eq:lines} we have $d(x)\le C d(z)$
and $\tau\le C d(z)$. Each $z$ derivative on the transformed
cutoff or coefficient introduces at most a factor $\tau^{-1}$. Thus
their product differentiated $j+i$ times is $O(\tau^{h-j-i})$.
With $d_z=d(z)$ the combined bound after integration is
\begin{align*}
 CM'\Big(d_z^{r_0+s-j-i}\int_0^{c_1d_z}\tau^h\,d\tau
 &+ d_z^{r_0+s}\int_{c_1d_z}^{Cd_z}\tau^{h-j-i}\,d\tau\Big)\\
 &\le C' M'd_z^{r_0+s+h+1-j-i}
 \le C''M'd_z^{r_0+s+b-i}.
\end{align*}
The last step uses $j\le h+1-b$ and boundedness of $\Omega$.
Here $d(z)$ appears in the integration limits after differentiation.
For each fixed $\tau>0$ the density is smooth and
compactly supported inside $\Omega$. The integrated bound has
nonnegative exponent in every required order. Fubini's theorem
therefore justifies the derivatives on the whole plane.

It remains to cancel the moments transported into the interior.
The first line of \eqref{eq:linesformula} contributes
\[
 \left(\int_\Omega g_\nu(x)e_0^{\top} e^{x\cdot \mathbf A}\,dx\right)
 \left(\int_U\psi_U(y)e^{-y\cdot \mathbf A}J\phi(y)\,dy\right).
\]
Choose one common terminal ball in $\Omega$. Connect each $U$ to it
by a finite chain of interior balls, with successive pairs lying
inside convex subsets compactly contained in $\Omega$.
For the difference between successive averages integrate
\[
 \partial_i(e^{-y\cdot \mathbf A}J\phi(y))
   =e^{-y\cdot \mathbf A}(R_i L_p^*\phi+S_i T_p^*\phi)(y)
\]
along the joining segments, averaging at both ends. The resulting
densities are smooth with bounded derivatives and compact interior
support, since on each half of the parameter interval one endpoint
can be changed to the integration point with bounded Jacobian.
The terminal average has total row
\[
 \sum_\nu\int_\Omega g_\nu(x)e_0^{\top} e^{x\cdot \mathbf A}\,dx
 =\int_\Omega g(x)e_0^{\top} e^{x\cdot \mathbf A}\,dx=0
\]
since each entry of $e_0^{\top} e^{x\cdot \mathbf A}$ belongs to $\mathcal H_p$.
Adding $Y_p^0$ to the $L_p$ density gives \eqref{eq:divide} in
$\mathcal D'(\R^2)$, with $\supp Y_p\cup\supp C_p\subseteq\overline\Omega$.

\begin{proof}[Completion of the proof of Lemma~\ref{lem:right}]
Set $B_p=\delta^{-s}C_p$ and let
\begin{equation}\label{eq:rightformula}
 V=V_0+\sum_p P_p B_p,\qquad
 Z_l=Y_l-Q_l B_l-\sum_{p\ne l}\Big(\prod_{p'\ne p,l}L_{p'}\Big)B_p .
\end{equation}
By \eqref{eq:gluefactor} and \eqref{eq:divide},
\begin{align*}
 V+L_l Z_l
 &=V_0+L_lY_l+(P_l-L_lQ_l)B_l =V_0+L_lY_l+T_l C_l=F_l .
\end{align*}
The omitted cross terms cancel because each $P_p$ with $p\ne l$
contains $L_l$. Every operator on $B_p$ in the field formula
has order at most $2s-2$, while $P_p$ has order $2s$.
Thus we may take $A=A_0+s$ in Lemma~\ref{lem:right}.
Finally $Z_l$ and $L_lZ_l=F_l-V$ are bounded and supported in
$\bar\Omega$. Thus $v_l Z_l$ and
$\Delta(v_l Z_l)=v_l(L_l Z_l-\delta^2 Z_l)$ belong to $L^2$,
so $Z_l\in H^2$ by Fourier transformation.
One may average the representations over conjugation and index
reversal. The formulas commute with this operation.
\end{proof}

\subsection{Boundary weights for products}\label{sec:multiply}

In this subsection $r=r_0=s$ is the boundary weight and $M=r+2s$.
In the nonlinear residual, multiplication of the scalar correction
by a smooth tuple may give a term of order $d^r$, whereas the source
for the inverse must have order $d^{r+s}$. We retain enough
Laplacians in the representation of the correction to recover the
missing powers of $d$.

Fix a collar $U=\{x\in\Omega:d(x)<\rho\}$, $0<\rho<1$,
sufficiently small that the interior scalar controls in the
linear construction vanish there. For $0\le j\le s$ write
$w\in\mathcal T_j$ on $U$ if
\begin{equation}\label{eq:Tclass}
 w=E+\sum_{|\alpha|+b\le j}\partial^\alpha\Delta^b C_{\alpha b},
 \qquad |E|\le K d^{r+s},\qquad
 |D^i C_{\alpha b}|\le K d^{M-i}\quad(0\le i\le 2s).
\end{equation}
Here $b$ is a nonnegative integer, derivatives are weak derivatives
and the bounds hold almost everywhere. A summand has differential
order $|\alpha|+2b$, but counts only $|\alpha|+b$ in the index $j$.
In particular the classes are nested, and the respective bounds
for $\mathcal T_s$ and $\mathcal T_{s-1}$ are $O(Kd^r)$ and
$O(Kd^{r+2})$ when $s\ge2$. For $s=1$ the $O(Kd^{r+2})$ bound applies only to the
derivative sum in $\mathcal T_0$, since $E=O(Kd^{r+1})$.

Use the space $\mathcal X$ of pairs $(V,Z)$ with $V$ real and
$Z_{-p}=\overline{Z_p}$, extended by zero from $\Omega$, such that
\begin{equation}\label{eq:X}
 |V|\le K d^r,\qquad |Z_p|\le Kd^{r+2}\quad\text{on }\Omega,
 \qquad V\in\mathcal T_s,\quad Z_p\in\mathcal T_{s-1}
 \quad\text{on }U .
\end{equation}
Define the norm by taking the infimum of $K$ over all
representations in \eqref{eq:Tclass} satisfying \eqref{eq:X}.
The space $\mathcal X$ is Banach.
Indeed the weighted $L^\infty$ spaces for the functions, errors and
indicated derivatives form a finite product of Banach spaces.
The distributional identities on $U$, including those relating
derivatives, and the reality conditions define a closed subspace.
Quotienting by its closed subspace with zero pair gives the
assertion.

The right inverse of Lemma~\ref{lem:right} maps into $\mathcal X$
with the same power of $\delta^{-1}$. Indeed, the functions
$B_p$ in \eqref{eq:rightformula} satisfy the bounds for $C_{\alpha b}$
in \eqref{eq:Tclass}. Every product of $s$ factors $L_l$ is a sum
of the displayed operators with $|\alpha|+b\le s$. The quotient
$Q_p$ also has the required form with $s-1$ in place of $s$.
Indeed, in \eqref{eq:gluefactor} each product in
$Q_p=(P_p-\delta^sT_p)/L_p$ has $s-1$ factors of the form $L_p$
or $L_l-L_p$. The other products in the field formula also
have $s-1$ factors. Finally $Y_p=O(d^{r+s+2})$ contributes to
the error term $E$.

Define $\mathcal Y$ to consist of real tuples of distributions on
the plane with representations
\begin{equation}\label{eq:Y}
 F_p=g_p+L_p h_p,\qquad
 |g_p|\le Kd^{r+s}\quad\text{on }\Omega,\qquad
 \|(0,h)\|_{\mathcal X}\le K ,
\end{equation}
where $g$ is a real tuple extended by zero. The infimum norm is
again Banach by the closed kernel of the map into distributions.
For $H\in\mathcal K_\delta$, use a smooth cutoff equal to one
near $\overline\Omega$ to define the continuous bracket
\[
 [H,F]=[H,g]+\sum_p\langle h_p,L_p^*H_p\rangle=[H,g].
\]
If $[H,F]=0$ for all $H\in\mathcal K_\delta$, choose a
representation \eqref{eq:Y} with $K\le2\|F\|_{\mathcal Y}$.
Apply Lemma~\ref{lem:right} to $g$ and add $(0,h)$ to the resulting
pair. This gives
\[
 \mathcal L(V,Z)_p:=V+L_p Z_p=F_p,\qquad
 \|(V,Z)\|_{\mathcal X}\le C\delta^{-A}\|F\|_{\mathcal Y}.
\]
The representation can be chosen separately for each $F$.
Both $\mathcal X$ and $\mathcal Y$ embed continuously into distributions.

The next estimates use the representations in \eqref{eq:Tclass}
to retain $s$ extra powers of $d$ modulo the range of $L_p$.

\begin{lemma}\label{lem:products}
For $(V,Z),(\widetilde V,\widetilde Z)\in\mathcal X$,
\[
 \|(V\widetilde Z_p)_p\|_{\mathcal Y}
 \le C\|(V,Z)\|_{\mathcal X}
       \|(\widetilde V,\widetilde Z)\|_{\mathcal X}.
\]
Let $a$ be a real tuple and $B$ real, both bounded by $K_0$ on
$\Omega$ and with $C^{4s}$ norms at most $K_0$ in a fixed smaller
collar $0<d<\rho'$, $0<\rho'\le\rho$. Then
\[
 \|(Va_p+BZ_p)_p\|_{\mathcal Y}
 \le C K_0\|(V,Z)\|_{\mathcal X}.
\]
The constants are uniform for $0<\delta\le1$ and may depend
on the collars.
\end{lemma}
\begin{proof}
The product $V\widetilde Z_p$ is $O(d^{2r+2})$ with the corresponding norm
factor, and $2r+2\ge r+s$. Thus it can be put entirely into $g$.
For $Va_p+BZ_p$ choose a smooth cutoff on the plane,
one near $\partial\Omega$, vanishing in $\Omega$ for
$d\ge\rho'/2$. The terms with the complementary cutoff can be
put in $g$. Absorb the cutoff into $a_p,B$ for the remaining terms.

Multiplication by a smooth function $c$ preserves each
$\mathcal T_j$ with a bound by $C\|c\|_{C^{4s}}$. Indeed, writing
$\mathsf{M}_c$ for multiplication, commute it to the right using
\[
 \mathsf{M}_c\partial_i=\partial_i \mathsf{M}_c-\mathsf{M}_{\partial_i c},\qquad
 \mathsf{M}_c\Delta=\Delta \mathsf{M}_c-2\sum_i\partial_i \mathsf{M}_{\partial_i c}
                  +\mathsf{M}_{\Delta c}.
\]
The number of first derivative and Laplacian factors is at most
$j$. Commuting differentiates $c$ at most $2s$ times, and the
product rule for $D^i C_{\alpha b}$ uses at most $2s$ further
derivatives. The resulting coefficient functions vanish for
$d\ge\rho'/2$ and are extended by zero off $U$.

It remains to reduce a localized $\mathcal T_s$ term modulo
$L_p$. Recall $D_p=2\mathrm{i}p\cdot\nabla$ from \eqref{eq:operators}, so
$L_p=\Delta+\delta D_p$. For each summand use
\[
 \partial^\alpha\Delta^b C
 =L_p\!\left(\sum_{\nu=0}^{b-1}
     \partial^\alpha\Delta^{b-1-\nu}(-\delta D_p)^{\nu} C\right)
   +\partial^\alpha(-\delta D_p)^b C .
\]
For $b=0$ the sum vanishes. Each term in parentheses has at
most $s-1$ factors and differential order at most $2s-2$, so their
sum is admissible as $h_p$ in \eqref{eq:Y}, including the pointwise
bound $O(d^{r+2})$. The last term has order at most $s$ and hence
size $O(d^{M-s})=O(d^{r+s})$, as required for $g_p$.

These identities persist under zero extension. For a localized
coefficient function $C$ in \eqref{eq:Tclass}, each weak derivative
through order $2s$ equals the zero extension of its interior
derivative. To prove this, multiply $C$ by
a smooth function with derivatives $O_i(h_0^{-i})$, zero for
$d<h_0$ and one for $d>3h_0$, obtained by mollifying
an interior indicator. In order $i\le2s$ all cutoff errors
are $O(h_0^{M-i})$ on a strip whose area tends to zero.
This proves convergence in $L^1$ of the derivatives through
the stated order. Averaging over conjugation and index reversal
if needed gives the required reality conditions.
\end{proof}

\section{A positive radial core}\label{sec:finitecore}
We now construct an interior potential that matches finitely many
free boundary modes and admits independent variations of the
corresponding symmetric matrix. In Section~\ref{sec:finitecore},
$Q$ denotes a bounded real
radial potential in the unit disk $B_1$. For each integer $\iota\ge0$
write the regular solution of $(\Delta+Q)u=0$ in mode $\iota$ as
$r^\iota f_\iota(r)Y_\iota(\theta)$, where $Y_\iota$ is a real
circular harmonic and $f_\iota(0)=1$. Its boundary logarithmic
derivative is
\[
 \nu_\iota(Q)=\iota+f_\iota'(1)/f_\iota(1)
                  \qquad\text{if } f_\iota(1)\ne0 .
\]
When the Dirichlet problem is invertible, $\nu_\iota(Q)$ is the
Dirichlet-to-Neumann eigenvalue in degree $\iota$.
We first prescribe $\nu_\iota(Q)$ for a finite list of degrees.

\begin{lemma}\label{lem:finitecore}
For every integer $N\ge1$ there is a bounded radial $Q$ on $B_1$
with $\operatorname*{ess\,inf}Q>0$ and $f_\iota(1)\ne0$ for every
$\iota\ge0$ such that
\[
 \nu_\iota(Q)=\iota\quad(0\le\iota\le N),\qquad
 \nu_\iota(Q)>\iota/2\quad(\iota>N).
\]
The Jacobian of $(\nu_0,\ldots,\nu_N)$ at $Q$ is nonsingular
in $N+1$ bounded radial directions.
The potential may be taken piecewise constant.
\end{lemma}
\begin{proof}
We first match modes $0,\ldots,N$ using ideal radial layers.
The radial equation is
$(r^{2\iota+1} f_\iota')'=-r^{2\iota+1}Qf_\iota$.
In logarithmic radius $y=\log r$ set $F(y)=f_\iota(e^y)$ and
$G=F_y$. For the radial equation in this proof put $\kappa=2\iota$. Then
\[
 F_y=G,\qquad G_y=-\kappa G-e^{2y}Q(e^y)F .
\]
Start with $(F,G)=(1,0)$, zero background, and formal jumps
$G\mapsto G-pF$ at increasing logarithmic radii $y_j$ with a large spacing $L$,
\[
 y_j=-\log 2-(N+1-j)L,\qquad a_j=e^{y_j},
 \qquad 1\le j\le N+1 .
\]
The strengths are $p_1,\ldots,p_N,\alpha/L$.
The free transfer over a gap of length $L$ is
\[
 T_\kappa(L)=\begin{pmatrix}1&J_\kappa(L)\\0&e^{-\kappa L}\end{pmatrix},
 \qquad
 J_\kappa(L)=
 \begin{cases} L &\kappa=0,\\ (1-e^{-\kappa L})/\kappa &\kappa>0.\end{cases}
\]
Write $F_-,G_-$ for the values just before the last jump, and
$R_\kappa=G_--(\alpha/L)F_-$ for the value of $G$ just after it.
For $\kappa=0$, one jump and gap send $(F,G)$ to
$(F+L(G-pF),G-pF)$. Induction gives, with $c=(-1)^N\prod_{j=1}^N p_j$,
\[
 F_-=cL^N+O(L^{N-1}),\qquad G_-=cL^{N-1}+O(L^{N-2}).
\]
For $\kappa>0$, the transfer sends $(F,G-pF)$ to
$(F+(G-pF)/\kappa,0)$ up to exponentially small errors.
Consequently
\begin{align*}
 L^{1-N}R_0&\longrightarrow c(1-\alpha),\\
 L R_\kappa&\longrightarrow
 -\alpha\prod_{j=1}^N(1-p_j/\kappa)
                   \qquad(\kappa=2,4,\ldots,2N).
\end{align*}
Both $L^{1-N}R_0$ and $L R_\kappa$ for $\kappa>0$ are smooth in $1/L$ at zero. In degree
zero the rescaled expression is polynomial in $1/L$, and for positive degrees the
exponential remainders extend by zero to $1/L<0$.
Denote the respective limits by $R_0^*,R_\kappa^*$.
At $p_j=2j,\ \alpha=1$ the only nonzero entries of the
limiting Jacobian are
\[
 \partial_\alpha R_0^*=-c,\qquad
 \partial_{p_j}R_{2j}^*=\frac{1}{2j}\prod_{i\ne j}(1-i/j)
 \quad(1\le j\le N).
\]
The implicit function theorem \cite[Theorem~15.1]{Deimling85}
therefore gives positive strengths
with $R_\kappa=0$ for the prescribed modes when $L$ is large.
The final free interval has length $\log 2$ and
$G(0)=2^{-\kappa}R_\kappa$. Every transfer is invertible, so
$G(0)=0$ forces $F(0)\ne0$. At these matched parameters,
\[
 d\nu_\iota=\frac{2^{-\kappa}}{F(0)}\,dR_\kappa ,
\]
and the Jacobian remains nonsingular.

We next estimate the modes $\iota>N$.
For $\kappa\ge2N+2$, the matrices $T_\kappa(L)$ converge uniformly
to $\left(\begin{smallmatrix}1&1/\kappa\\0&0\end{smallmatrix}\right)$.
Since $p_j\to2j$ and $\alpha/L\to0$, uniformly in this range
\[
 F(0)=\prod_{j=1}^N(1-2j/\kappa)+o(1)
 \ge \frac{N!}{(N+1)^N}+o(1),\qquad G(0)=o(1).
\]
Fix $L$ large enough that $F(0)>0$ and $|G(0)/F(0)|<\iota/4$
for $\iota>N$.

We realize the jumps by bounded potentials on thin annuli.
At $a=a_j$ replace a jump of strength $p$ by the constant
$p/(ah)$ on $(a,a+h)$, in addition to a small positive constant
background $Q_{\rm bg}$. Take $h>0$ so that all layers are
disjoint and lie in $(0,1)$. With $\xi=(r-a)/h$ the equations are
\[
 F_\xi=(h/r)G,\qquad
 G_\xi=-(\kappa h/r)G-\big(pr/a+h r Q_{\rm bg}\big)F .
\]
At $h=0$ this gives exactly the jump. The transfers across layers
and between them are smooth in the parameters near $h=0$.
At the origin use the Volterra equation
\begin{equation}\label{eq:gluevolterra}
 f_\iota(r)=1-\int_0^r K_\kappa(\rho/r)\,\rho Q(\rho) f_\iota(\rho)\,d\rho,
 \qquad K_\kappa(b)=
 \begin{cases}-\log b&\kappa=0,\\ (1-b^\kappa)/\kappa&\kappa>0.\end{cases}
\end{equation}
Equation~\eqref{eq:gluevolterra} follows by integrating the radial equation twice.
The bound $0\le K_\kappa(\rho/r)\le-\log\rho$ for $\rho\le r\le1$
gives locally uniform convergence of the Volterra series in
bounded backgrounds. Thus the implicit function theorem preserves
the matched eigenvalues and nonsingular Jacobian as $h$ and the
background increase slightly from zero.
For $\kappa>0$ put $I_Q=\int_0^1 r|Q(r)|\,dr$. The bound
$K_\kappa\le1/\kappa$ and the integrated radial equation give
\begin{align*}
 \|f_\iota-1\|_\infty&\le e^{I_Q/\kappa}-1,\\
 |r f_\iota'(r)|
 &=\left|\int_0^r(\rho/r)^\kappa\rho Q(\rho) f_\iota(\rho)\,d\rho\right|
 \le I_Q e^{I_Q/\kappa}.
\end{align*}
The contribution of a layer to $I_Q$ is $p(1+h/(2a))$ in addition
to the background. Hence $I_Q$ stays bounded as $h\downarrow0$
with $L$ fixed. For all sufficiently high modes we obtain
$|f_\iota(1)|\ge1/2$ and $|f_\iota'(1)/f_\iota(1)|<\iota/2$.
For the finitely many remaining degrees $\iota>N$, continuity
preserves $f_\iota(1)\ne0$ and $\nu_\iota(Q)>\iota/2$.
\end{proof}

The moment equations for different waves couple distinct circular
harmonics. We therefore prescribe the entire symmetric variation
of the boundary map on a finite set of modes.

\begin{lemma}\label{lem:finiteblock}
Given integers $M\ge N\ge1$, one may choose $Q$ in
Lemma~\ref{lem:finitecore} so that the differential at $Q$ of the
Dirichlet-to-Neumann map compressed to the real circular harmonics
of degrees zero through $M$ is onto the symmetric matrices on that
space. The controls can be chosen smooth and compactly supported
in a fixed open annulus $0<r_-<r<r_+<a_1$, with $a_1$ the
innermost layer radius in the construction of $Q$.
For controls invariant under a finite subgroup of $O(2)$ the
range is the invariant symmetric matrices.
\end{lemma}
\begin{proof}
In the layer construction take $Q_{\rm bg}=b r^{2\beta-2}$
first, with $\beta>1$ irrational and $b>0$ sufficiently small.
Apply the same implicit function theorem at fixed positive $h$,
initially with zero background. The high-mode bounds from \eqref{eq:gluevolterra} still apply. Before adding a positive constant, the regular solution
in the disk inside the first layer is
\[
 f_\iota(r)=\sum_{j=0}^\infty
 \frac{(-b r^{2\beta}/(4\beta^2))^j}{j!(1+\iota/\beta)_j},
 \qquad (a)_j=\prod_{i=0}^{j-1}(a+i).
\]
Substitution verifies the formula. We claim that the radial functions
$r^{\iota+\iota'}f_\iota f_{\iota'}$ for $0\le\iota\le \iota'\le M$ are linearly
independent on any open radial interval in that disk.
By real analyticity for $r>0$ one may check independence near zero.
Different values of $s_*=\iota+\iota'$ have disjoint sets of exponents since
$\beta$ is irrational. In a vanishing combination every coefficient
must vanish, by successively taking the smallest exponent. For fixed
$s_*$ the coefficient in $f_\iota f_{\iota'}$ of
$(-b r^{2\beta}/(4\beta^2))^j$ is
\[
 \frac{(1+s_*/\beta+j)_j}
 {j!(1+\iota/\beta)_j(1+\iota'/\beta)_j}.
\]
The coefficient of order $j$ follows by multiplying the series and using the binomial convolution
identity, obtained by comparing the coefficient of $X^j$ in
$(1+X)^{j+\iota/\beta}(1+X)^{j+\iota'/\beta}$.
For $m_*$ pairs with the same sum, take rows $0\le j<m_*$.
After removing nonzero row factors these entries are
\[
 \prod_{i=1}^j \big(\iota \iota'/\beta^2+i s_*/\beta+i^2\big)^{-1}.
\]
Multiplying each column by the denominator in its last row gives
monic polynomials of degrees $m_*-1,m_*-2,\ldots,0$ evaluated at the
distinct numbers $\iota \iota'/\beta^2$. The resulting Vandermonde
matrix in a monic polynomial basis is invertible, proving independence.

Let $\{\varphi_i\}$ be a real orthonormal boundary basis of
circular harmonics of degrees at most $M$. Let $u_i$ be the
corresponding regular solutions normalized to have traces
$\varphi_i$. For a fixed pair of positive distinct degrees the four angular products
of the two real bases are independent, by the sum and difference
formulas. For a repeated positive degree the three symmetric products
are independent. Multiplication by the nonzero constant harmonic
preserves the basis in each degree up to a scalar factor.
Thus the unordered products $u_i u_j$ are linearly independent
on the annulus, since boundary normalization only multiplies
the radial factors by nonzero constants.

The Dirichlet problem is invertible. Indeed, in each angular
mode the regular radial factor $R_\iota=r^\iota f_\iota$ is nonzero
near zero for $r>0$. A second independent solution there is
\[
 R_\iota(r)\int_r^{r_*}\frac{dt}{t R_\iota(t)^2},
 \qquad 0<r<r_*<a_1 ,
\]
with $r_*$ small. It has a logarithmic singularity for $\iota=0$
and a singularity of order $r^{-\iota}$ otherwise, so it is
excluded by finite energy. Since $f_\iota(1)\ne0$, all modes of
a homogeneous Dirichlet solution vanish. The Fredholm alternative
\cite[\S6.2.3]{Evans10} gives invertibility, which persists in a
small $L^\infty$ neighborhood by the Neumann series.

Write $\Lambda(Q)$ for the Dirichlet-to-Neumann map. For a real
perturbation $w$, the derivative $\dot u_i$ with fixed boundary
data $\varphi_i$ satisfies
\[
 (\Delta+Q)\dot u_i=-w u_i,\qquad \dot u_i|_{\partial B_1}=0.
\]
Green's formula against the solution $u_j$ with trace $\varphi_j$
gives
\begin{equation}\label{eq:gluedtn}
 \langle\Lambda'(Q)[w]\varphi_i,\varphi_j\rangle_{\partial B_1}
 =-\int_{B_1} w u_i u_j\,dx .
\end{equation}
If a linear combination of the entries in \eqref{eq:gluedtn}
with $i\le j$ vanished for every $w\in C^\infty_c$ in the annulus,
the corresponding linear combination of $u_i u_j$ would vanish
there. Independence gives surjectivity. Select finitely many such controls with invertible
matrix. Add a sufficiently small positive constant to the background
and retune the layers by the implicit function theorem.
The determinant stays nonzero by continuity. To obtain a
piecewise constant potential, approximate the radial background
uniformly by positive step functions. The same conclusion holds
after retuning, since for fixed positive layer widths
the derivative in the strengths is invertible and depends continuously
on the background in $L^\infty$. Finally, averaging controls over
the finite subgroup gives the assertion about symmetry. Indeed, for a finite
group $\mathcal G\subset O(2)$, write $R_g f=f\circ g^{-1}$
and $\mathcal J(w)$ for the compressed derivative in
\eqref{eq:gluedtn}. Equivariance at a radial potential gives
\[
 \mathcal J\left(\frac1{|\mathcal G|}\sum_{g\in\mathcal G}R_g w\right)
 =\frac1{|\mathcal G|}\sum_{g\in\mathcal G}
       R_g\mathcal J(w) R_g^{-1}.
\]
If $\mathcal J(w)$ is invariant, the average on the right is
$\mathcal J(w)$, and the averaged control retains annular support.
\end{proof}

\subsection{Symmetric controls and skew relations}\label{sec:skew}
We separate the moment conditions of Subsection~\ref{sec:finite}
that symmetric variations can match from those forced by Green's
identity. Set $t=ns/2$. On the unit circle put
\[
 f_p=v_p|_{\partial B_1},\qquad
 h_p=(H_p/v_p)|_{\partial B_1},\qquad
 \mathcal B_J(H)=\sum_p\int_{\partial B_1} h_p J f_p\,dS .
\]
Here $H\in\mathcal K_\delta$, and $J$ is any real symmetric
matrix in finitely many real orthonormal circular harmonics,
extended by zero on their orthogonal complement and by complex
linearity. Both traces come from solutions of the free equation
$\Delta+\delta^2$, since $(\Delta+\delta^2)(H_p/v_p)=v_p^{-1}L_p^*H_p$.
Thus the following kernel calculation can be made on the boundary.

\begin{lemma}\label{lem:skew}
For all sufficiently small $\delta>0$, the common kernel of
the $\mathcal B_J$ on $\mathcal K_\delta$ consists exactly of
\begin{equation}\label{eq:skew}
 H_p=v_p\sum_l C_{pl}v_l,\qquad
 C_{pl}=-C_{lp},\qquad C_{-p,-l}=\overline{C_{pl}} .
\end{equation}
Its real dimension is $t$.
\end{lemma}
\begin{proof}
Vanishing of all these forms is equivalent by completeness to
\[
 \sum_p(h_p\otimes f_p+f_p\otimes h_p)=0 .
\]
The tensor is real by simultaneous conjugation and index reversal.
The $f_p$ are independent over $\C$ by free Dirichlet uniqueness
for small $\delta$ and independence of plane waves on a generic
line. For any continuous complex linear functional $\ell_*$ on
$L^2(\partial B_1)$ annihilating the $f_p$, contraction gives
\[
 \sum_p\ell_*(h_p) f_p=0,\qquad \ell_*(h_p)=0\quad\text{for all }p .
\]
Hence $h_p=\sum_l C_{pl}f_l$. Comparing coefficients of
$f_p\otimes f_l$ gives $C_{pl}+C_{lp}=0$, and conjugation
gives the reality condition in \eqref{eq:skew}. The identities
$h_p=\sum_l C_{pl}f_l$ extend
first inside the disk by uniqueness and then to the whole plane
by analyticity. Conversely $v_pv_l\in\mathcal H_p$ for $l\ne p$
by \eqref{eq:dual}, including the constant for $l=-p$. The skew
condition forces both the sum and the tensor to vanish.
The matrices in \eqref{eq:skew} form the fixed space of a real
structure on the $t$-dimensional complex space of skew matrices,
and the parametrization is injective.
\end{proof}

Choose a basis of $\mathcal K_1$ whose last $t$ members are given
by \eqref{eq:skew} at frequency one for a fixed real basis of the
matrices $C$. These tuples are independent by independence of
plane waves on the plane. Dilate this basis as in
Lemma~\ref{lem:dimension} to obtain $H^i$ for $1\le i\le 2t$.
There are fixed symmetric matrices $J_1,\ldots,J_t$ on finite
sets of real circular harmonics, as in Lemma~\ref{lem:skew}, and fixed
smooth real tuples $\mathcal D^1,\ldots,\mathcal D^t$ supported in
one ball compactly contained in $\Omega$ such that the matrix
with columns
\begin{equation}\label{eq:finiteM}
 \big(-\mathcal B_{J_j}(H^i)\big)_{i=1}^{2t},\qquad
 \big([H^i,\mathcal D^j]\big)_{i=1}^{2t}
 \qquad(1\le j\le t)
\end{equation}
in two successive groups is invertible for small $\delta>0$.
The inverse of \eqref{eq:finiteM} and the inverse of its last diagonal block are bounded
by $C\delta^{-B_0}$ for some fixed integer $B_0\ge0$.

Choose the $J_j$ in \eqref{eq:finiteM} to make the top $t$ entries of
the first $t$ columns independent at one small positive frequency by
Lemma~\ref{lem:skew}. The bottom $t$ entries of each of these columns
vanish identically. Choose the $\mathcal D^j$ to give the last $t$ columns
independent bottom halves at that frequency, using independence
of the last $t$ analytic tuples on the ball and nondegeneracy of
the real pairing. Both diagonal determinants are analytic at zero
and nonzero at the chosen frequency. Their finite orders at zero
give the bounds. In particular $B_0$ and the largest degree of
the matrices $J_j$ are fixed before the truncation order $N$ is chosen.

\section{Boundary matching and the residual}\label{sec:match}

We match the boundary operator and its first variation on finitely
many modes, then join the fields on an annulus. In normalized coordinates we consider the operator $\Delta+U$, where
the full potential $U$ satisfies
$\supp(U-\delta^2)\subseteq\overline{D_{\rm norm}}$. Write
\[
 \Lambda(U):H^{1/2}(\partial B_1)\longrightarrow H^{-1/2}(\partial B_1)
\]
for the Dirichlet-to-Neumann map whenever the Dirichlet problem
is invertible. Let $\Pi_N$ project onto frequencies of absolute
value at most $N$ in the circular harmonics. Choose
$N\ge2n$ at least as large as the largest degree in the matrices
$J_j$ of \eqref{eq:finiteM}. The inverse estimate \eqref{eq:cost}
will determine a further lower bound on $N$.
Constants indexed by $N$ may also depend on the fixed geometry
and directions.

The radial potential fixes the unperturbed modes. We prescribe
the first variation using the matrices $J_j$ of Subsection~\ref{sec:skew}.

\begin{lemma}\label{lem:tuning}
There are uniformly bounded real functions
$Q_\delta,E_\delta,W^j_\delta$ on the unit disk, with
$Q_\delta\ge c_N>0$ and $Q_\delta$ radial, depending smoothly
on small $\delta\ge0$, such that
\begin{align}
 \Pi_N\Lambda(Q_\delta)\Pi_N
   &=\Pi_N\Lambda(\delta^2)\Pi_N, \label{eq:base}\\
 \Pi_N\Lambda'(Q_\delta)[E_\delta]\Pi_N
   &=\Pi_N\Lambda'(\delta^2)[S]\Pi_N, \label{eq:econtrol}\\
 \Pi_N\Lambda'(Q_\delta)[W^j_\delta]\Pi_N&=J_j\quad(1\le j\le t) .
 \label{eq:wcontrol}
\end{align}
Here $J_j$ are the controls in \eqref{eq:finiteM}, and the angular
frequencies of $E_\delta$ are bounded in absolute value by $n$.
On $B_2$ the potential equal to $Q_\delta$ on $B_1$ and
$\delta^2$ in the surrounding annulus also has invertible Dirichlet
problem with uniform bounds for small $\delta$.
\end{lemma}
\begin{proof}
At $\delta=0$ take $Q_0=Q$ from
Lemmas~\ref{lem:finitecore}--\ref{lem:finiteblock}, with $M=N$.
Since $\nu_\iota(Q_0)=\iota=\nu_\iota(0)$ for $0\le\iota\le N$,
vary the $N+1$ radial strengths by the implicit function theorem
\cite[Theorem~15.1 and Corollary~15.1]{Deimling85} to obtain \eqref{eq:base}. The lower bound persists for small
$\delta$. By \eqref{eq:gluedtn} a fixed finite set of controls
continues to span all symmetric matrices on the compressed space.
Solving on this set gives smooth choices in
\eqref{eq:econtrol}--\eqref{eq:wcontrol}.
At a radial potential the differential intertwines rotation of
the perturbation and conjugation of the boundary operator.
Compression commutes with this action.
As $\Phi_\delta$ is radial on $B_3$, $S$ has only frequencies of absolute
value at most $n$ there. Indeed each factor of $P$ uses either
a Laplacian or a single first derivative. Let $\mathcal A_n$ denote the angular projection
on the disk,
\[
 (\mathcal A_n f)(r,\theta)=\frac1{2\pi}\int_0^{2\pi}
     \sum_{a=-n}^n e^{\mathrm{i}a\varphi} f(r,\theta-\varphi)\,d\varphi .
\]
Apply the corresponding average of conjugations to
\eqref{eq:econtrol}. Radiality of both base potentials yields
\[
 \Pi_N\Lambda'(Q_\delta)[\mathcal A_n E_\delta]\Pi_N
 =\Pi_N\Lambda'(\delta^2)[\mathcal A_n S]\Pi_N
 =\Pi_N\Lambda'(\delta^2)[S]\Pi_N.
\]
We can therefore replace $E_\delta$ by $\mathcal A_n E_\delta$.

To prove invertibility on $B_2$, take a homogeneous Dirichlet solution $u$
on $B_2$ at $\delta=0$, with trace $f$ on $\partial B_1$. The
field is harmonic in the outer annulus. On its inner boundary
the outward normal is $-e_r$, where $e_r=x/|x|$, so
\[
 0\le\int_{B_2\setminus\bar B_1}|\nabla u|^2\,dx
 =-\langle\Lambda(Q_0) f,\bar f\rangle_{\partial B_1}\le0
\]
by the nonnegative eigenvalues in Lemma~\ref{lem:finitecore}.
The outer trace is zero. Hence $u$ vanishes first in the annulus
and then in $B_1$ by interior Dirichlet uniqueness.
The Fredholm alternative and a small bounded perturbation give
the asserted uniform inverse.
\end{proof}

Use the exterior functions $B,o_p$ of Lemma~\ref{lem:outside}
and parameters $\tau\in\R^t$ to define
\[
 U_{\lambda,\tau}=
 \begin{cases}
 Q_\delta+\lambda E_\delta+\sum_{j=1}^t\tau_j W^j_\delta
                   &\text{on }B_1,\\
 \delta^2+B &\text{outside }\overline B_1 .
 \end{cases}
\]
Take the exact inner Dirichlet solutions
\[
 (\Delta+U_{\lambda,\tau})b_p=0\quad\text{in }B_2,\qquad
 b_p=o_p\quad\text{on }\partial B_2 .
\]
Both field tuples are real in the index sense. On $B_2$ we have
$B=\lambda S$ and $o_p=v_p(1+\lambda A_p)$, with
\begin{equation}\label{eq:onB2}
 (\Delta+\delta^2+\lambda S)o_p=\lambda^2 v_p S A_p .
\end{equation}
For the inner problem we extend the formulas $B=\lambda S$ and
$o_p=v_p(1+\lambda A_p)$ on $B_2$ to a neighborhood of
$(\delta,\lambda)=(0,0)$. The functions $S,A_p$ there depend
polynomially on $\delta$ by Lemma~\ref{lem:positive}
and \eqref{eq:operators}. For the exterior construction we retain
the conditions $\delta>0$, $\lambda>0$ and $\lambda/\delta^2$
sufficiently small. Uniform invertibility, the Neumann series and elliptic
regularity \cite[\S\S6.3.1--6.3.2]{Evans10} give smooth parameter
dependence of $b_p$ in $H^2(B_2)$ and in every fixed smooth norm
on closed subannuli of $1<|x|<2$. In particular, the following
comparison can be obtained by differentiation at $\lambda=0$.

\begin{lemma}\label{lem:close}
In any fixed closed subannulus of $1<|x|<2$ and any fixed $C^j$
norm,
\[
  b_p-o_p=O\big(\delta^{N-s}+\lambda^2+|\tau|\big)
\]
for small parameters.
\end{lemma}
\begin{proof}
Work at $\tau=0$. For the boundary data on $\partial B_2$ write
$\Pi_j$ also for the corresponding Fourier projection there.
The degree-$a$ Taylor coefficient of $v_p$ in $\delta$ is a
polynomial in $x$ of degree $a$. Since $A_p$ has angular frequencies
at most $s$ on this circle, in any fixed smooth norm
\begin{equation}\label{eq:gluetails}
 \|(1-\Pi_j)v_p\|=O(\delta^{j+1}),\qquad
 \|(1-\Pi_j)(v_p A_p)\|=O(\delta^{j+1-s})
 \qquad(j\ge s).
\end{equation}
At $\lambda=0$ the inner and free disk solutions coincide on the
annulus for any boundary data of degrees at most $N$. Indeed, extend
the trace of the free disk solution on $\partial B_1$ into $B_1$ by
the Dirichlet solution for $Q_\delta$. Radiality and \eqref{eq:base} match the normal derivatives,
and uniqueness on $B_2$ identifies the resulting field. By
\eqref{eq:gluetails} the error at order zero is $O(\delta^{N+1})$.

For comparison take the reference problem with potential
$\delta^2+\lambda S$ on all of $B_2$ and boundary data $o_p$.
By \eqref{eq:onB2} its solution agrees with $o_p$ in value and
first $\lambda$-derivative at zero. The part of this derivative
due to the boundary data $v_pA_p$ differs from its counterpart
for the inner problem by $O(\delta^{N+1-s})$, by the preceding
low-mode argument and \eqref{eq:gluetails}.

For fixed boundary values first take any datum with degrees
at most $N-n$. The unperturbed solutions agree on the annulus.
The reference derivative has frequencies at most $N$ since
the forcing potential $S$ can shift frequencies by at most $n$.
Use the reference derivative outside $B_1$ and solve the inner
differentiated equation with this trace. On $\partial B_1$ its
normal derivative is
\[
 \Lambda(Q_\delta)\dot f+\Lambda'(Q_\delta)[E_\delta] f ,
\]
where $f,\dot f$ are the reference trace and its derivative.
The first term agrees with its free counterpart by \eqref{eq:base}.
The second agrees by \eqref{eq:econtrol}, since both outputs have
degrees at most $N$ by the angular bound on the perturbations
and radiality of the unperturbed problems. Thus the two derivatives
agree in the annulus by uniqueness. By \eqref{eq:gluetails} the
omitted part $(1-\Pi_{N-n})v_p$ is $O(\delta^{N-n+1})=
O(\delta^{N-s})$, and the derivative maps are uniformly bounded.
Taylor's formula therefore gives
\[
 \|b_p-o_p\|_{C^j}
 \le C_{N,j}\big(\delta^{N+1}+|\lambda|\delta^{N-s}
                    +\lambda^2+|\tau|\big)
\]
on the chosen subannulus, proving the claim.
\end{proof}

\subsection{The residual on the transition annulus}
We place the transition strictly inside $\Omega$, so that the
residual vanishes near the artificial inner boundary.
Choose a smooth radial cutoff $\chi$ equal to one on $B_{3/2}$
and zero off $B_{7/4}$. Put
\[
 u_p^0=\chi b_p+(1-\chi)o_p,\qquad
 a_p=u_p^0/v_p-1\ \text{on }\Omega,\qquad
 F_p(\tau)=v_p^{-1}(\Delta+U_{\lambda,\tau})u_p^0 .
\]
We extend $\chi b_p$ by zero from $B_2$. Since the two potentials
agree on the transition annulus, the commutator
$[\Delta,\chi]w=2\nabla\chi\cdot\nabla w+w\Delta\chi$ gives
\begin{equation}\label{eq:gluecomm}
 v_pF_p(\tau)=(1-\chi)(\Delta+\delta^2+B)o_p
              +[\Delta,\chi](b_p-o_p) .
\end{equation}
The first term in \eqref{eq:gluecomm} is supported in
$\overline{D_{\rm norm}'}\setminus B_{3/2}$ by Lemma~\ref{lem:outside}. The commutator is supported in
$3/2\le|x|\le7/4$. Thus $\supp F(\tau)\subseteq\bar\Omega$.
For fixed $\delta,\lambda$ write
$G_j=\partial_{\tau_j}F(0)$ and $M_0=\delta^{N-s}+\lambda^2\delta^{-2}$.
Then
\begin{equation}\label{eq:residual}
 \begin{aligned}
 F(\tau)&=F(0)+\sum_j\tau_j G_j+\mathcal R(\tau),\\
 \|F(0)\|_{\mathcal Y}&\le C_N M_0,\qquad
 \|G_j\|_{\mathcal Y}\le C_N,\\
 \|\mathcal R(\tau)-\mathcal R(\tilde\tau)\|_{\mathcal Y}
      &\le C_N(|\tau|+|\tilde\tau|)|\tau-\tilde\tau|.
 \end{aligned}
\end{equation}
Indeed \eqref{eq:outerres} bounds the first term of
\eqref{eq:gluecomm} by $C\lambda^2\delta^{-2}d^{r_0+s}$,
independently of $\tau$. On the support of the commutator $d$
has a positive lower bound. Lemma~\ref{lem:close} and the uniform
first and second $\tau$-derivative bounds there give
\eqref{eq:residual} by Taylor's formula, taking $h=0$ in
\eqref{eq:Y}. For the products in Lemma~\ref{lem:products} we have
\[
 a_p=(o_p/v_p-1)+\chi(b_p-o_p)/v_p\quad\text{on }\Omega .
\]
Using \eqref{eq:layer}, Lemma~\ref{lem:close} and smallness of
$\lambda/\delta^2$, we may take
$K_0=C_N(\delta^{N-s}+\lambda+|\tau|)$ for $a,B$ and
$K_0=C_N|\tau-\tilde\tau|$ for $a(\tau)-a(\tilde\tau)$.
The same bounds hold in $C^{4s}$ on a sufficiently small fixed
collar, including its inner component where $|x|\ge 5/4$.

\subsection{The augmented moment system}
We compare the moment matrix of the joined fields to the one in
\eqref{eq:finiteM}. This determines the exponent loss in solving the
augmented linear equation. For $1\le i\le 2t$ and $1\le j\le t$
the differentiated residual satisfies
\begin{equation}\label{eq:finiteerror}
 [H^i,G_j]=-\mathcal B_{J_j}(H^i)+O_N(\delta^{N+1-s}+|\lambda|).
\end{equation}
To prove \eqref{eq:finiteerror}, first set $\lambda=0$, incurring an error
of $O_N(|\lambda|)$ by smooth dependence. At $\lambda=0$, $\tau=0$ let
$\dot b_p=\partial_{\tau_j} b_p$ and denote the traces of
$b_p,\dot b_p$ on the unit circle by $g_p,\dot g_p$. Write
$h_p=(H^i_p/v_p)|_{\partial B_1}$. On $1<|x|<2$ one has
$v_p(G_j)_p=(\Delta+\delta^2)(\chi\dot b_p)$, supported in the
cutoff transition region. The free comparison solution $H_p^i/v_p$
has trace $h_p$ and radial derivative $\Lambda(\delta^2)h_p$ at
radius one. There
\[
 \partial_r\dot b_p=\Lambda(Q_\delta)\dot g_p
                    +\Lambda'(Q_\delta)[W_\delta^j]g_p .
\]
Green's second identity on the annulus, with normal $-e_r$ at radius one,
and symmetry of the Dirichlet-to-Neumann maps give
\begin{equation}\label{eq:greenbrackets}
\begin{aligned}
 [H^i,G_j]\big|_{\lambda=0}
 &=-\sum_p\int_{\partial B_1}
       h_p\,\Lambda'(Q_\delta)[W^j_\delta]g_p  +\sum_p\int_{\partial B_1}
       \dot g_p\,\big(\Lambda(\delta^2)-\Lambda(Q_\delta)\big)h_p .
\end{aligned}
\end{equation}
By radiality and \eqref{eq:base}, $g_p=f_p+O_N(\delta^{N+1})$ in $H^{1/2}$.
Indeed at radius two the higher degree tail of $v_p$ has this size,
and the two solutions coincide in the annulus on the lower degrees.
The traces $\dot g_p$ are uniformly bounded for fixed $N$.
The tail of $h_p$ beyond degree $N$ has $H^{1/2}$ norm
$O_N(\delta^{N+1-s})$ by Lemma~\ref{lem:dimension} and Taylor
expansion of the exponentials on the circle. The second sum in
\eqref{eq:greenbrackets} is therefore $O_N(\delta^{N+1-s})$ by radiality
and \eqref{eq:base}. In the first sum of \eqref{eq:greenbrackets}, replace $g_p,h_p$ by $\Pi_N f_p,\Pi_N h_p$ with the same
error, using boundedness of the differentiated maps from
$H^{1/2}$ to $H^{-1/2}$. The compressions in \eqref{eq:wcontrol} now give
\eqref{eq:finiteerror}.

Use the augmented linear expression
\begin{equation}\label{eq:augmented}
 \mathcal L(V,Z)+\sum_{j=1}^t\tau_jG_j+\sum_{j=1}^t\mu_j\mathcal D^j .
\end{equation}
Take $\lambda=\delta^{\mathfrak J}$ with $\mathfrak J>\max\{B_0,2\}$ and $N+1-s>B_0$.
For each $Y\in\mathcal Y$, we can set \eqref{eq:augmented}
equal to $Y$ with $(V,Z)\in\mathcal X$, $\tau,\mu\in\R^t$
satisfying
\begin{equation}\label{eq:cost}
 \|(V,Z)\|_{\mathcal X}+|\tau|+|\mu|
 \le C_N\delta^{-\mathfrak b}\|Y\|_{\mathcal Y},\qquad \mathfrak b=A+B_0 .
\end{equation}
Here $A\ge0$ is the loss of Lemma~\ref{lem:right}. Indeed solve
first for $\tau,\mu$ to match the $2t$ brackets of $Y$.
Let $\mathsf M_\delta$ be the matrix in \eqref{eq:finiteM}
and let $\mathsf E_\delta$ be the change obtained by replacing
the first $t$ columns by $\big([H^i,G_j]\big)_i$. By
\eqref{eq:finiteerror},
\[
 \|\mathsf M_\delta^{-1}\mathsf E_\delta\|
 \le C_N\delta^{-B_0}\big(\delta^{N+1-s}+\delta^{\mathfrak J}\big)=o(1).
\]
The brackets are uniformly bounded on $\mathcal Y$ by
Subsection~\ref{sec:multiply} and Lemma~\ref{lem:dimension}.
The Neumann series yields
\[
 |\tau|+|\mu|\le C_N\delta^{-B_0}\|Y\|_{\mathcal Y}.
\]
Since $G_j,\mathcal D^j$ are bounded in $\mathcal Y$ for fixed $N$,
subtracting their contributions and applying the compatible inverse
of Subsection~\ref{sec:multiply} gives \eqref{eq:cost}.
The exponent $\mathfrak b=A+B_0$ is independent of $N$.

The auxiliary coefficients $\mu_j$ facilitate the linear inversion.
The following identity forces them to vanish in the common
nonlinear equation.

\begin{lemma}\label{lem:skewresidual}
Suppose $\mathfrak J>B_0$, $\lambda=\delta^{\mathfrak J}$ and $\mu\in\R^t$.
Let $u_p\in H^2_{\rm loc}(\R^2)$ satisfy
\[
 \supp(u_p-v_p)\subseteq\overline{D_{\rm norm}},\qquad
 u_p-v_p=O_N(\lambda)\quad\text{on }\bigcup_{j=1}^t\supp\mathcal D^j .
\]
Assume that for one $U\in L^\infty(\R^2)$,
\begin{equation}\label{eq:skewresidual}
 (\Delta+U)u_p=-v_p\sum_{j=1}^t\mu_j(\mathcal D^j)_p .
\end{equation}
Then $\mu=0$ for all sufficiently small positive $\delta$.
\end{lemma}
\begin{proof}
For each of the last $t$ rows in \eqref{eq:finiteM} use its
matrix $C$ from \eqref{eq:skew}. Integrate
$\sum_{p,l}C_{pl}u_l(\Delta+U)u_p$ over a disk $B_R$
containing $\overline{D_{\rm norm}}$ in its interior. The volume integrand
after integration by parts is a skew contraction of the symmetric
array $Uu_lu_p-\nabla u_l\cdot\nabla u_p$. The boundary term is
\[
 \sum_{p,l}C_{pl}\int_{\partial B_R}v_l\partial_r v_p
 =\sum_{p,l}C_{pl}\int_{B_R}
      (\nabla v_l\cdot\nabla v_p-\delta^2v_lv_p)\,dx=0 .
\]
Consequently
\[
 \sum_{j=1}^t \mu_j\sum_{p,l}C_{pl}
             \int_\Omega (\mathcal D^j)_p v_p u_l=0 .
\]
The matrix differs from the last diagonal block of
\eqref{eq:finiteM} by $O_N(\lambda)$, by the assumed bound on
the fixed supports. It is invertible since $\mathfrak J>B_0$.
\end{proof}

\section{A common coefficient for the prescribed waves}\label{sec:close}
We now combine the weighted inverse, the finite-dimensional
controls and the skew identity. The choice of exponents ensures
that the final common correction is smaller than the positive
exterior layer.

\begin{proof}[Proof of Theorem~\ref{thm:main}]
In normalized coordinates put
\[
       U=U_{\lambda,\tau}+V,\qquad u_p=u_p^0+v_p Z_p .
\]
We first allow the skew residual in \eqref{eq:skewresidual}.
Since $U_{\lambda,\tau}=\delta^2+B$ on $\Omega$, the equations
after division by $v_p$ are exactly
\begin{equation}\label{eq:fixed}
 \mathcal L(V,Z)+\sum_{j=1}^t(\tau_j G_j+\mu_j \mathcal D^j)
    = -F(0)-\mathcal R(\tau)-(V a_p+B Z_p+VZ_p)_p .
\end{equation}
We solve \eqref{eq:fixed} in $\mathcal D'(\R^2)$ subject to
$\supp V\cup\supp Z_p\subseteq\overline\Omega$.

Choose the polynomial exponents $A,B_0$ and hence $\mathfrak b$
from \eqref{eq:cost} before $N$. Choose an integer
$\mathfrak J>\mathfrak b+2$, then take $N$ as in Section~\ref{sec:match}
with $N>2\mathfrak J+s$. Set $\lambda=\delta^{\mathfrak J}$. In particular
$\lambda/\delta^2\to0$ and $M_0=O(\lambda^2\delta^{-2})$.
On a ball of radius $\rho_0\le1$ about zero in
$\mathcal X\times\R^t\times\R^t$ within the parameter range,
the right side of \eqref{eq:fixed} is Lipschitz into $\mathcal Y$
with constant $C_N(\lambda+\rho_0)$ by Lemma~\ref{lem:products}
and \eqref{eq:residual}. Its value at zero is bounded in that space
by $C_N\lambda^2\delta^{-2}$.

Let $X=(V,Z,\tau,\mu)$, with the sum norm in \eqref{eq:cost}.
Write $\mathfrak L X$ for \eqref{eq:augmented} and
$\mathfrak N(X)$ for the right side of \eqref{eq:fixed}.
Start at $X_0=0$ and use \eqref{eq:cost} at each step to choose
increments $I_j=X_j-X_{j-1}$ satisfying
\begin{align*}
 \mathfrak L I_1&=\mathfrak N(0),\quad 
 \mathfrak L I_{j+1}=\mathfrak N(X_j)-\mathfrak N(X_{j-1})
                    \qquad(j\ge1).
\end{align*}
Choose $C_N'$ large enough that
\[
 \|I_1\|\le \rho_0/2,\qquad
 \rho_0=C_N'\delta^{-\mathfrak b-2}\lambda^2=o(\lambda).
\]
For small $\delta>0$, while the iterates are in the ball,
\[
 \|I_{j+1}\|
 \le C_N\delta^{-\mathfrak b}(\lambda+\rho_0)\|I_j\|
 \le\tfrac12\|I_j\| .
\]
Induction yields $\sum_{j\ge1}\|I_j\|\le \rho_0$.
Thus $X_j\to X$ in $\mathcal X\times\R^t\times\R^t$.
Telescoping the equations for the increments gives
\[
 \mathfrak L X_{j+1}=\mathfrak N(X_j)
       \longrightarrow\mathfrak N(X)\quad\text{in }\mathcal Y.
\]
Since $\mathfrak L X_{j+1}\to\mathfrak L X$ in distributions,
$X$ solves \eqref{eq:fixed}.

The potential $U$ is real and bounded. By Lemmas~\ref{lem:tuning}
and \ref{lem:outside}, $\supp V\subseteq\overline\Omega$ and
$|\tau|+\|V\|_\infty=o(\lambda)$ give, for small $\delta$,
\[
 U-\delta^2\ge
 \begin{cases}
 c_N/2 &\text{a.e. in } B_1,\\
 \lambda c_{\rm norm}/4
       &\text{a.e. in }D_{\rm norm}\setminus\bar B_1 .
 \end{cases}
\]
Together with the support restrictions on $B$, $o_p-v_p$, $V$ and $Z_p$,
these lower bounds on $U-\delta^2$ give
\[
 \supp(U-\delta^2)=\overline{D_{\rm norm}},\qquad
 w_p:=u_p-v_p,\qquad \supp w_p\subseteq\overline{D_{\rm norm}} .
\]
By \eqref{eq:fixed} the bounded functions
\[
 w_p,\qquad
 \Delta w_p=-Uu_p+\delta^2v_p-v_p\sum_{j=1}^t\mu_j(\mathcal D^j)_p
\]
are compactly supported. Plancherel's theorem gives
$\|w_p\|_{H^2}^2\le2(\|w_p\|_2^2+\|\Delta w_p\|_2^2)$.
On the supports of $\mathcal D^j$ the estimates for $a_p,Z_p$
give $u_p-v_p=v_p(a_p+Z_p)=O_N(\lambda)$.
Lemma~\ref{lem:skewresidual} now yields $\mu=0$.

The scattered fields $w_p$ are compactly supported and hence
outgoing. For uniqueness let $f$ be an outgoing homogeneous
difference. Since $U$ is real, for any disk containing
$\overline{D_{\rm norm}}$ in its interior,
\[
 \operatorname{Im}\int_{\partial B_{R_*}}\bar f\,\partial_r f
 =\operatorname{Im}\int_{B_{R_*}}(|\nabla f|^2-U|f|^2)\,dx=0 .
\]
Thus $f=0$ outside the disk by \cite[Lemmas~2.7--2.8]{CW12}.
For the remaining compactly supported $H^2$ solution, set
$g=e^{\eta x_1}f$ with $\eta>0$. The commuting self-adjoint
and skew-adjoint parts are orthogonal in the real part, so
\[
 4\eta^2\|\partial_1g\|_2^2+\|(\Delta+\eta^2)g\|_2^2
 =\|e^{\eta x_1}\Delta f\|_2^2
 \le \|U\|_\infty^2\|g\|_2^2 .
\]
Poincar\'e's inequality on a fixed strip forces $g=0$ for large
$\eta$, hence $f=0$.

Finally, for a physical center $z\in\R^2$, let
$D=z+(\delta/k)D_{\rm norm}$ and put
\begin{equation}\label{eq:physical}
 y=\frac{k}{\delta}(x-z),\qquad
 q(x)=\frac{U(y)}{\delta^2},\qquad
 u^{\rm phys}_p(x)=e^{\mathrm{i}kp\cdot z}u_p(y)\quad(p\in\mathcal P).
\end{equation}
Then $D$ has center $z$ and inradius $R=5\delta/k$, and we obtain
\[
 \begin{aligned}
  (\Delta_x+k^2q)u_p^{\rm phys}&=0 &&\text{in }\R^2,\\
  u_p^{\rm phys}(x)&=e^{\mathrm{i}kp\cdot x} &&\text{in }\R^2\setminus\overline D,\\
  K_q&=\overline D .
 \end{aligned}
\]
Setting $u_j=u^{\rm phys}_{d_j}$ for $1\le j\le m$ gives
\eqref{eq:target}. Choosing $\delta=kR/5$ realizes every sufficiently
small inradius $R>0$. Here Lemma~\ref{lem:wedgejets} determines the
side-count threshold through $K=3n=6m$; Subsection~\ref{sec:sides} below
sharpens this threshold to $\ell\ge4m+3$.
\end{proof}

\subsection{An explicit bound on the number of sides}\label{sec:sides}
To obtain the explicit bound $\ell\ge4m+3$ in Theorem~\ref{thm:main}, we
impose angular moments through $n$ in place of $3n$, allowing a larger
exterior angle. We then solve the finite reduced equations
\eqref{eq:reduced} below degree $n-2$ one radial power $r^{2t}h_t$ at a
time by varying the coefficients $h_t$ within $\ker L$.

\begin{proof}[Completion of the proof of Theorem~\ref{thm:main} for $\ell\ge4m+3$]
Write $n=2m$. The condition on the integer $\ell$ is
\[
 \ell\ge4m+3
 \quad\Longleftrightarrow\quad
 \pi-2T=\frac{2\pi}{\ell}<\frac{\pi}{n+1}.
\]
Use Lemma~\ref{lem:explicitopening} with $K=n$ and denote the
resulting angular function by $H$. Keep $I=(-T,T)$, $z=e^{\mathrm{i}\theta}$ and
the radial degree $J$ from Section~\ref{sec:angular}.

We first identify the terms coupling two radial powers $h_i$ and $h_j$.
For $a,b,t\ge0$ integers with $ab=0$ set
\[
 d_0=a+b,\quad J=d_0+2t+2<n-2,\qquad
 \kappa=J+2,\qquad c=b+t+2 .
\]
Write $h=\sum_{i\ge0}r^{2i}h_i$ and set
\[
 \mathcal Q_{abt}(h)=
 \left.\partial_\epsilon E_J(v_{b-a})\right|_{\epsilon=0}.
\]
We require $\mathcal Q_{abt}(h)=0$ for every listed triple.
At $J=d_0$ the first derivative vanishes automatically.
For $m=1,2$ the index set of triples $(a,b,t)$ with $J=d_0+2t+2<n-2$
is empty. In all cases
\eqref{eq:retarded} and \eqref{eq:row} show that a product
$h_i h_j$ in $\mathcal Q_{abt}$ requires
\[
 d_0+2i+2+2j\le J=d_0+2t+2,\qquad i+j\le t.
\]
Equality leaves only the leading incident term, a single oscillator
inverse and shift zero in \eqref{eq:row}. Thus for $t>0$ and
$h_0=H$ the dependence on $h_t$ is affine with linear part
\begin{equation}\label{eq:mixedblock}
 B_{abt}(H,G)=\frac1\pi\int_I z^\kappa
                     (H w_{t+1}^G+G w_1^H)\,d\theta .
\end{equation}
Here $w_s^F$ denotes the single oscillator inverse
\[
 (w_s^F)''+(d_0+2s)^2 w_s^F=-Fz^{b-a},\qquad
 w_s^F(-T)=(w_s^F)'(-T)=0 .
\]
Consequently
\begin{equation}\label{eq:mixedtriangular}
 \begin{aligned}
 &\mathcal Q_{ab0}(h)=Q_{ab2}(H),\qquad dQ_{ab2}(H)[G]=B_{ab0}(H,G),\\
 &\mathcal Q_{abt}(h+r^{2t}G)-\mathcal Q_{abt}(h)=B_{abt}(H,G)
                       \qquad(t>0).
 \end{aligned}
\end{equation}

We choose a single $H$ so that for every positive $t$ in the
list, $G\mapsto(B_{abt}(H,G))_{a,b}$ is onto over the reals on
\[
 \mathcal G_t=\{G\in C^\infty_c(I;\R):
                      M_1(G)=\cdots=M_{n+t}(G)=0\}.
\]
To prove this, first define a periodic form $\widehat B_{abt}$
on arbitrary real circle $L^2$ inputs. Replace $w_s^F$ by
$z^{b-a}$ times the multiplier applied to $F$ with entries
$-1/(4(a+s-N)(b+s+N))$, assigning zero to the two resonances $N=a+s$ and $N=-b-s$.
The resulting $\widehat B_{abt}$ is continuous and bilinear. If $H$ on $I$ has its
first $n$ moments zero and $G\in\mathcal G_t$, then on zero extensions
$\widehat B_{abt}(H,G)=B_{abt}(H,G)$.
Indeed the resonant indices for $s=1,t+1$ have absolute value
at most $n$. The homogeneous modes in the difference between
the two oscillator solutions pair to zero by
\[
  1\le\frac{\kappa-(d_0+2s)}2=t+2-s,\qquad
  \frac{\kappa+(d_0+2s)}2=d_0+t+2+s\le \kappa-1\le n.
\]
For arbitrary circle inputs, $\widehat B_{abt}$ has the form
\eqref{eq:explicitmult} with $[H_*]_N$ replaced by $[H]_N$.
The multiplier away from finitely many indices is
\[
 -\frac14\left(
 \frac1{(a+1-N)(b+1+N)}
 +\frac1{(d_0+2t+3+N)(-1-N)}\right).
\]
For fixed $t,c$, the index $b=c-t-2$ is fixed and each row has
a distinct simple positive pole $a+1$. At the periodic function $H_*$
(and open-arc set $U$ from the proof of Lemma~\ref{lem:explicitopening}) with $K+1=n+1$, apply
\eqref{eq:explicitode} to the joint differential consisting of
the linear rows through $n+t$ and the periodic rows
$\widehat B_{abt}(H_*,\cdot)$ on all real tests in $U$. The extra
linear moments contribute only to the trigonometric polynomial
$F_1$. The shifts $c$ of the bilinear rows still satisfy $c\le n$.
If there is a nonzero coefficient of a bilinear row, the leading
coefficient of the homogeneous equation has at most $2n$ zeros,
fewer than the $2(n+1)$ flat endpoints. The same uniqueness
argument rules this out. The linear rows are independent on any
open arc, so the joint map is onto.

Choose finite square lists of tests for each $t$. All these
minors remain nonzero for the same sufficiently small perturbation
of $H_*$ in $L^2$ before the division by $\eta$ in
Lemma~\ref{lem:explicitopening}. Rescaling the perturbed function
preserves the ranks. Now prescribe zero linear rows and restrict
to $\mathcal G_t$. The equality of the two forms on the moment
kernel proves surjectivity for $B_{abt}(H,\cdot)$. For $t=0$
vanishing and rank follow directly from \eqref{eq:angularrows}
and Lemma~\ref{lem:explicitopening}.

We next lift the independent variations into $\ker L$.
Replace \eqref{eq:lift} by
\[
 \widetilde\Psi_\delta=W_n[H]+
    \sum_{t\ge1}\delta^{2t}r^{2n+2t}\phi_t(\theta),
 \qquad \widetilde S_\delta=P(\delta)\widetilde\Psi_\delta ,
\]
using just the positive $t$ for which $2t+2<n-2$. Given a test $G_t$
from the corresponding moment kernel solve
\[
 \prod_{\nu=t+1}^{t+n}(\partial_\theta^2+4\nu^2)\phi_t=G_t
\]
with derivatives of orders $0,\ldots,2n-1$ zero at $-T$.
For $\nu=t+1,\ldots,t+n$ set
$K_\nu(s)=\mathbf 1_{s>0}\sin(2\nu s)/(2\nu)$.
Partial fractions give the zero-data solution on the real line
for the zero extension of $G_t$,
\[
 \phi_t=\sum_{\nu=t+1}^{t+n}
    \left(\prod_{\substack{t<\mu\le t+n\\\mu\ne\nu}}
                    \frac1{4(\mu^2-\nu^2)}\right)K_\nu*G_t.
\]
Each convolution vanishes to the right of the support of $G_t$
because $M_{\pm\nu}(G_t)=0$, and to the left by the support of
$K_\nu$. Thus $\phi_t\in C^\infty_c(I;\R)$. Homogeneity gives
bounded weak derivatives through order $2n$ on bounded sets after
zero extension and
\[
 \Delta^n(r^{2n+2t}\phi_t)
   =r^{2t}\prod_{\nu=t+1}^{t+n}
          (\partial_\theta^2+4\nu^2)\phi_t=r^{2t}G_t.
\]

The series $h_*=\widetilde S_1$ lies in $\ker L$ by
\eqref{eq:firstw} with the new primitive, and
$\widetilde S_\delta(x)=h_*(\delta x)$. Its constant coefficient
is $H$. Adding the term indexed by $t$ changes $h_*$ by
$r^{2t}G_t+O(r^{2t+2})$, since all terms of $P(1)-\Delta^n$
have order at most $2n-2$. The rows with $t=0$ vanish by the
choice of $H$. If $h_*^{(<t)}$ denotes the series obtained
from the earlier terms, choose $G_t\in\mathcal G_t$ to solve
\[
 \big(B_{abt}(H,G_t)\big)_{a,b}
      =-\big(\mathcal Q_{abt}(h_*^{(<t)})\big)_{a,b}.
\]
By \eqref{eq:mixedblock} and \eqref{eq:mixedtriangular} the $t$th rows now vanish, and
all earlier rows are unchanged. For fixed angular functions $G_t$, the
expansion $h_*=H+O(r^2)$ and $H\ge1$ give $h_*\ge1/2$ in the
sector for sufficiently small $r$. The derivative on the lifted tests
is block lower triangular, with diagonal blocks
$G\mapsto(B_{abt}(H,G))_{a,b}$ for $t\ge0$. Its first block uses
variations in the first $n$ moment kernels lifted by $W_n$.
All blocks are onto, all lifted variations belong to $\ker L$,
and their angular supports are compact in $I$.

We can now match the remaining rows in \eqref{eq:deficit}.
Together with the automatic zero values at $J=d_0$, the rows
just treated include every pure mode needed in
\eqref{eq:directions} below degree $n-2$. For each retained $-l$
at degree $J$, vary only the entry
$(a,b,t)=(l,0,(J-l-2)/2)$. Its vector is $e_{-l}$, so the
positive coordinates remain fixed and \eqref{eq:deficit} preserves
the rank. The right inverse, implicit function theorem and
regularity argument of Theorem~\ref{thm:wedge} give local
matching starting from $h_*$, with a positive scaled contrast coefficient $h(\epsilon)>0$ in the
sector for small $r$.
Lemma~\ref{lem:explicitopening} gives the vanishing moments,
evenness, positivity and endpoint values used to construct
$W_n[H]$ in Lemma~\ref{lem:positive}.
The new higher terms inserted with the vertex cutoffs are
$O(\delta^2)$ through order $2n$ on fixed disks. In
Lemma~\ref{lem:outside} the scaling and first-variation identities
hold with the new primitive since
$\widetilde\Psi_\delta(x)=\delta^{-2n}\widetilde\Psi_1(\delta x)$.
The weighted inverse, the core matching and the iteration in
the preceding proof therefore apply on this fixed normalized polygon $D_{\rm norm}$,
completing the proof of Theorem~\ref{thm:main} for all $\ell\ge4m+3$.
\end{proof}

\section{Angle bounds, vertex regularity and side counts}\label{sec:necessary}
The local angle restrictions depend only on the contrast $q-1$ near a
vertex $O$ of $D$. We first obtain the angle and side-count bounds by
testing against singular harmonic functions. We then optimize the
angular energy under the resulting moment conditions, realize equality
for one direction, derive an additional compatibility condition for
several directions, and establish the sharp side bound for a common
first variation.

\subsection{Interior angles of convex polygons}\label{sec:angles}
A combination of the incident waves can vanish to high order at
a vertex. Each additional order gives one more angular moment
of the same local contrast. We now prove Theorem~\ref{thm:necessary}
from Subsection~\ref{sec:obstructions}.

\begin{proof}[Proof of Theorem~\ref{thm:necessary}]
Write $H=\sigma(q-1)$, so that $0<c\le H\le C$ almost everywhere in
$D\cap B_{r_{\rm loc}}(O)$. Translate the vertex to zero, take angles
relative to the bisector,
and remove constant incident phases. Write $X=x_1+\mathrm{i}x_2=re^{\mathrm{i}\theta}$
and $I=(-\omega/2,\omega/2)$. Conjugation supplies $2m$ distinct
directions, represented by $\xi_\nu\in\C$, $|\xi_\nu|=1$,
$1\le\nu\le 2m$. Fix $0\le j\le m$. Choose $c_\nu$ so that
\[
 \sum_\nu c_\nu \xi_\nu^{-j}=1,\qquad
 \sum_\nu c_\nu \xi_\nu^a=0\quad(-j<a<j,\ a\in\mathbb Z).
\]
For $j>0$, multiplying column $\nu$ by $\xi_\nu^j$ gives
a Vandermonde matrix with $2j\le 2m$ rows. For $j=0$ there
is just one row. With $\alpha_j=\sum_\nu c_\nu\xi_\nu^j$
for $j>0$, Taylor expansion gives
\[
 \widetilde v_j:=\sum_\nu c_\nu e^{\mathrm{i}k(X/\xi_\nu+\bar X\xi_\nu)/2}
 =\begin{cases}
 1+O(r), & j=0,\\
 \dfrac{(\mathrm{i}k/2)^j}{j!}(X^j+\alpha_j\bar X^j)+O(r^{j+1}),&j>0 .
 \end{cases}
\]
Indeed $X^a\bar X^b$ carries the factor $\xi_\nu^{b-a}$.

Let $\widetilde w_j$ be the corresponding total field minus $\widetilde v_j$. Then
\[
 (\Delta+k^2q)\widetilde w_j=-k^2(q-1)\widetilde v_j=O(r^j)\mathbf1_D,\qquad
 \supp \widetilde w_j\subseteq\bar D .
\]
The polygon is Lipschitz at zero and $k^2q$ is bounded and real.
After a fixed dilation, \cite[Lemma~2.2]{SS25} applied to the real
and imaginary parts of $\widetilde w_j\in H^1_{\rm loc}$ gives
\begin{equation}\label{eq:vertexgrowth}
             |\widetilde w_j(x)|+r|\nabla \widetilde w_j(x)|=O(r^{j+2}).
\end{equation}

Decrease $r_{\rm loc}$ so that $D$ agrees with the sector there.
For $0<\rho<r_{\rm loc}/4$, take a smooth radial cutoff
$\eta_\rho$ supported in $\rho<r<r_{\rm loc}$, equal to one
for $2\rho<r<r_{\rm loc}/2$, with
$|\partial_r^a\eta_\rho|\le C_a r^{-a}$ for $a=0,1,2$.
The function $\phi_j=\bar X^{-j-2}$ is harmonic away from zero.
By \eqref{eq:vertexgrowth},
\begin{equation}\label{eq:cutoffmom}
\begin{aligned}
 -k^2\int (q-1)\widetilde v_j\eta_\rho\phi_j\,dx
 &=\int \widetilde w_j\Delta(\eta_\rho\phi_j)\,dx
      + k^2\int q \widetilde w_j\eta_\rho\phi_j\,dx
 =O(1) \qquad(\rho\downarrow0).
\end{aligned}
\end{equation}
On each cutoff annulus in \eqref{eq:cutoffmom},
$\widetilde w_j\Delta(\eta_\rho\phi_j)=O(r^{j+2}r^{-j-4})=O(r^{-2})$,
while $q \widetilde w_j\eta_\rho\phi_j=O(1)$.
The Taylor remainder contributes $O(\int_0^{r_{\rm loc}}\,dr)$.
Replacing $\eta_\rho$ by the indicator of the full annulus in
the leading term changes the integral by $O(1)$ since each omitted
interval has bounded logarithmic length. Thus the moments
\[
 \mathcal M_b(\rho)=\int_\rho^{r_{\rm loc}}\int_I
        H(r,\theta)e^{2\mathrm{i}b\theta}\,d\theta\,\frac{dr}{r}
\]
satisfy
\[
 \mathcal M_1=O(1),\qquad
 \mathcal M_{j+1}+\alpha_j\mathcal M_1=O(1)\quad(1\le j\le m).
\]
Along a common subsequence, the logarithmic averages converge
weak star in $L^\infty(I)$,
\begin{equation}\label{eq:logangles}
\begin{gathered}
 \frac{1}{\log(r_{\rm loc}/\rho)}
 \int_\rho^{r_{\rm loc}}H(r,\cdot)\,\frac{dr}{r}
 \ \overset{*}{\rightharpoonup}\ H_*,\qquad
 c\le H_*\le C,\\
 \int_I H_* e^{2\mathrm{i}b\theta}\,d\theta=0\quad(1\le b\le m+1).
\end{gathered}
\end{equation}

For use below, suppose the moments in \eqref{eq:logangles}
vanish through any integer $s\ge1$. The support bound for a positive
measure with these vanishing moments is given in
\cite[Lemma~2.1]{TZ26}. We use a zero-mean cosine polynomial
at the extremal length studied in \cite{GS00}, since its primitive
will also give \eqref{eq:criticaltest}. With $\omega_s$ as in
Section~\ref{sec:intro}, set
\begin{equation}\label{eq:angletest}
 T_s(t)=(\cos t-\cos\omega_s)
 \prod_{a=1}^{s-1}
 \left[1-\cos\left(t+\omega_s-\frac{2\pi a}{s+1}\right)\right].
\end{equation}
The degree of $T_s$ is at most $s$. Its constant coefficient is
the average over the $s+1$ points $-\omega_s+2\pi a/(s+1)$,
$0\le a\le s$, where $T_s$ vanishes. Since $T_s>0$ almost
everywhere on $(-\omega_s,\omega_s)$, reality of $H_*$ gives
\[
 \omega\le\omega_s
 \quad\Longrightarrow\quad
 0=\int_I H_*(\theta)T_s(2\theta)\,d\theta>0 .
\]
Taking $s=m+1$ yields the strict angle bound. If all vertices
satisfy the hypothesis, their mean angle gives
$\pi-2\pi/\ell>(m+1)\pi/(m+2)$.
\end{proof}

\subsection{Minimum angular energy under the moment conditions}
\label{sec:angularmin}
We first solve the variational problem in \eqref{eq:angularmin}.
Write $T=\omega/2$. The derivative of the minimizer has a
prescribed number of sign changes. This determines whether the
next moment can vanish and gives the regularity at the rays
needed in Theorem~\ref{thm:attain}.

\begin{lemma}\label{lem:angularmin}
Let $s\ge1$ be an integer. The class $\mathcal C_s(\omega)$ is
nonempty precisely for $\omega>\omega_s$. In that range it has a
unique energy minimizer $f_s$. The function $f_s$ is even,
belongs to $C^{1,1}(\bar I)$, is analytic near $\pm T$ with
$f_s(\pm T)>1$, and fails to be $C^2(I)$. Moreover
\begin{equation}\label{eq:nextmoment}
 M_{s+1}(f_s)\ne0,\qquad
 0<\Gamma_s(\omega)<\Gamma_{s+1}(\omega)\quad
 \text{if }\omega>\omega_{s+1},
\end{equation}
where the nonvanishing holds throughout $\omega>\omega_s$.
There exist a real polynomial in cosines
$P_s(\theta)=\sum_{b=1}^s\lambda_b\cos(2b\theta)$ and a
nonnegative $\mu_s\in L^\infty(I)$, supported on $\{f_s=1\}$,
such that
\begin{equation}\label{eq:stationarity}
 f_s''=P_s-\mu_s,\qquad f_s'(\pm T)=0,\qquad
 \int_I\mu_s\,d\theta=\Gamma_s(\omega).
\end{equation}
For every real $g\in H^1(I)$ one has
\begin{equation}\label{eq:defect}
 \int_I |g'|^2
 =\Gamma_s(\omega)+\int_I|g'-f_s'|^2
    +2\int_I(g-1)\mu_s-2\int_I gP_s .
\end{equation}
\end{lemma}
\begin{proof}
The test \eqref{eq:angletest} excludes $\omega\le\omega_s$.
For $\omega>\omega_s$ place identical smooth nonnegative cutoff functions
with small disjoint supports about the points
$-\omega_s/2+j\pi/(s+1)$, $0\le j\le s$. The geometric sum gives
zero moments through $s$ for their sum. On any open interval
where this sum is positive, the $2s$ sine and cosine moments on
compactly supported real smooth tests are onto by linear
independence. Add a small positive constant, cancel its moments
by a perturbation of the same order supported there and rescale
to obtain a member of $\mathcal C_s(\omega)$.

The first moment fixes the additive constant. Indeed, writing
$\bar g=\omega^{-1}\int_I g$, we have
\[
 |\bar g|\sin\omega
 =\left|\int_I(g-\bar g)\cos(2\theta)\,d\theta\right|
 \le \omega^{3/2}\|g'\|_2\qquad (g\in\mathcal C_s(\omega)).
\]
Thus a minimizing sequence is bounded in $H^1(I)$. Weak
compactness and uniform convergence along a subsequence give a
minimizer $f=f_s$. Strict convexity in the derivative and the first
moment give uniqueness, hence evenness. A constant cannot be
admissible, so $\Gamma_s(\omega)>0$.

For the multiplier equation, collect the real sine and cosine
integrals in a vector $\mathcal J(g)$. Fix a right inverse $\mathcal R$
with smooth range compactly supported in $\{f>1\}$ as above.
If $v\ge0$ belongs to $H^1(I)$, then $f+t(v-\mathcal R\mathcal J(v))$
is admissible for small $t>0$. The first variation, averaged
under reflection, yields
\[
 \mathcal D(v):=\int_I(f'v'+P_s v)\ge0 .
\]
Indeed the linear form $-\int_I f'(\mathcal R\mathcal J(v))'$ is a
combination of the moments and reflection removes the sine
terms. For $v=f-1$ both signs of the variation are allowed, so
$\mathcal D(f-1)=0$.

We give the one-dimensional obstacle estimate, including the
endpoint conditions, in the form needed here. For the general
Lewy--Stampacchia inequality see \cite[Theorem~2.4]{GM15}.
With $u=f-1$, $v\ge0$ and $w=(v-u/\epsilon)_+$, where
$x_+=\max(x,0)$ and $\epsilon>0$, we have
$0\le v-w\le u/\epsilon$. Consequently
\[
 0\le\mathcal D(v)=\mathcal D(w)
 \le\int_{\{u<\epsilon v\}} f'v'+\int_I P_sw
 \longrightarrow \int_{\{u=0\}}P_s v .
\]
Here $f'=0$ almost everywhere on the contact set and dominated
convergence applies. The bound
$|\mathcal D(v)|\le\mathcal D(|v|)\le\|P_s\|_\infty\|v\|_1$
extends $\mathcal D$ to $L^1(I)$, with density $\mu_s$
supported on $\{u=0\}$.
Thus $f''=P_s-\mu_s$ in distributions,
so $f\in C^{1,1}(\bar I)$. Allowing arbitrary endpoint values of
$v$ gives the Neumann conditions. Since
$\mathcal D(1)=\mathcal D(f)=\int_I |f'|^2$, this proves
\eqref{eq:stationarity}. Expanding the square gives
\eqref{eq:defect}.

To count sign changes, consider the components of
$\{f'\ne0\}$ in $(0,T)$. On each, $f>1$ and $f''=P_s$.
Both endpoint values of $f'$ are zero, including at $0$ by
evenness. Each component therefore contains a zero of $P_s$.
As a nonzero polynomial of degree at most $s$ in $\cos(2\theta)$,
$P_s$ has at most $s$ such zeros. On the other hand, integration
by parts in the cosine moments gives
\[
 \int_0^T f'\sin(2b\theta)\,d\theta=f(T)\sin(b\omega)
 \qquad (1\le b\le s).
\]
Since $\sin(bx)/\sin x$ is a polynomial of degree $b-1$ in
$\cos x$, we obtain for every polynomial $Q$ of degree at most $s-1$
\begin{equation}\label{eq:switch}
 \int_0^T f'\sin(2\theta)\,Q(\cos(2\theta))\,d\theta
 = f(T)\sin\omega\,Q(\cos\omega).
\end{equation}
If there were at most $s-2$ sign changes, choose a polynomial
$P_0$ with one simple root in the variable $\cos(2\theta)$
between successive components of opposite signs, and no other
roots. Choose its sign to agree with $f'$ wherever $f'\ne0$.
Then $Q(x)=(x-\cos\omega)P_0(x)$ gives a positive left side
and zero right side in \eqref{eq:switch}. Thus there are exactly
$s$ components, alternating in sign. Taking $Q=P_0$ for these
$s-1$ changes shows $P_0(\cos\omega)>0$. The last component
is increasing for $f$, so $f(T)>1$ and $f$ is analytic near $T$.
The same holds at $-T$.

The $s$ zeros of $P_s$ already found exhaust its possible
zeros in $(0,T)$. The contact set has positive measure by
\eqref{eq:stationarity}. Since the complement of the derivative
components is a finite union of closed intervals and points,
there is an interval of contact adjacent to a free component.
At an interior junction $P_s\ne0$, so $f''$ jumps. Finally if
$M_{s+1}(f)=0$, identity \eqref{eq:switch} holds also in degree
$s$, and the test $(x-\cos\omega)P_0(x)$ again contradicts it.
Uniqueness and inclusion of the classes give \eqref{eq:nextmoment}.
\end{proof}

\subsection{The one-moment and two-moment constants}
For $s=1$ the active constraint removes a central interval
from the energy integral. For $s=2$ the contact set on the
positive half interval moves into its interior. Both constants
can be computed by quadrature.

\begin{proposition}\label{prop:constants}
For $\pi/2<\omega<\pi$ put
$F_\omega(\theta)=\tfrac12\sin(2\theta)-\theta\sin\omega/\omega$.
Then
\begin{equation}\label{eq:gammaone}
 \gamma_\omega:=\frac{\sin^2\omega}{\int_I F_\omega^2}
 <\Gamma_1(\omega)
 =\frac{8\sin^2\omega}{(2\omega-\pi)(1+2\sin^2\omega)+3\sin(2\omega)} .
\end{equation}
For $2\pi/3<\omega<\pi$ put $d=\cos\omega$ and
$\kappa_0=\cos(2\omega)/d$. For $\kappa_0<\kappa<1$ define
\[
 A(x)=\sin x(\kappa-\cos x),\qquad
 a=\arccos\kappa,\qquad A(b)=A(\omega),\quad a<b<\omega .
\]
There is a unique such $b$. Define $\Phi\in C^1([0,\omega])$ by
\[
 \Phi=0\ \text{on }[a,b],\qquad
 \Phi'(x)=
 \begin{cases}
 A(x)&0<x<a,\\
 A(x)-A(\omega)&b<x<\omega.
 \end{cases}
\]
Choose the unique $\kappa$ satisfying
\begin{equation}\label{eq:scalarroot}
 \int_0^\omega \Phi'(x)\sin x\,(\cos x-d)\,dx=0 .
\end{equation}
With $G=\int_0^\omega|\Phi'|^2\,dx$ and $\alpha=A(\omega)$,
\begin{equation}\label{eq:gammatwo}
 f_2(\theta)=1+\frac{\alpha}{G}\Phi(2|\theta|),\qquad
 \Gamma_2(\omega)=\frac{4\alpha^2}{G}.
\end{equation}
\end{proposition}
\begin{proof}
By the expansion in \eqref{eq:defect}, any admissible function
satisfying the multiplier conditions in \eqref{eq:stationarity}
with a nonnegative reaction on its contact set minimizes the
energy. For one moment take the even primitive $V$ with $V(0)=0$
and $V'(\theta)=(\sin(2\theta)-\sin\omega)_+/2$ on $[0,T]$.
On $\{V>0\}$ we have $V''=\cos(2\theta)$, and on $\{V=0\}$
the cosine is positive. Integration by parts gives
\[
 E_1:=\int_I |V'|^2=-\int_I V\cos(2\theta)
 =\tfrac12\int_{(\pi-\omega)/2}^T(\sin(2\theta)-\sin\omega)^2\,d\theta .
\]
Hence $f_1=1+V\sin\omega/E_1$ has zero first moment and is the
minimizer. Evaluating $E_1$ gives the formula in
\eqref{eq:gammaone}. Its strict inequality follows from
\[
 \int_I F_\omega V'=E_1+\frac{\sin\omega}{\omega}\int_I V>E_1
\]
and Cauchy--Schwarz.
The smaller coefficient $\gamma_\omega$ is sharp if $f\ge1$
is replaced by $\bar f\ge1$ with only the first moment imposed.
In fact $\int_I f' F_\omega=\bar f\sin\omega$, and the even
primitive with mean one and derivative
$F_\omega\sin\omega/\int_I F_\omega^2$ has zero first moment.
It falls below one on a set of positive measure.

For two moments, $d< -1/2$ gives $d<\kappa_0<1$. We have
\[
 A'(x)=\kappa\cos x-\cos(2x)=1+\kappa\cos x-2\cos^2x,\qquad
 A'(a)>0,\quad A'(\omega)=d(\kappa-\kappa_0)<0 .
\]
Thus $A$ has a single maximum on $[a,\omega]$ and increases
up to that point. Since $A(a)=0<A(\omega)$, this proves
existence and uniqueness of $b$. Moreover $b>\pi-\omega$ since
$A(\pi-\omega)<A(\omega)$. In \eqref{eq:scalarroot} the
moving endpoints contribute zero on differentiation. The
derivatives of $\Phi'$ with respect to $\kappa$ on $(0,a)$ and
$(b,\omega)$ are $\sin x$ and $\sin x-\sin\omega$, respectively,
both positive. Thus the integral is strictly increasing.
As $\kappa\downarrow\kappa_0$ we have $b\uparrow\omega$ and the
limit is negative. As $\kappa\uparrow1$ we have $a\downarrow0$
and a positive limit. This proves the root assertion.

At this root two integrations by parts, using $\Phi=0$ on $[a,b]$,
give
\[
 \int_0^\omega \Phi\cos(2x)\,dx=d\int_0^\omega \Phi\cos x\,dx,\qquad
 G=-(\kappa-d)\int_0^\omega \Phi\cos x\,dx .
\]
Indeed $\sin x(\cos x-d)$ vanishes at both ends. Thus
\eqref{eq:gammatwo} gives zero moments of both orders, and
$\Phi\ge0$ by the signs of $\Phi'$.
On the free intervals $\Phi''=A'$,
and $A'>0$ on $[a,b]$. The Neumann conditions at $0,\omega$
and \eqref{eq:stationarity} with
$P_2(\theta)=4\alpha A'(2|\theta|)/G$ prove minimality.
The change of variables $x=2|\theta|$ gives the factor four in
the energy.
\end{proof}

\subsection{Interior energy and mean oscillation at a vertex}
\label{sec:endpoint}
The estimates preceding \eqref{eq:logangles} control the errors
in all $m+1$ moments. In the setting of Theorem~\ref{thm:threshold},
write $Q(r,\theta)=q(O+r e_O(\theta))$ and $s=m+1$.
Choose $r_{\rm loc}$ small enough that $D_{r_{\rm loc}}$ is
a sector. The argument through \eqref{eq:cutoffmom} uses
boundedness of $q$ and exterior matching, independently of the
sign of $q-1$. Apply the ensuing moment estimates with $q-1$
in place of $H$, at the two lower radii $t$ and $\rho$. Subtraction
gives a constant $B_O$ independent of both radii with
\begin{equation}\label{eq:rawmoment}
 \left|\int_t^\rho\int_I(Q-1)e^{2\mathrm{i}b\theta}\,d\theta\,\frac{dr}{r}\right|
 \le B_O\qquad (1\le b\le s,\quad 0<t<\rho<r_{\rm loc}/4).
\end{equation}
We write $J_q(t,\rho)$ for the real part of the integral at $b=1$.

\begin{proof}[Proof of Theorem~\ref{thm:threshold}]
Decrease $r_{\rm loc}$ to ensure $|q-1|\ge c$ in $D_{r_{\rm loc}}$
almost everywhere. Set $\rho_O=r_{\rm loc}/4$ and take
$0<t<\rho<\rho_O$. Put
\[
 b_\rho=\operatorname*{ess\,sup}_{D_\rho}|q-1|,\qquad
 d_\rho=\operatorname*{ess\,osc}_{D_\rho}q,\qquad L=\log(\rho/t).
\]
If $q-1$ has both signs on sets of positive measure in $D_\rho$,
then $d_\rho\ge b_\rho+c$. Otherwise choose
$\sigma\in\{-1,1\}$ with $H=\sigma(Q-1)\ge c$. Since
$0\le b_\rho-H\le d_\rho$ and the positive part of $\cos(2\theta)$
has integral at most one on $I$,
\[
 B_O\ge \sigma J_q(t,\rho)
 \ge (b_\rho\sin\omega-d_\rho)L .
\]
Letting $t\downarrow0$ proves the oscillation bound in
\eqref{eq:oscillation}.

To prove \eqref{eq:energylower} it suffices to treat a fixed
$A_{t,\rho}$ with finite energy. Take a smooth $\chi$ equal to
$-1$ on $(-\infty,-c]$ and to $1$ on $[c,\infty)$. Then
\[
 \chi(q-1)\in H^1(A_{t,\rho}),\qquad
 \nabla[\chi(q-1)]=\chi'(q-1)\nabla q=0\quad\text{a.e.}
\]
Connectedness gives a constant sign $\sigma=\chi(q-1)$ on this
annular sector. If $\omega\le\omega_s$, then by
\eqref{eq:angletest} and \eqref{eq:rawmoment},
\[
 cL\int_I T_s(2\theta)\,d\theta
 \le \int_t^\rho\int_I \sigma(Q-1)T_s(2\theta)\,d\theta\,\frac{dr}{r}
 \le C .
\]
The integral on the left is positive. Thus finite energy requires
a bounded $L$ in this case.

Suppose $\omega>\omega_s$ and set
$g(y,\theta)=\sigma(Q(\rho e^{-y},\theta)-1)/c$ for $0<y<L$.
The coordinate map is bi-Lipschitz for fixed $t,\rho$, so $g\ge1$
and almost every angular slice belongs to $H^1(I)$. In these
coordinates the Dirichlet integral is
\[
 c^{-2}\mathcal E_q(t,\rho)
 =\int_0^L\int_I(|\partial_{y} g|^2+|\partial_\theta g|^2)\,d\theta\,dy .
\]
By \eqref{eq:rawmoment},
$\left|\int_0^L\int_I gP_s\,d\theta\,dy\right|
\le c^{-1} B_O\sum_{b=1}^s|\lambda_b|$. Applying \eqref{eq:defect}
to the slices gives
\begin{equation}\label{eq:stability}
 \begin{aligned}
 c^{-2}\mathcal E_q(t,\rho)-\Gamma_s(\omega)L
 &=\int_0^L\int_I\big(|\partial_{y} g|^2+
 |\partial_\theta g-f_s'|^2\big)\,d\theta\,dy\\
 &\quad+2\int_0^L\int_I(g-1)\mu_s\,d\theta\,dy+O(1).
 \end{aligned}
\end{equation}
All displayed integrals on the right are nonnegative and the
error is uniform in $t,\rho$. This proves \eqref{eq:energylower}.
Both angle cases exclude $H^1(D_\rho)$ by letting $t\downarrow0$.

For the polygons $D$ and coefficients $q$ constructed in
Theorem~\ref{thm:main}, take $O=z+(\delta/k)x_v$ in
\eqref{eq:physical}, where $x_v$ is the corresponding vertex of the
normalized polygon $D_{\rm norm}$. The core lies away from $x_v$ and the
final correction $V$ is supported in
$\bar\Omega\subset\overline{D_{\rm norm}'}$, which has positive
distance from $x_v$ by truncation. In a sufficiently small sector,
Lemma~\ref{lem:outside} and $\delta|y-x_v|=kr$ give
\[
 \epsilon_v=\frac{c_v\lambda}{\delta^2}>0,\qquad
 Q(r,\theta)-1=\epsilon_v h(\epsilon_v)(kr,\theta),\qquad
 a_O(\theta)=\epsilon_v h(\epsilon_v)(0,\theta)>0 .
\]
At the vertex $O$ the normalized incident field equals one and the
correction $W$ is $O(r^2)$. Thus $E_0=0$ in \eqref{eq:row}
gives $M_1(a_O)=0$.

The base series and the perturbation of $h$ in
Theorem~\ref{thm:wedge} and Subsection~\ref{sec:sides} contain
only even radial powers. The smooth leading term and
\eqref{eq:wedgenorm} with $j=3$ give a polar $C^3$ bound up to
$r=0$. Hence $\partial_r Q(0,\theta)=\partial_r\partial_\theta Q(0,\theta)=0$,
and Taylor's formula for $Q$ and $\partial_\theta Q$ gives, uniformly on $I$,
\[
 Q=1+a_O+O(r^2),\qquad
 \partial_r Q=O(r),\qquad \partial_\theta Q=a_O'+O(r^2).
\]
This proves \eqref{eq:firstmoment}. Since $M_1(a)>0$ for any
constant $a>0$, we have $\beta_O=\int_I|a_O'|^2\,d\theta>0$.
For fixed construction parameters,
\[
 \begin{aligned}
 \mathcal E_q(t,\rho)
 &=\int_t^\rho\int_I\left(r|\partial_r Q|^2+
                     r^{-1}|\partial_\theta Q|^2\right)d\theta\,dr\\
 &=\int_t^\rho\left(\frac{\beta_O}{r}+O(r)\right)\,dr
 =\beta_O\log(\rho/t)+O(\rho^2).
 \end{aligned}
\]
The vertex $O$ lies on $\partial D_\rho$, so the classical interior
derivatives are weak derivatives on $D_\rho$. For some $M_O>0$,
\[
 |\nabla q|\le M_O/r,\qquad
 \int_{D_\rho}|\nabla q|^p\,dx
 \le\frac{\omega M_O^p}{2-p}\rho^{2-p}\qquad(1\le p<2).
\]
For $2\le p\le\infty$, the inclusion
$W^{1,p}(D_\rho)\subset H^1(D_\rho)$ and \eqref{eq:oscillation}
complete the proof of \eqref{eq:energyprofile}.
\end{proof}

For the smooth angular leading terms just constructed let
$c_*=\min_{\bar I}a_O>0$. Inserting \eqref{eq:firstmoment} into
\eqref{eq:rawmoment} and dividing by $L$ gives
$M_b(a_O)=0$ for $1\le b\le m+1$ as $t\downarrow0$.
Thus $a_O/c_*\in\mathcal C_{m+1}(\omega)$. Since the minimizer
fails to be $C^2$, uniqueness gives
\begin{equation}\label{eq:smoothgap}
 \beta_O>c_*^2\,\Gamma_{m+1}(\omega).
\end{equation}
This is a strict inequality for each such angular function.

For comparison, the weighted estimate in
\cite[Proposition~2.6, Lemma~5.1 and proof of Proposition~5.2]{BP25}
gives a logarithmic lower bound with an implicit constant by
the following localization. Under the hypotheses of
Theorem~\ref{thm:threshold} take $0<4t<\rho$ with $\rho$ small
and $\mathcal E_q(t,\rho)<\infty$. Set $w=u-v$ and $r=|x-O|$.
Since $|u(O)|=1$ and $w(O)=0$, continuity and the gap imply
\[
 \Delta w=-k^2\big((q-1)u+w\big),\qquad
 |\Delta w|\ge k^2c/2\quad\text{a.e. in }D_\rho .
\]
On $A_{t,\rho}$ we have
$\|\nabla\Delta w\|_2\le C(1+\mathcal E_q(t,\rho)^{1/2})$
by the product rule, since $q,u$ are bounded and $u,w$ have
locally square integrable gradients. On full disks, the interior
estimate for the Laplacian and \eqref{eq:vertexgrowth} give
\[
 \|\nabla^2 w\|_{L^2(B_{2\varrho}(O))}
 \le C\big(\varrho^{-2}\|w\|_{L^2(B_{4\varrho}(O))}
          +\|\Delta w\|_{L^2(B_{4\varrho}(O))}\big)\le C\varrho
 \qquad(0<\varrho\le\rho).
\]
Fix a subdomain $G$ of $D$ agreeing with $D$ near $O$ and
smooth elsewhere, and restrict $\rho$ to the region of agreement.
Take a smooth radial cutoff $\zeta$ supported
in $t<r<\rho$, equal to one on $2t<r<\rho/2$, with
$|\nabla^i\zeta|\le C r^{-i}$ for $i=1,2$. For $j=1,2$,
$W_j^\zeta=\zeta\partial_j w$ belongs to $H^1_0(G)$ since
$w\in H^2_{\rm loc}(\R^2)$ vanishes outside $\bar D$.
On each transition annulus $\varrho<r<2\varrho$, $\varrho=t,\rho/2$,
the preceding estimate and $|\nabla w|=O(\varrho)$ give
\[
 \|\Delta W_j^\zeta-\zeta\partial_j\Delta w\|_{L^2(A_{\varrho,2\varrho})}
 \le C\left(\varrho^{-1}\|\nabla^2w\|_{L^2(B_{2\varrho}(O))}
        +\varrho^{-2}\|\nabla w\|_{L^2(B_{2\varrho}(O))}\right)\le C .
\]
The weight parameter zero is admissible since $1<\pi/\omega$.
Applying the weighted Dirichlet estimate to real and imaginary
parts yields
\[
 \begin{aligned}
 \frac{k^4 c^2\omega}{4}\log\frac{\rho}{4t}
 &\le \int_{A_{2t,\rho/2}}\!\frac{|\Delta w|^2}{r^2}\,dx
 \le 2\sum_{j=1}^2\|r^{-1}\nabla W_j^\zeta\|_{L^2(G)}^2\\
 &\le C\sum_{j=1}^2\|\Delta W_j^\zeta\|_{L^2(G)}^2
 \le C(1+\mathcal E_q(t,\rho)),
 \end{aligned}
\]
where $C$ is independent of both radii.

We conclude this subsection with the proof of
Theorem~\ref{thm:oscillation}, detecting variation on annular sectors
$E_n=A_{\tau r_n,r_n}$ of fixed radius ratio.

\begin{proof}[Proof of Theorem~\ref{thm:oscillation}]
To prove part~\textup{(i)}, assume the mean oscillations tend to zero. Take any subsequence
along which $m_n\to a$, possible since $q$ is bounded. In the
annulus $U=\{x:\tau<|x|<1\}$ let $S$ be the sector with angular
interval $I$. For large $n$ we have $E_n=O+r_n S$. Normalize
$v(O)=1$ by a constant phase and set
\[
 q_n(x)=q(O+r_n x),\quad u_n(x)=u(O+r_n x),\quad
 W_n(x)=r_n^{-2}(u-v)(O+r_n x).
\]
By \eqref{eq:medium}, the mean oscillation hypothesis and
continuity of $u$ at $O$,
\[
 \|q_n-1-(a-1)\mathbf1_S\|_{L^1(U)}
 \le |S|\big(\langle |q-m_n|\rangle_{E_n}+|m_n-a|\big)\to0,
 \qquad u_n\to1\ \text{uniformly on }U .
\]
Equation~\eqref{eq:vertexgrowth} for $j=0$ bounds $W_n$ in
$L^\infty(U)$. Extract a weak-star limit $W$. In distributions on
the full annulus,
\[
 \Delta W_n=-k^2\big((q_n-1)u_n+r_n^2 W_n\big)
 \quad\Longrightarrow\quad
 \Delta W=b\mathbf1_S,\qquad b=-k^2(a-1),
\]
and $W=0$ on $U\setminus\bar S$.

We use the constant forcing argument of \cite[Lemma~3.9]{SS25}
locally along the two rays. For either inward unit normal $\nu$
take a disk in $U$ centered on the corresponding ray, so small
that $S$ agrees there with $\{\nu\cdot x>0\}$. On the disk,
\[
 P_\nu(x)=\tfrac b2\max(\nu\cdot x,0)^2,\qquad
 \Delta P_\nu=b\mathbf1_{\{\nu\cdot x>0\}},\qquad
 \Delta(W-P_\nu)=0 .
\]
The difference vanishes in the exterior half of the disk and
hence throughout the disk. By harmonic continuation in the
connected sector $S$, both inward normals $\nu_1,\nu_2$ give
\[
 W(x)=\tfrac b2(\nu_1\cdot x)^2=\tfrac b2(\nu_2\cdot x)^2
 \quad (x\in S).
\]
Since $\nu_1\ne\pm\nu_2$, the two quadratic forms force $b=0$.
Thus every cluster point of $m_n$ equals one and
\[
 \langle |q-1|\rangle_{E_n}
 \le\langle |q-m_n|\rangle_{E_n}+|m_n-1|\to0 .
\]
This proves \eqref{eq:meanosc}. For part~\textup{(ii)}, if $q$
converges in $L^1$-mean to $q_O\ne1$ along $E_n$ (or over full sectors
$D_\rho$ in \eqref{eq:L1corner} with $\tau=0$ and any $r_n\downarrow0$),
then $\langle|q-m_n|\rangle_{E_n}\le 2\langle|q-q_O|\rangle_{E_n}\to0$
while $\langle|q-1|\rangle_{E_n}\ge|q_O-1|-\langle|q-q_O|\rangle_{E_n}\to|q_O-1|>0$,
so \eqref{eq:meanosc} excludes transparency to every incident plane wave.
Finally, if $|q-1|\ge c>0$ almost everywhere in $D_{r_{\rm loc}}$ and
$q$ is transparent to some plane wave, a subsequence with
$\langle|q-m_n|\rangle_{E_n}\to0$ would contradict
$\langle|q-1|\rangle_{E_n}\ge c$ for all large $n$ by \eqref{eq:meanosc}.
\end{proof}

\subsection{Attainment for one incident direction}
\label{sec:attain}
The strict inequality \eqref{eq:smoothgap} comes from the smoothness
of the leading angular coefficient $a_O$ in \eqref{eq:firstmoment}. For
one wave, the matching equations \eqref{eq:directions} let us keep the
normalized minimizer $\tilde f_2=f_2/f_2(T)$ (from
Lemma~\ref{lem:angularmin}) at each vertex. A higher radial term
$\delta^2 r^6\phi(\theta)$ preserves the gap $q-1\ge c_O$ on a
neighborhood of that vertex.

\begin{proof}[Proof of Theorem~\ref{thm:attain}]
Normalize $D$ by an affine map $\tilde x=(k/\delta)(x-z)$ to a
circumscribed polygon $D_{\rm norm}$ with incircle $B_5$, and
set $m=1$, $n=2$.
The inward bisector at each vertex passes through zero. Work
first in the local frame at a single vertex and use $r,\theta$
for the normalized polar coordinates. With $T=\omega/2$ put
\[
 \tilde f_2=f_2/f_2(T),\qquad h_{\min}=\min_{\bar I}\tilde f_2=1/f_2(T)>0,\qquad
 K=\{\theta:\tilde f_2(\theta)=h_{\min}\}\Subset I .
\]
By Lemma~\ref{lem:angularmin}, $\tilde f_2$ is even, belongs to
$C^{1,1}(\bar I)$ and is analytic near the rays, with
$\tilde f_2(\pm T)=1$. We have $M_1(\tilde f_2)=M_2(\tilde f_2)=0$.

The primitive $W_2[\tilde f_2]$ in \eqref{eq:primitive} is still valid.
Differentiation of the two endpoint integrals uses only bounded
continuous $\tilde f_2$ through order four, and
$\Delta^2 W_2[\tilde f_2]=\tilde f_2$ in the sector. Write $d_1$ in the local frame, set $\mathcal P=\{\pm d_1\}$ and
index $p\in\mathcal P$ as in Sections~\ref{sec:angular}--\ref{sec:close}
(distinct from the Sobolev exponent in Subsection~\ref{sec:endpoint}).
For $\phi\in C^\infty_c(I;\R)$ to be chosen, set
\[
 P(\delta)=\Delta^2+4\delta^2(d_1\cdot\nabla)^2,\qquad
 \Psi_\delta=W_2[\tilde f_2]+\delta^2 r^6\phi(\theta).
\]
Choose $G\in C^\infty_c(I;\R)$ with $M_2(G)=M_3(G)=0$ so that
\[
 B_{\rm ang}(\theta):=4r^{-2}(d_1\cdot\nabla)^2 W_2[\tilde f_2]+G(\theta)\ge2
 \quad\text{on a neighborhood of }K .
\]
The first term is bounded and independent of $r$. Take a large
positive cutoff on $K$ and correct the four real moments on an
open interval disjoint from this neighborhood, using independence
of the corresponding sines and cosines. The compactly supported
solution of
\[
 (\partial_\theta^2+16)(\partial_\theta^2+36)\phi=G
\]
is obtained by the convolution formula in Subsection~\ref{sec:sides}
with $t=1$, $n=2$.
Consequently $\Psi_\delta(x)=\delta^{-4}\Psi_1(\delta x)$, and
\begin{equation}\label{eq:exactbase}
 h_*:=P(1)\Psi_1=\tilde f_2+r^2 B_{\rm ang}+O(r^4),\qquad h_*\in\ker L.
\end{equation}
The kernel assertion follows from \eqref{eq:firstw} by commutation
and zero Cauchy data for $-v^{(p)}P_p(1)\Psi_1$ on both rays.

For $m=1$ there are no negative coordinates in
\eqref{eq:directions}. At the base \eqref{eq:exactbase}, the
Neumann series and implicit function argument of
Theorem~\ref{thm:wedge} use the uniform angular norm in
\eqref{eq:vertexnorms}. They give
$h(\epsilon)=h_*+T_+ \eta$ with $\|\eta\|_{R,+}=O(|\epsilon|)$.
The coefficient $h_0$ of $r^0$ is fixed exactly. Indeed the
equations at $J=0,1$ for the direction $\xi=\xi_{d_1}$ read
\[
 M_1(h_0)=0,\qquad
 \tfrac{\mathrm{i}}{2}\big(\xi^{-1}M_2(h_0)+\xi M_1(h_0)\big)=0 .
\]
These are the two selected moments $x_{0,0},x_{0,1}$ at radial index
$b=0$ (degrees $J=0,1$) in Lemma~\ref{lem:lowinverse}. Both vanish on $h_0-\tilde f_2$, so the
Gram realization of this difference is zero. The derivative
estimates of that lemma give, on a smaller sector,
\[
 h(\epsilon)(r,\cdot)
 =\tilde f_2+r^2\big(B_{\rm ang}+O_{C^1}(|\epsilon|)\big)+O_{C^1}(r^4).
\]
Thus $h(\epsilon)\ge h_{\min}$ near $K$ for small $r,|\epsilon|$.
On the compact complement of the chosen neighborhood, $\tilde f_2-h_{\min}$
has a positive minimum, giving the same bound after shrinking
the sector. The convergent even series gives
$\partial_r h=O(r)$ there and throughout the sector.

We detail the changes needed to extend this local solution
over the normalized polygon $D_{\rm norm}$. At each vertex the distance
$R_v$ to the origin
satisfies $R_v\sin T=5$. Choose the vertex disks with radii
smaller than $R_v\cos T$, as in Lemma~\ref{lem:positive}.
The signs for
$\partial_g^{i}\Delta^j W_2[\tilde f_2]$, $i+j\le2$, follow from the same
integrals with $\tilde f_2\ge h_{\min}$. Here $g=-2x$ is frozen as in that
proof. On a fixed transition annulus about the vertex let $d_{\perp}$
denote inward distance to an adjacent side. Analyticity at
the ray and $\tilde f_2(\pm T)=1$ give
\[
 D^\alpha(W_2[\tilde f_2]-d_{\perp}^4/24)=O(d_{\perp}^{5-|\alpha|})\qquad (|\alpha|\le4).
\]
Indeed, in \eqref{eq:primitive} the difference $\tilde f_2-1$ gives
one extra power of the angular distance to the ray. The same
bounds hold after multiplying the difference by a fixed radial
cutoff. In a thin side strip $\partial_g d_{\perp}$ is bounded below by
a positive constant and
\[
 \partial_g^{i}\Delta^j(d_{\perp}^4/24)
 =(\partial_g d_{\perp})^{i} d_{\perp}^{4-2j-i}/(4-2j-i)!\qquad(i+j\le2).
\]
The extra power of $d_{\perp}$ preserves all collar signs when interpolating
to $d_{\perp}^4/24$. Keep the positive interior interpolation and the
radial part on $B_3$. The Gaussian multiplication, freezing and
addition of $\Psi_\delta-W_2[\tilde f_2]$ require derivatives only through
order four. The addition is $O(\delta^2)$ in the norms of derivatives through order
four. Thus the lower bound $S\ge c_{\rm norm}>0$ on
$D_{\rm norm}\setminus B_1$ (as in Lemma~\ref{lem:positive}) holds on
the fixed normalized polygon $D_{\rm norm}$. The resulting primitive belongs to
$W^{4,\infty}$ after zero extension and is smooth near open
sides away from the vertices and on $B_3$.

Second, the field estimates in Lemma~\ref{lem:outside} require
two derivatives for the cutoff interpolation. For
$(W^{(p)}(\epsilon)-W_*^{(p)})/r^2$ the $O(|\epsilon|)$ bound
through two polar derivatives follows from \eqref{eq:retarded},
its first angular derivative and the oscillator equation for the
second. Radial derivatives introduce only polynomial factors in the
series indices on a smaller sector. Near the rays the base is
smooth, so the differentiated oscillator recurrence gives all
higher estimates there.
Choose the normal Taylor corrections
within these smooth strips. The residual vanishes near the
artificial cuts, and away from the boundary the uniform
$O(\lambda^2\delta^{-2})$ bound suffices in \eqref{eq:outerres}.
We retain the estimates in \eqref{eq:layer} in $L^\infty$ for
the potential and through two derivatives for the fields on
$D_{\rm norm}'$.

Finally, for the weight $s=r_0=1$ in Section~\ref{sec:inverse},
Lemma~\ref{lem:products} needs only $B\in L^\infty$ and
$a_p\in W^{2,\infty}$ on the collar, with the corresponding norm
bounds. Indeed, $BZ_p$ is $O(d^3)$, and in \eqref{eq:Tclass}
all terms of $V$ except $\Delta C_{01}$ are $O(d^2)$.
Absorb the collar cutoff into $a_p$ and set $C=C_{01}$. Then
\[
 a_p\Delta C=L_p(a_p C)-2\nabla a_p\cdot\nabla C
             -(\Delta a_p)C-\delta D_p(a_p C).
\]
Since $|D^i C|=O(d^{3-i})$ for $0\le i\le2$, the last three
terms are $O(d^2)$ and $a_p C$ is an admissible field term in
\eqref{eq:Y}. The zero extension argument of
Lemma~\ref{lem:products} applies to this product.
The central matching is unchanged on $B_3$. With
$\lambda=\delta^{\mathfrak J}$, $\mathfrak J>\mathfrak b+2$ and $N>2\mathfrak J+s$ as in
Section~\ref{sec:close}, the preceding bounds give $\|B\|_\infty=O(\lambda)$ on $\Omega$ and
$\|a_p\|_{W^{2,\infty}}=O_N(\lambda)$ on the collar as required
in \eqref{eq:fixed} at $\tau=0$.
All dependence on $\tau$ remains in
the original smooth central matching, so the difference bound
$C_N|\tau-\tilde\tau|$ also holds in these norms. The inverse in \eqref{eq:cost} uses the truncated polygon
$D_{\rm norm}'\supset\bar B_4$ and the same inner circle
$\partial B_{5/4}$. Thus \eqref{eq:residual}
and the contraction estimates in Section~\ref{sec:close} apply.
There are finitely many vertices, so one choice of sufficiently
small $\delta$ works at all of them.

For $D=z+(\delta/k)D_{\rm norm}$, \eqref{eq:physical} gives at each
vertex $O=z+(\delta/k)x_v$ that $\epsilon_v=c_v\lambda/\delta^2$ and
\[
 q(O+r e_O(\theta))-1=\epsilon_v h(\epsilon_v)(kr,\theta)
 \ge c_O:=\epsilon_v h_{\min},\qquad
 a_O=\epsilon_v \tilde f_2=c_O f_2 .
\]
Since $Q(r,\cdot)-1\to c_O f_2$ uniformly and $\min f_2=1$,
we have $\operatorname*{ess\,inf}_{D_\rho}(q-1)=c_O$ for
every sufficiently small $\rho$. The polar derivative estimates give
$\partial_r Q=O(r)$ and $\partial_\theta Q=c_O f_2'+O(r^2)$.
Integration as in \eqref{eq:energyprofile} proves
\eqref{eq:attain} and the Sobolev assertion.

Given $\omega\in(2\pi/3,\pi)$, take seven supporting tangents
to the circle with successive exterior turns $\pi-\omega$
and six copies of $(2\pi-(\pi-\omega))/6$. These positive
turns sum to $2\pi$ and are all less than $\pi/3$. The resulting
circumscribed heptagon has the required openings.
\end{proof}

\subsection{A compatibility condition for several incident directions}
\label{sec:phase}
Equality in \eqref{eq:energylower} forces a subsequence of
rescalings of the contrast $q-1$ to converge to $\sigma c f_{m+1}$. The scattering equations impose an additional
quadratic identity on that limit. Represent each $d_i$ in the
oriented vertex frame by the unit complex number $\xi_i$ and put
\[
 C_m=\frac{(-1)^m}{4m(m+1)}\prod_{i=1}^m\xi_i^{-2},\qquad
 \mathcal D_j(a)=Q_{j,0,2}(a)-Q_{0,0,2}(a)
\]
using \eqref{eq:angularQ}. Reversing any $d_i$ leaves $C_m$
unchanged.

\begin{proposition}\label{prop:phase}
Under the hypotheses of Theorem~\ref{thm:threshold} suppose
$m\ge2$ and $\omega>\omega_{m+1}$. Write $f=f_{m+1}$.
If for some fixed $0<\rho<\rho_O$
\[
 \liminf_{t\downarrow0}
 \frac{\mathcal E_q(t,\rho)}{c^2\log(\rho/t)}
 =\Gamma_{m+1}(\omega),
\]
then $q-1$ has a fixed sign $\sigma$ almost everywhere on
$D_\rho$, and
\begin{equation}\label{eq:phase}
 \mathcal D_j(f)=0\quad(1\le j\le m-2),\qquad
 C_m M_{m+2}(f)+\sigma c \mathcal D_{m-1}(f)=0 .
\end{equation}
In particular $\prod_i\xi_i^{-2}$ must be real. For fixed opening,
directions and vertex frame there is at most one possible signed
gap $\sigma c$ at equality.
\end{proposition}
\begin{proof}
Choose $L=\log(\rho/t)\to\infty$ along a sequence realizing the
liminf. The finite-energy sectors are nested after extraction,
so their signs in the proof of Theorem~\ref{thm:threshold} agree.
With $s=m+1$ and $g$ as in \eqref{eq:stability}, averaging
$g-f$ against $\mu_s/\Gamma_s(\omega)$ gives
\[
 \|g(y,\cdot)-f\|_\infty
 \le \sqrt\omega\,\|\partial_\theta g(y,\cdot)-f'\|_2
 +\Gamma_s(\omega)^{-1}\int_I(g(y,\cdot)-1)\mu_s .
\]
By \eqref{eq:stability} and Cauchy--Schwarz the mean of the left
side on $[0,L]$ tends to zero. For each integer $h\ge1$ take a
member with $L>4h$ and mean below $h^{-3}$. Averaging over
$y_h\in[L/4,3L/4]$ gives a choice with
\[
 \int_{y_h-h}^{y_h+h}\|g(y,\cdot)-f\|_\infty\,dy\le4h^{-2}.
\]
Thus, with $r_h=\rho e^{-y_h}$, $a=\sigma c f$ and $S$ the infinite
sector in the vertex frame,
\begin{equation}\label{eq:strongtangent}
 q(O+r_h x)-1\longrightarrow\mathbf1_S(x)a(\theta)
 \quad\text{in }L^1_{\rm loc}(\R^2).
\end{equation}
Indeed the integral estimate gives convergence on fixed annuli
by change of variables, and boundedness controls the omitted disk.

Translate $O$ to zero, remove the incident phases and rescale
space by $k$ to take $k=1$, replacing $r_h$ by $k r_h$.
Write $X=x_1+\mathrm{i}x_2=r z$, $z=e^{\mathrm{i}\theta}$. Fix $1\le j\le m-1$.
Take a linear combination $v^-$ of the parity projections
$(e^{\mathrm{i}d_i\cdot x}+(-1)^j e^{-\mathrm{i}d_i\cdot x})/2$.
Prescribe the coefficients of the circular modes
$v_{-j},v_{-j+2},\ldots,v_j$ in \eqref{eq:directions} to be
$1,0,\ldots,0$. The system has full row rank since
$\xi_i^{-2}$ are distinct and $j+1\le m$. If $A_j$ denotes
the resulting coefficient of $v_{j+2}$, then
\[
 A_{m-1}
 =\frac{\gamma_{m+1}}{\gamma_{-(m-1)}}(-1)^{m+1}
       \prod_{i=1}^m\xi_i^{-2}=C_m .
\]
Indeed, at these $m$ nodes, the power of degree $m$ equals the
remainder modulo $\prod_i(\zeta-\xi_i^{-2})$ of $\zeta^m$. After the
prescribed cancellations only its constant term remains.
For $v^0=\cos(d_1\cdot x)$, the series preceding
\eqref{eq:directions} now gives, with complex scalars $b_l$,
\[
 v^- -\bar X^j v^0
 = A_j X^{j+2}+\sum_{l=0}^2 b_l X^l\bar X^{j+2-l}+O(r^{j+4}) .
\]

Let $w_j,w_0$ be the corresponding total fields minus $v^-,v^0$.
For $l=j,0$ the estimate \eqref{eq:vertexgrowth} gives
$w_l=O(r^{l+2})$. Test the equations for their Laplacians with
$e^{-\bar X/r_h}$ and $\bar X^j e^{-\bar X/r_h}$, respectively.
Both tests are harmonic and may be cut off beyond $\bar D$.
Subtraction yields
\begin{equation}\label{eq:phasetest}
 0=\int_D e^{-\bar X/r_h}
 \big((q-1)(v^- -\bar X^j v^0)+q(w_j-\bar X^j w_0)\big)\,dx .
\end{equation}
On compact sets take weak-star limits of
$r_h^{-l-2}w_l(r_h x)$ in $L^\infty$. By
\eqref{eq:strongtangent} each limit $W_l$ satisfies
\[
 \Delta W_l=-\mathbf1_S a(\theta)\bar X^l,\qquad
 W_l=0\quad\text{outside }\bar S .
\]
The unique solution with this support is $W_l=\mathbf1_S r^{l+2}\psi_l(\theta)$ with
\[
 \psi_l''+(l+2)^2\psi_l=-a z^{-l},\qquad
 \psi_l(-T)=\psi_l'(-T)=0.
\]
Indeed $M_1(a)=M_{l+1}(a)=0$ give zero final data by
\eqref{eq:retangular}. The growth at zero permits extension there
without a point source. Two solutions differ by an entire
harmonic function vanishing off the sector.

Rescale \eqref{eq:phasetest} by $x\mapsto r_h x$ and divide by
$r_h^{j+4}$. Products pass to the limit by the strong local
$L^1$ convergence and weak-star bounds. Since
$\operatorname{Re} X\ge r\cos T$ throughout $D$, the Taylor cancellation
and the growth estimates bound the rescaled tails by integrals
of $C r^{j+3}e^{-r\cos T}$, since the same polynomial bounds extend
across the rest of the bounded polygon by increasing $C$. Radial integration gives
\[
 \int_0^\infty e^{-r/z}r^{j+3}\,dr=(j+3)!\,z^{j+4}.
\]
After division by $\pi(j+3)!$ the three terms with $b_l$
vanish by $M_1(a)=M_2(a)=M_3(a)=0$. The terms from the constant
part of $1+a$ vanish by two integrations by parts,
\[
 \frac1\pi\int_I z^{l+4}\psi_l\,d\theta
 =\frac{M_2(a)}{(l+4)^2-(l+2)^2}=0 .
\]
The remaining identity is
\[
 0=A_jM_{j+3}(a)+\frac1\pi\int_I a
  \big(z^{j+4}\psi_j-z^4\psi_0\big)\,d\theta
 =A_jM_{j+3}(a)+\mathcal D_j(a).
\]
For $j\le m-2$ the linear moment vanishes. Substitution of
$a=\sigma c f$ proves \eqref{eq:phase}. By evenness,
$\overline{\psi_l(-\theta)}=\psi_l(\theta)$ by uniqueness with
zero initial data, so $\mathcal D_j(f)$ is real. The real number
$M_{m+2}(f)$ is nonzero by \eqref{eq:nextmoment}, proving the
last assertions.
\end{proof}

For a regular $\ell$-gon with $\ell\ge4m+3$, moving to the
next vertex counterclockwise changes $\prod_i\xi_i^{-2}$ by the
factor $e^{4\pi \mathrm{i} m/\ell}$. This factor is nonreal.
Thus, for $m\ge2$, the angular minimum cannot be attained
simultaneously at two adjacent vertices under the gap hypothesis.

\subsection{Angle bounds for a common first variation}\label{sec:linnecessary}
A common linearized source forces the Laplace transform of each
local weak-star limit $H$ of $\sigma S(O+\rho\,\cdot)$ to vanish
to order at least $2m$ on the characteristic quadric. When $m\ge2$,
this vanishing order $n=2m$ improves the order $m+1$ of
Theorem~\ref{thm:necessary}.

\begin{proposition}\label{prop:linnecessary}
Let $D\subset\R^2$ be a bounded open convex polygon with a vertex $O$
of interior angle $\omega\in(0,\pi)$, let $K$ be the closed tangent
sector of $D$ at $O$ translated to the origin, and set
\[
 K^*=\{y\in\R^2:y\cdot x\ge0\text{ for all }x\in K\},\qquad
 Q(\zeta)=\zeta_1^2+\zeta_2^2\qquad(\zeta=(\zeta_1,\zeta_2)\in\C^2).
\]
Let $\mathcal P=\{\pm d_1,\ldots,\pm d_m\}\subset\mathbb S^1$, $m\ge1$,
consist of $n=2m$ distinct unit vectors. Fix $\delta>0$ and let
$B=B_{r_{\rm loc}}(O)\subset\R^2$ for some $r_{\rm loc}>0$. Suppose
$S\in L^\infty(B;\R)$ and $A_p\in\mathcal D'(B)$ satisfy
\[
 \begin{aligned}
  S=A_p&=0 &&\text{in }B\setminus\bar D,\\
  (\Delta+2\mathrm{i}\delta p\cdot\nabla)A_p&=-S &&\text{in }B
       \quad(p\in\mathcal P),\\
  c\le\sigma S&\le C &&\text{a.e. in }B\cap D
 \end{aligned}
\]
for some $0<c\le C<\infty$ and $\sigma\in\{1,-1\}$. Then every local
weak-star limit $H$ in $L^\infty_{\rm loc}(\R^2)$ of
$\sigma S(O+\rho\,\cdot)$ as $\rho\downarrow0$ has Laplace transform
\[
 L(\zeta)=\int_K H(x)e^{-\zeta\cdot x}\,dx,\qquad
 \zeta\in\mathcal T:=\{\zeta\in\C^2:\operatorname{Re}\zeta\in\operatorname{int}K^*\},
\]
holomorphically divisible by $Q(\zeta)^n$ on $\mathcal T$. The
interior angle at $O$ satisfies $\omega>n\pi/(n+1)$. If the hypotheses
hold at every vertex (possibly with different signs $\sigma$, radii
$r_{\rm loc}$, and bounds $c,C$), then $D$ has at least $4m+3$ sides.
\end{proposition}
\begin{proof}
Translate $O$ to zero and rotate coordinates so that the inward bisector
lies along the positive $x_1$-axis. Set $T=\omega/2\in(0,\pi/2)$,
$I=(-T,T)$ and $\Sigma=\{re^{\mathrm{i}\theta}:r>0,\ |\theta|<T\}$, so that
$K=\overline\Sigma$, $\bar D\subseteq K$ by convexity, and
$D\cap B_r(0)=\Sigma\cap B_r(0)$ for sufficiently small $r>0$. Any
local weak-star limit $H$ of $\sigma S(\rho\,\cdot)$ as
$\rho\downarrow0$ therefore satisfies $c\le H\le C$ almost everywhere on
$K$ and $H=0$ almost everywhere on $\R^2\setminus K$. With $a=\cos T>0$,
every $x\in K$ satisfies $x_1\ge a|x|$. On any compact subset
$\mathcal K\subset\mathcal T$, there is $c_{\mathcal K}>0$ such that
$\operatorname{Re}\zeta\cdot x\ge c_{\mathcal K}|x|$ for all $x\in K$
and $\zeta\in\mathcal K$, so $L(\zeta)$ is holomorphic on $\mathcal T$.

Take a smooth cutoff $\chi\in C^\infty_c(B)$ equal to one near zero,
and put
\[
 F_R(\zeta)=R^2\int_{\R^2}\chi(x)\sigma S(x)e^{-R\zeta\cdot x}\,dx .
\]
With $y=Rx$, the integrand $\chi(y/R)\sigma S(y/R)$ is supported in $K$
and bounded uniformly by $C\|\chi\|_\infty$. Exponential decay on $K$
gives uniform bounds for $F_R$ on each compact subset
$\mathcal K\subset\mathcal T$ and uniform tails on $|y|>M$. Along any
sequence $R_{N}=1/\rho_{N}\to\infty$ defining $H$, $F_{R_{N}}\to L$
pointwise on $\mathcal T$, and hence locally uniformly with all
derivatives by Montel's theorem.

Applying the distributional transpose $\Delta-2\mathrm{i}\delta p\cdot\nabla$ to
$e^{-R\zeta\cdot x}$ produces the factor
$R^2 Q(\zeta)+2\mathrm{i}\delta R\,p\cdot\zeta$. Since
$\supp(\nabla\chi)\cap\bar D$ is compact in $K\setminus\{0\}$, for any
compact $\mathcal K\subset\mathcal T$ we may choose a cutoff
$\eta\in C^\infty_c(B)$ equal to one near
$\supp(\nabla\chi)\cap\bar D$ and supported in an open subset
$U\subset B$ on which $\operatorname{Re}\zeta\cdot x\ge c_0>0$ for all
$\zeta\in\mathcal K$. Because $A_p=0$ in $B\setminus\bar D$, testing
$(\Delta+2\mathrm{i}\delta p\cdot\nabla)A_p=-S$ with $\chi e^{-R\zeta\cdot x}$
involves only $\eta$-localized commutator terms on $\supp\eta\subset U$,
whose finite distribution order contributes only polynomial factors in
$R$. Decreasing $c'>0$ gives
\begin{equation}\label{eq:pertquad}
 F_R(\zeta)=O(e^{-c'R})\qquad
 \text{whenever }\zeta\in\mathcal K\text{ and }Q(\zeta)+2\mathrm{i}\delta p\cdot\zeta/R=0 .
\end{equation}

Introduce null coordinates $z_\pm=\zeta_1\pm \mathrm{i}\zeta_2$, so that
$Q(\zeta)=z_+z_-$ and
$p\cdot\zeta=\tfrac12(\bar\xi_p z_++\xi_p z_-)$, where
$\xi_p=p_1+\mathrm{i}p_2\in\mathbb S^1$. Note that $(z_+,z_-)=(0,0)$ gives
$\zeta=0\notin\mathcal T$, so $\{z_+=0\}\cap\mathcal T$ and
$\{z_-=0\}\cap\mathcal T$ are disjoint. Fix $\zeta_0\in\{z_+=0\}\cap\mathcal T$;
then $z_-(\zeta_0)\ne0$. Holding $z_-=z_-(\zeta_0)$ fixed, for large $R$
the equation $Q(\zeta)+2\mathrm{i}\delta p\cdot\zeta/R=0$ has the explicit root
\[
 z_{+,p}(R)=-\frac{\mathrm{i}\delta\,\xi_p z_-}{Rz_-+\mathrm{i}\delta\bar\xi_p}
 =\frac{t_p}{R},\qquad t_p\longrightarrow -\mathrm{i}\delta\xi_p\quad(R\to\infty).
\]
Since the $n=2m$ points $\xi_p$ ($p\in\mathcal P$) are pairwise
distinct, the limits $-\mathrm{i}\delta\xi_p$ are distinct, and the Vandermonde
matrix $(t_p^j)_{p\in\mathcal P,\,0\le j<n}$ has an invertible limit.
Writing $\widetilde F_R(z_+,z_-):=F_R(\zeta)$ and applying Taylor's
formula in $z_+$ around $z_+=0$ with the uniform Cauchy remainder
$O(R^{-n})$ from local uniform boundedness of $F_R$, \eqref{eq:pertquad}
gives
\[
 \sum_{j=0}^{n-1}t_p^j\frac{\partial_{z_+}^j\widetilde F_R(0,z_-)}{j!R^j}
 =O(R^{-n})\qquad(p\in\mathcal P).
\]
Inverting the Vandermonde system gives
$\partial_{z_+}^j\widetilde F_R(0,z_-)=O(R^{j-n})$ for $0\le j<n$.
Passing to the limit along $R_{N}$ shows that
$\partial_{z_+}^j\widetilde L(0,z_-)=0$ for $0\le j<n$ everywhere on
$\{z_+=0\}\cap\mathcal T$, so $z_+^n$ divides $\widetilde L$
holomorphically near $\{z_+=0\}\cap\mathcal T$. Fixing $z_+$ and
repeating the same calculation on $\{z_-=0\}\cap\mathcal T$ shows that
$z_-^n$ divides $\widetilde L$ holomorphically near
$\{z_-=0\}\cap\mathcal T$. Because the two null hyperplanes are disjoint
in $\mathcal T$, $Q(\zeta)^n=z_+^n z_-^n$ divides $L(\zeta)$
holomorphically on $\mathcal T$.

To deduce the angle bound, put $\zeta_t=(t,-it)$ for $t\ge1$. Since
$0<\omega<\pi$, we have $\operatorname{Re}\zeta_t=(t,0)\in\operatorname{int}K^*$
and $Q(\zeta_t)=0$. Divisibility of $L$ by $Q^n$ implies that all
derivatives of $L$ through order $n-1$ vanish at $\zeta_t$. Writing
$X=x_1+\mathrm{i}x_2=re^{\mathrm{i}\theta}$, we have $\zeta_t\cdot x=t\bar X$, so
\[
 0=(-\partial_{\zeta_1}-\mathrm{i}\partial_{\zeta_2})^j L(\zeta_t)
  =\int_\Sigma H(X)X^j e^{-t\bar X}\,dx
 \qquad(0\le j\le n-1).
\]
Put $H_0=H\mathbf 1_{\{|X|<1\}}$. Using $c\le H\le C$ on $\Sigma$ and
$\operatorname{Re}(t\bar X)\ge atr$, the tail on $|X|\ge1$ is bounded by
$C_j e^{-at/2}$ for $t\ge1$. Multiplying by $t^{j+1}$ and integrating
over $1\le t\le R$ gives
\[
 \int_1^R t^{j+1}\int_\Sigma H_0(X)X^j e^{-t\bar X}\,dx\,dt=O(1)
 \qquad(R\to\infty).
\]
Setting $X=re^{\mathrm{i}\theta}$ and $\varpi=tr$, Fubini's theorem yields
\[
 \int_I e^{\mathrm{i}j\theta}\int_0^\infty \varpi^{j+1}e^{-\varpi e^{-\mathrm{i}\theta}}
 \left(\int_{\varpi/R}^{\varpi} H_0(re^{\mathrm{i}\theta})\,\frac{dr}{r}\right)d\varpi\,d\theta=O(1).
\]
Replacing the inner integration interval $[\varpi/R,\varpi]$ by $[1/R,1]$ alters
the inner integral by at most $2C|\log \varpi|$ for every $\varpi>0$, which has
the integrable majorant $2C\varpi^{j+1}e^{-a\varpi}|\log \varpi|$ on $I\times(0,\infty)$.
Evaluating $\int_0^\infty \varpi^{j+1}e^{-\varpi e^{-\mathrm{i}\theta}}\,d\varpi=(j+1)!e^{\mathrm{i}(j+2)\theta}$
and dividing by $(j+1)!\log R$ gives
\[
 \int_I e^{2\mathrm{i}(j+1)\theta}\left(\frac1{\log R}
 \int_{1/R}^1 H(re^{\mathrm{i}\theta})\,\frac{dr}{r}\right)d\theta=O(1/\log R)
 \qquad(0\le j\le n-1).
\]
Extracting a weak-star subsequential limit $H_*$ in $L^\infty(I;\R)$
gives $c\le H_*\le C$ almost everywhere and the moment conditions
\eqref{eq:logangles} through $b=n$. Applying \eqref{eq:angletest} with
$s=n$ yields $\omega>\omega_n=n\pi/(n+1)$. If this holds at every vertex,
averaging the interior angles of $D$ gives
$\pi-2\pi/\ell>n\pi/(n+1)$, hence $\ell>2(n+1)=4m+2$, so $\ell\ge4m+3$.
\end{proof}

\begin{remark}\label{rem:linearsharp}
The lower bound $\ell\ge4m+3$ is sharp for the common first variation.
Fix $\delta>0$ and an open convex polygon $D\subset\R^2$ whose interior
angles all exceed $n\pi/(n+1)$. At each vertex $x_v$,
Lemma~\ref{lem:explicitopening} with $K=n$ supplies $H_v\ge1$ with
$M_c(H_v)=0$ for $1\le c\le n$. Take disjoint smooth cutoffs $\chi_v$
equal to one near $x_v$ and supported in disks where $D$ agrees with the
local sectors. Using \eqref{eq:primitive} in the respective vertex
coordinates, set
\[
 \Phi=\sum_v\chi_v W_n[H_v],\qquad S=P(\delta)\Phi,\qquad
 A_p=-P_p(\delta)\Phi .
\]
By zero extension $\Phi$ has bounded weak derivatives through order
$2n$. The differential factors in $P(\delta)$ commute, so
$(\Delta+2\mathrm{i}\delta p\cdot\nabla)A_p=-S$ globally. Pairing the opposite
directions gives the real operator
\[
 P(\delta)=\prod_{i=1}^m
 \big(\Delta^2+4\delta^2(d_i\cdot\nabla)^2\big).
\]
All terms in $P(\delta)-\Delta^n$ have order at most $2n-2$. Homogeneity
and $\Delta^n W_n[H_v]=H_v$ give
\[
 \supp S\cup\supp A_p\subseteq\bar D,\qquad
 S(x)=H_v(\theta)+O_\delta(|x-x_v|^2)
 \quad(x\in D,\ x\to x_v).
\]
Thus $S\ge1/2$ in a sufficiently small interior neighborhood of each
vertex. On regular polygons, $\pi-2\pi/\ell>n\pi/(n+1)$ is equivalent
to $\ell\ge4m+3$, so the linearized side count is sharp. In the
nonlinear problem the sources $-k^2(q-1)u_i$ depend on the direction
$d_i$, and Theorem~\ref{thm:necessary} gives the lower bound $2m+5$.
For $m=1$ both side bounds equal seven.
\end{remark}

\section{Spectral bounds for both contrast signs}
\label{sec:spectral}
The local angle bound of Theorem~\ref{thm:necessary} uses a definite sign
of $q-1$ only near a vertex. A strict contrast sign throughout a bounded
Lipschitz domain $D\subset\R^2$ also restricts the number of
simultaneously nonscattering plane-wave directions through the Dirichlet
spectrum of $-\Delta$ on $D$.

Recall from Subsection~\ref{sec:obstructions} the Dirichlet eigenvalues
$\lambda_j(D)$ of $-\Delta$ on a bounded Lipschitz domain
$D\subset\R^2$ and the clamped buckling eigenvalues $\Lambda_j(D)$ in
\eqref{eq:buckling}. Write $\|\cdot\|_2=\|\cdot\|_{L^2(D)}$ throughout
this section. We prove Theorem~\ref{thm:band} by projecting the Helmholtz
quadratic form on a $2m$-dimensional subspace of compactly supported
wave corrections onto the Dirichlet eigenbasis of $D$.

\begin{proof}[Proof of Theorem~\ref{thm:band}]
Adjoin the conjugate waves $\overline{u_i}$ for $-d_i$. The $2m$ plane
waves $\{e^{\mathrm{i}kp\cdot x}:p\in\mathcal P\}$ with
$\mathcal P=\{\pm d_1,\ldots,\pm d_m\}$ are linearly independent over $\C$
since on a line whose unit direction $\nu$ yields $2m$ distinct
projections $p\cdot\nu$, derivatives of orders $0,\ldots,2m-1$ form a
Vandermonde matrix. For any linear combination $v$ of these $2m$ plane
waves and the corresponding total field $u$, put $w=u-v$. We have
\[
 \supp w\subseteq\bar D,\qquad
 \Delta w=-k^2(qu-v)\in L^2(\R^2).
\]
The Fourier transform gives $w\in H^2(\R^2)$. To show that
$w|_D\in H^2_0(D)$, use a smooth partition of unity near $\bar D$; each
boundary piece in a Lipschitz graph chart can be translated slightly
inwards and then mollified inside $D$, with convergence in $H^2$. The
map $v\mapsto w$ is injective since $w=0$ implies $(q-1)v=0$ in $D$,
hence $v=0$ by the strict sign of $q-1$ in $D$ and real analyticity of
$v$. Thus the space $\mathcal W$ of corrections has complex dimension
$2m$. Because $q$ is real, adjoining the conjugate fields ensures
$\bar w\in\mathcal W$ whenever $w\in\mathcal W$.

Put $g=(\Delta+k^2)w=-k^2(q-1)u$. Compact support and
$(\Delta+k^2)v=0$ give $\int_D g\bar v=0$. Thus
\begin{equation}\label{eq:bandenergy}
 \begin{aligned}
 A(w)&:=\|\nabla w\|_2^2-k^2\|w\|_2^2
      =-\int_D g\bar w=-\int_D g\bar u=k^2\int_D(q-1)|u|^2 .
 \end{aligned}
\end{equation}
For $0\ne w\in\mathcal W$, $u$ cannot vanish almost everywhere
in $D$; otherwise $g=0$ globally, so
$(k^2-|\xi|^2)\widehat w(\xi)=0$ and $w=0$ by Plancherel.
By \eqref{eq:bandenergy}, $A(w)$ has the strict sign of $q-1$. In both
cases~\textup{(i)} and~\textup{(ii)},
\[
 (q-1)^2\le(b-1)(q-1)
 \quad\Longrightarrow\quad
 \|g\|_2^2\le k^2(b-1) A(w).
\]

Let $\phi_i$ be an orthonormal Dirichlet eigenbasis in $L^2(D)$,
$\lambda_i=\lambda_i(D)$ and $w_i=\int_D w\bar\phi_i$.
Since $\int_D g\bar\phi_i=(k^2-\lambda_i)w_i$, Parseval gives
\begin{equation}\label{eq:bandprojection}
 0\ge\|g\|_2^2-k^2(b-1)A(w)
   =\sum_i(\lambda_i-k^2)(\lambda_i-bk^2)|w_i|^2 .
\end{equation}
Outside $I_b$ the factors in \eqref{eq:bandprojection} have positive
product except at $k^2$. Therefore
\[
 w_i=0\ \text{for all }\lambda_i\in I_b
 \ \Longrightarrow\ w_i=0\ \text{for all }\lambda_i\ne k^2
 \ \Longrightarrow\ A(w)=0\ \Longrightarrow\ w=0.
\]
Projection onto the eigenspaces in $I_b$ is injective on
$\mathcal W$, proving the eigenvalue count with the stated endpoints.

In case~\textup{(ii)}, $0<q<1$ gives $(1-q)^2<1-q$ almost everywhere.
Consequently, including the case $b=0$, every nonzero $w\in\mathcal W$
satisfies
\begin{equation}\label{eq:minusstrict}
 0>\|g\|_2^2+k^2 A(w)
   =\|\Delta w\|_2^2-k^2\|\nabla w\|_2^2 .
\end{equation}
The maximum of the buckling quotient on the unit sphere of
$\mathcal W$ is attained, hence strictly less than $k^2$.
The real subspace of real-valued corrections has real dimension
$2m$ by conjugation invariance. Min--max gives
$\Lambda_{2m}(D)<k^2$.

Finally, set $M=2m$. The eigenvalue count and the Li--Yau
inequality \cite[Theorem~1]{LY83} give
\[
 \frac{2\pi M^2}{|D|}\le\sum_{i=1}^M\lambda_i
 \le M\lambda_M\le M k^2\max(1,b).
\]
The first inequality is strict here. Indeed, let
$F=\sum_{i=1}^M|\widehat{\phi_i}|^2$ for the unitary Fourier
transforms of the zero extensions of $\phi_i$, and set
$F_0=|D|(2\pi)^{-2}\mathbf1_{B_s}$ with $s^2=4\pi M/|D|$.
By \cite[Lemma~1 and proof of Theorem~1]{LY83},
\[
 \sum_{i=1}^M\lambda_i-\frac{2\pi M^2}{|D|}
 =\int_{\R^2}(|\xi|^2-s^2)(F-F_0)\,d\xi .
\]
The integrand is nonnegative by Bessel's inequality and
$\int F=\int F_0=M$ by Plancherel. Equality would force
$F=F_0$ almost everywhere. Each $\widehat{\phi_i}$ would
then vanish outside a disk, contradicting real analyticity and
$\|\phi_i\|_2=1$. This proves \eqref{eq:area}.
\end{proof}

We now compare the spectral lower bound with the size of the
coefficient constructed in Section~\ref{sec:close}.

\begin{corollary}\label{cor:scale}
Fix $k>0$, $d_1,\ldots,d_m\in\mathbb S^1$, and a center and
orientation for a regular $\ell$-gon as in Theorem~\ref{thm:main}. Let
$P_R\subset\R^2$ denote the resulting open regular $\ell$-gon of
inradius $R$. Define
\[
 \begin{aligned}
 \mathcal A_R&=\{q\in L^\infty(\R^2;\R):\;K_q=\overline{P_R},\,
       q>1\ \text{a.e. in }P_R,\\
 &\hspace{2em}u^\infty(\cdot;d_i)\equiv0\ \text{for }1\le i\le m\},\\
 b_*(R)&=\inf_{q\in\mathcal A_R}\operatorname*{ess\,sup}_{P_R} q .
 \end{aligned}
\]
Then $b_*(R)\asymp(kR)^{-2}$ as $R\downarrow0$.
\end{corollary}
\begin{proof}
Since $|P_R|=\ell R^2\tan(\pi/\ell)$, \eqref{eq:area} implies
\[
 b_*(R)\ge \frac{4\pi m}{\ell\tan(\pi/\ell)}(kR)^{-2}.
\]
For the upper bound take $\delta=kR/5$ and $\lambda=\delta^{\mathfrak J}$
as in Section~\ref{sec:close}. For fixed $N$, the estimates
of Lemmas~\ref{lem:outside} and \ref{lem:tuning}, together with
$|\tau|+\|V\|_\infty=o(\lambda)$, give
\[
 \|U\|_\infty\le C_N,\qquad
 b_*(R)\le\delta^{-2}\|U\|_\infty\le25C_N(kR)^{-2}.
\]
Here $C_N$ depends only on $\ell$, the directions $d_1,\ldots,d_m$
and $N$ (independently of $k$ and $R$).
\end{proof}

\begin{remark}
The buckling estimate extends to both cases~\textup{(i)}
and~\textup{(ii)} of Theorem~\ref{thm:band} in the form
$\Lambda_{2m}(D)<k^2\max(1,b)$. For $0\ne w\in\mathcal W$
put $X=\|\nabla w\|_2^2/\|w\|_2^2$, $a=k^2$ and $c=bk^2$.
Cauchy--Schwarz and \eqref{eq:bandprojection} give
\[
 X^2<\|\Delta w\|_2^2/\|w\|_2^2\le(a+c)X-ac .
\]
Equality on the left would imply $-\Delta w=Xw$ globally for the
zero extension of $w$ in $H^2(\R^2)$, which forces $w=0$. Thus
$(X-a)(X-c)<0$. When $c>0$,
\[
 \frac{\|\Delta w\|_2^2}{\|\nabla w\|_2^2}
 \le a+c-\frac{ac}{X}<\max(a,c).
\]
For $c=0$ use \eqref{eq:minusstrict}. Taking the maximum on
the unit sphere of $\mathcal W$ proves the claim by min--max.
\end{remark}

\section{Material regularity, optimal energy and open questions}\label{sec:conclusions}
Fix a regular polygon $D$ as in Theorem~\ref{thm:main}. On $D$, any
constant positive contrast $q-1\equiv c_0>0$ forces every plane wave to
scatter by \eqref{eq:oscillation}. The variable contrast $q-1$ in
\eqref{eq:target} also stays uniformly positive in $D$, but its angular
variation persists at arbitrarily small scales near each vertex. This
persistence gives a concrete distinction between convergence of averages
and convergence in mean absolute deviation. At a vertex $O$ of $D$ with
opening $\omega$, let $I=(-\omega/2,\omega/2)$ and take $D_\rho$ as in
\eqref{eq:cornerenergy}. For the leading angular coefficient $a_O$ in
\eqref{eq:firstmoment}, put
$\bar a_O=\omega^{-1}\int_I a_O(\theta)\,d\theta$.
Since $|D_\rho|=\omega\rho^2/2$ for small $\rho$, polar integration
of the uniform $O(r^2)$ remainder gives
\[
 \begin{aligned}
 \frac1{|D_\rho|}\int_{D_\rho}(q-1)\,dx
    &=\bar a_O+O(\rho^2),\\
 \frac1{|D_\rho|}\int_{D_\rho}|q-1-\bar a_O|\,dx
    &=\frac1\omega\int_I|a_O-\bar a_O|\,d\theta+O(\rho^2).
 \end{aligned}
\]
Both limits are positive because $a_O$ is positive and nonconstant.
Thus the interior average of the contrast can converge to a
positive number even under simultaneous transparency. Convergence to $\bar a_O$ in mean absolute deviation would force
scattering by Theorem~\ref{thm:oscillation}.

For any convex polygon $D\subset\R^2$ and coefficient $q$ satisfying
\eqref{eq:medium} that is transparent to a plane wave,
Theorem~\ref{thm:threshold} excludes $H^1(D_\rho)$ regularity at each
vertex where $|q-1|\ge c>0$ a.e.\ on the interior side. The coefficient
$q$ constructed in Theorem~\ref{thm:main} belongs to $W^{1,p}(D_\rho)$
for every $1\le p<2$ by \eqref{eq:energyprofile}. For one plane wave,
Theorem~\ref{thm:attain} also realizes the optimal logarithmic energy
constant $c_O^2\Gamma_2(\omega)$ at every admissible opening
$\omega\in(2\pi/3,\pi)$. In particular, \eqref{eq:angletest} and
\eqref{eq:asym} give
\[
 \Gamma_2(\omega)\sim\frac{15}{4}(\omega-2\pi/3)^{-5}
 \quad(\omega\downarrow2\pi/3),\qquad
 \Gamma_2(\omega)\sim\frac{40}{\pi}(\pi-\omega)^2
 \quad(\omega\uparrow\pi).
\]
Indeed, for $\tau(x)=T_2(2x)=(\cos(2x)-\cos(4x))/2$ in
\eqref{eq:angletest}, the ratio $\alpha/\kappa$ in
\eqref{eq:asym} is $\int_0^{\pi/3}\tau(x)\,dx/(-\tau'(\pi/3))=1/8$.

For $m\ge2$ prescribed pairwise nonparallel directions, the
linear angular moments give the minimum $\Gamma_{m+1}(\omega)$
in \eqref{eq:angularmin} when $\omega>\omega_{m+1}$.
The additional compatibility condition \eqref{eq:phase} prevents
simultaneous attainment at adjacent vertices of a regular $\ell$-gon $D$
with $\ell\ge4m+3$ under the local gap hypothesis. Determining the
optimal logarithmic energy constant at a given vertex for transparent
coefficients $q$ satisfying \eqref{eq:medium} with $K_q=\overline D$, as
well as its dependence on the incident directions, remains open.

The freedom to vary $q$ inside $D$ also leads to
non-identifiability of the support $K_q$. At a fixed wavenumber $k>0$,
Corollaries~\ref{cor:nonident} and~\ref{cor:adaptive} show that distinct
polygonal supports $K_{q_1}=\overline{D_1}$ and $K_{q_2}=\overline{D_2}$
remain completely invisible (producing identically zero far-field
patterns) under the prescribed or sequentially chosen illuminations
specified there. For one incident plane wave the minimum number of sides for
\eqref{eq:target} is $\ell_{\min}=7$. For $m>1$ pairwise nonparallel
directions, the bounds $2m+5\le\ell_{\min}\le4m+3$ of
Remark~\ref{rem:counts} leave the exact minimum open. For a fixed
regular polygon $P_R$ of inradius $R$, Corollary~\ref{cor:scale} gives
$b_*(R)\asymp(kR)^{-2}$ as $R\downarrow0$, where $b_*(R)$ is the
infimum of the essential suprema of $q$ over the admissible coefficients
$q\in\mathcal A_R$ (with $K_q=\overline{P_R}$) specified in
Corollary~\ref{cor:scale}. A further natural question is whether
constructions analogous to Theorem~\ref{thm:main} exist for transparent
coefficients satisfying \eqref{eq:medium} with $K_q=\overline D$ and
$0<q<1$ in a convex polygon $D$ (see Theorem~\ref{thm:band}).

\appendix
\section{Dependence of the minimum energy on the opening}
\label{sec:asym}
Two explicit estimates for \eqref{eq:angularmin} are asymptotically
sharp at opposite ends of the admissible angle interval $(\omega_s,\pi)$.
Near a flat angle the cosine functions are nearly orthogonal; near the
least admissible opening $\omega_s$ the energy concentrates near the two
rays.

Fix $s\ge1$ and put $T_*=\omega_s/2$, $T=\omega/2$ and $I=(-T,T)$. With
$T_s$ from \eqref{eq:angletest} define
\[
 \tau(x)=T_s(2x),\qquad A(x)=\int_0^x\tau(u)\,du,\qquad
 \alpha=A(T_*),\qquad \kappa=-\tau'(T_*) .
\]
Both $\alpha$ and $\kappa$ are positive.

\begin{proposition}\label{prop:limits}
For $\omega_s<\omega<\pi$ one has
\begin{equation}\label{eq:criticaltest}
 \Gamma_s(\omega)\ge
 \frac{2A(T)^2}{\displaystyle\int_0^T (A(x)-A(T))_+^2\,dx}.
\end{equation}
The endpoint asymptotics are
\begin{equation}\label{eq:asym}
 \begin{aligned}
 \Gamma_s(\omega)&\sim
 \frac{240\alpha^2}{\kappa^2}(\omega-\omega_s)^{-5}
 &&(\omega\downarrow\omega_s),\\
 \Gamma_s(\omega)&\sim
 \frac8\pi\left(\sum_{j=1}^s j^2\right)(\pi-\omega)^2
 &&(\omega\uparrow\pi).
 \end{aligned}
\end{equation}
\end{proposition}
\begin{proof}
The interior factors in \eqref{eq:angletest} occur in reflected
pairs, with a possible central factor. Thus $\tau$ is even
with zero mean on $[-\pi/2,\pi/2]$. The primitive $A$ increases
strictly on $[0,T_*]$ and then decreases to zero at $\pi/2$.
Put $g=(A-A(T))_+$ on $[0,T]$. Since $f_s$ is even and its first
$s$ moments vanish,
\[
 \int_0^T f_s'g=-\int_{\{g>0\}}f_s\tau
 =\int_{\{g=0\}}f_s\tau\ge A(T).
\]
Here $\{g=0\}$ consists of the initial interval $[0,x_c]$ up to the
unique point $x_c\in(0,T_*)$ where $A(x_c)=A(T)$, together with the
endpoint $T$. This proves \eqref{eq:criticaltest}. For
$h=T-T_*\downarrow0$, Taylor expansion at the nondegenerate maximum
$T_*$ gives $x_c=T_*-h+O(h^2)$. Thus
\[
 \int_0^T g^2\,dx
 \sim\frac{\kappa^2 h^5}{4}\int_{-1}^1(1-y^2)^2\,dy
 =\frac{4\kappa^2 h^5}{15}.
\]

For the reverse estimate use the nodes
$x_j=-T_*+j\pi/(s+1)$, $0\le j\le s$, and put
$F(x)=(\cos(2l x),\sin(2l x))_{1\le l\le s}\in\R^{2s}$.
To the constant function $1$ we add $s+1$ disjointly supported
nonnegative localized terms of masses $M/h+a_j$ ($0\le j\le s$) with
$a_0=0$. The right endpoint term has unit-mass
shape $h^{-1}W((x-x_s)/h)$ on $[x_s-h,T]$, zero to its left,
where
\[
 W(y)=(2+3y-y^3)/4,\qquad
 \int_{-1}^1 W=1,\quad \int_{-1}^1 yW=2/5,\quad
 \int_{-1}^1 |W'|^2=3/5 .
\]
Use the reflected shape at $x_0$. At each interior node $x_j$
use a fixed even nonnegative smooth probability density supported
in $(-1,1)$, scaled to width $h^{3/4}$ about $x_j+h b_j$.
These functions belong to $H^1(I)$ since $W(-1)=0$.

The moment vector of the resulting function extends smoothly
in the parameters $M,a_j,b_j$ and $t$ at $h=t^4$, $t=0$.
Indeed, in the integrals with fixed reference densities, use
the shifts $\pm t^4 y$ at the endpoints and $t^4 b_j+t^3 y$
in the interior. The term of degree zero in the sum of the
unit-mass moment vectors vanishes by $\sum_j F(x_j)=0$,
and the degree-three term vanishes by evenness. The quotient
by $t^4$ is smooth. Thus the total moment vector at $t=0$ is
\[
 \int_{-T_*}^{T_*}F(x)\,dx
 +M\left[\tfrac25(F'(x_s)-F'(x_0))+
     \sum_{j=1}^{s-1} b_j F'(x_j)\right]
 +\sum_{j=1}^s a_j F(x_j).
\]
The $2s-1$ columns $F(x_j)$, $1\le j\le s$, and $F'(x_j)$,
$1\le j<s$, are independent. Indeed a vector annihilating them defines a trigonometric polynomial
vanishing also at $x_0$ (since $\sum_{j=0}^s F(x_j)=0$), with double
zeros at the interior nodes $x_1,\ldots,x_{s-1}$. Multiplication by
$e^{2\mathrm{i}sx}$ gives a polynomial of degree at most $2s$ in $e^{2\mathrm{i}x}$ with
$2s$ prescribed zeros counted with multiplicity, so the annihilator is
spanned by the coefficient vector of $\tau$. Pairing this vector with
the $M$-column $\tfrac25(F'(x_s)-F'(x_0))$ yields
$-4\kappa/5\ne0$, so the equation $2\alpha-4\kappa M/5=0$ fixes
$M_*=5\alpha/(2\kappa)>0$ uniquely. Because $M_*>0$ scales the $b_j$
columns, the full $2s\times 2s$ Jacobian in
$(M,b_1,\ldots,b_{s-1},a_1,\ldots,a_s)$ is invertible at $t=0$. The implicit function
theorem gives exact zero moments with $M\to M_*$ and bounded
$a_j,b_j$. All masses are positive for small $h$.

The two endpoint energies sum to
$(6/5)M_*^2 h^{-5}(1+o(1))$. The interior terms contribute
$O(h^{-2-9/4})=o(h^{-5})$ in total. The lower and upper
estimates agree since
$(6/5)M_*^2=15\alpha^2/(2\kappa^2)$ and
$2h=\omega-\omega_s$.

Finally let $\varepsilon=\pi-\omega\downarrow0$. For $1\le j\le s$
put
\[
 \beta_j=\sin(j\omega)/j,\qquad
 \Psi_j(\theta)=\frac{\sin(2j\theta)}{2j}-\frac{\beta_j\theta}{\omega},
 \qquad G_{ij}=\int_I \Psi_i \Psi_j .
\]
Integration by parts gives $\int_I f_s' \Psi_j=\beta_j\bar f_s$ with
$\bar f_s=\omega^{-1}\int_I f_s\ge1$. Orthogonal projection
therefore gives
\[
 \Gamma_s(\omega)\ge \beta^\top G^{-1} \beta,\qquad
 G\longrightarrow\operatorname{diag}_{1\le j\le s}\frac{\pi}{8j^2},
 \qquad \beta_j=(-1)^{j+1}\varepsilon+O(\varepsilon^3),
\]
where $\beta=(\beta_j)_{j=1}^s$. For the upper bound take
$1+C\varepsilon+\sum_{j=1}^s c_j\cos(2j\theta)$ with $C>2s/\pi$.
The cosine Gram matrix is $(\pi/2)\mathrm{Id}+O(\varepsilon)$,
so solving the moment equations gives
$c_j=(2/\pi)(-1)^j\varepsilon+O(\varepsilon^2)$. For small $\varepsilon>0$, this trial function belongs to
$\mathcal C_s(\omega)$ and its energy is
$(8/\pi)\varepsilon^2\sum_{j=1}^s j^2+O(\varepsilon^3)$ by the sine
Gram matrix. This proves \eqref{eq:asym}.
\end{proof}

\section*{Use of AI}
OpenAI's ChatGPT (Codex) was used for mathematical exploration,
proof development, literature searches, drafting and consistency
checks.

\end{document}